%% file: main_arxiv.tex
\documentclass[11pt]{article}

\usepackage[margin=1in]{geometry}
\usepackage{amsmath,amssymb,amsthm,amsfonts}
\usepackage{amsopn}
\usepackage{array}
\usepackage{booktabs}
\usepackage{graphicx}
\usepackage{epstopdf}
\usepackage[caption=false]{subfig}
\usepackage[section]{algorithm}
\usepackage{algorithmic}
\usepackage{xcolor}
\usepackage{tikz}
\usetikzlibrary{arrows.meta,bending}
\usepackage[colorlinks=true,linkcolor=blue!60!black,citecolor=blue!60!black,urlcolor=blue!60!black]{hyperref}
\usepackage[capitalize]{cleveref}

\DeclareGraphicsExtensions{.pdf,.png,.jpg,.eps}
\graphicspath{{figures/}}
\numberwithin{equation}{section}

\Crefname{ALC@unique}{Line}{Lines}
\crefname{appendix}{Appendix}{Appendices}

\theoremstyle{plain}
\newtheorem{theorem}{Theorem}[section]
\newtheorem{lemma}[theorem]{Lemma}
\newtheorem{proposition}[theorem]{Proposition}
\newtheorem{corollary}[theorem]{Corollary}
\theoremstyle{definition}
\newtheorem{definition}[theorem]{Definition}
\newtheorem{assumption}[theorem]{Assumption}
\newtheorem{example}[theorem]{Example}
\theoremstyle{remark}
\newtheorem{remark}[theorem]{Remark}

\AddToHook{env/lemma/begin}{\crefalias{theorem}{lemma}}
\AddToHook{env/proposition/begin}{\crefalias{theorem}{proposition}}
\AddToHook{env/corollary/begin}{\crefalias{theorem}{corollary}}
\AddToHook{env/definition/begin}{\crefalias{theorem}{definition}}
\AddToHook{env/assumption/begin}{\crefalias{theorem}{assumption}}
\AddToHook{env/example/begin}{\crefalias{theorem}{example}}
\AddToHook{env/remark/begin}{\crefalias{theorem}{remark}}

\crefname{lemma}{Lemma}{Lemmas}
\crefname{proposition}{Proposition}{Propositions}
\crefname{corollary}{Corollary}{Corollaries}
\crefname{definition}{Definition}{Definitions}
\crefname{assumption}{Assumption}{Assumptions}
\crefname{example}{Example}{Examples}
\crefname{remark}{Remark}{Remarks}

\newcommand{\email}[1]{\href{mailto:#1}{\texttt{#1}}}
\newenvironment{keywords}{\par\smallskip\noindent\textbf{Keywords.}\ }{\par}
\newenvironment{MSCcodes}{\par\smallskip\noindent\textbf{MSC codes.}\ }{\par}

\input{Macros}

\DeclareMathOperator{\ad}{ad}

\providecommand{\R}{\real}
\newcommand{\Sball}{\mathcal{S}}
\newcommand{\Sphere}{\mathbb{S}}
\newcommand{\Ball}{\mathbb{B}}
\newcommand{\Id}{\mathrm{Id}}
\newcommand{\heff}{h_{\mathrm{eff}}}
\colorlet{BLUE}{blue}
\crefformat{equation}{(#2#1#3)}
\title{A Non-Commutative Map Approach to Zeroth-Order Optimization with Exponential Convergence for Higher-Order Nonquadratic Objectives}
\date{}

\author{Hesham Abdelfattah\thanks{Department of Aerospace Engineering and Engineering Mechanics, University of Cincinnati, Cincinnati, OH 45221 (\email{abdelfhm@mail.uc.edu}; corresponding author: \email{eisash@ucmail.uc.edu}).}
\and Victoria Grushkovskaya\thanks{Department of Mathematics, University of Klagenfurt, 9020 Klagenfurt am W\"orthersee, Austria (\email{viktoriia.grushkovska@aau.at}).}
\and Sameh A. Eisa\footnotemark[1]}

\hypersetup{
  pdftitle={A Non-Commutative Map Approach to Zeroth-Order Optimization with Exponential Convergence for Higher-Order Nonquadratic Objectives},
  pdfauthor={Hesham Abdelfattah, Victoria Grushkovskaya, and Sameh A. Eisa}
}

\begin{document}

\maketitle

\begin{abstract}
We develop a deterministic, discrete-time, zeroth-order (derivative-free) optimization theory and method with exponential (linear) convergence guarantees for smooth unconstrained problems with higher-order degenerate minima on $\R^n$ ($n \ge 1$), where $J(\x) - J(\x^*) \asymp \|\x - \x^*\|^m$ for an even integer $m \ge 2$ (quadratic and non-quadratic growth). When $m \ge 4$, the gradient and Hessian vanish at $\x^*$: first-order and available zeroth-order methods slow to polynomial rates, second-order/Newton methods may become ill-conditioned or fail, and recent $p$th-order tensor methods require higher-order derivative tensors (or $\mathcal{O}(n^p)$ model/sample assembly) and costly inner subproblems. Exponential convergence guarantees for zeroth-order optimization on higher-order degenerate minima remain quite limited. By generalizing $(m-1)$-fold nested commutators, we construct a non-commutative Heun algorithm using only scalar $J(\x)$ evaluations and $\mathcal{O}(n)$ state memory (no derivative tensors or inner subproblems) that approximates order-$(m-1)$ directional derivatives and restores a locally linear descent rate in $\R^n$. Using a quadratic Lyapunov function, we prove semi-global practical asymptotic stability, practical exponential stability with tighter moving-average filter bounds, and asymptotic convergence to $\x^*$ under diminishing step sizes. For unknown growth degree $m^*$, we introduce a directional Chebyshev-node estimator with truncation-and-noise error bounds, exact local identification of $m^*$, and finite-time locking to $m^*$. Numerical experiments on $m = 4, 6, 8, 10$ (including nonzero $J(\x^*)$), coupled 2D and 8D quartics, unknown-$m$ adaptation, and comparisons against a model-dependent third-order regularized tensor method validate the new optimization paradigm.
\end{abstract}



\section{Introduction}\label{sec:intro}

We consider the unconstrained smooth minimization problem
\begin{equation}\label{eq:opt_problem}
  \min_{\x \in \R^n} J(\x),
\end{equation}
in the zeroth-order (i.e., derivative-free) setting where only scalar function values $J(\x)$ are available and no gradients or higher-order derivatives are computed or needed. Our focus is on objectives with a local growth rate of even degree $m \ge 2$ near a minimizer $\x^* \in \R^n$, that is, $J(\x) - J(\x^*) \asymp \|\x - \x^*\|^m$. Standard quadratic growth is $m=2$, but when $m \ge 4$, the minimum $\x^*$ is \emph{flat-bottomed} (higher-order, non-quadratic degenerate), so both the gradient and Hessian vanish at $\x^*$, whereas the $(m-1)$th directional derivative $D_{\vv}^{m-1} J(\x)$ along a unit direction $\vv \in \Sphere^{n-1}$ (where $\Sphere^{n-1}$ is the unit sphere in $\R^n$ and $D_{\vv}^k J$ denotes the $k$th-order directional derivative along $\vv$, defined formally in \cref{eq:dir_deriv_def}) remains locally linear in $\x - \x^*$. We therefore construct a discrete-time non-commutative Heun update proportional to $-(D_{\vv}^{m-1} J(\x))\vv$ via tools and concepts, relatively unfamiliar in traditional optimization, based on iterated Lie brackets (from differential geometric control and manifold theory), nested explicit Heun maps, and closed-loop Lyapunov analysis. This enables us to introduce, to the best of our knowledge, the first generalized discrete-time, zeroth-order optimization theory and method with exponential (linear) convergence for objective functions with quadratic, degenerate non-quadratic or unknown growth degree $m$.

\subsection{Motivation}\label{subsec:motivation}
Standard convergence guarantees assume a quadratic nondegenerate minimizer $\x^*$ with $\nabla^2 J(\x^*) \succ \zero$ (i.e., $m=2$), under which gradient methods and first-order non-commutative map algorithms (including zeroth-order methods)~\cite{FeilingBelabbasEbenbauer2022,FeilingZellerEbenbauer2018} converge exponentially (linearly) and Newton's method converges quadratically~\cite{NocedalWright2006}. In many optimization problems, however, such as neural-network training around flat minima~\cite{ForetKleinerMobahiNeyshabur2021,HochreiterSchmidhuber1997,KeskarMudigereNocedalSmelyanskiyTang2017}, quartic polynomial and phase-retrieval problems in engineering, imaging, and optics~\cite{CandesLiSoltanolkotabi2015,DragomirNesterov2025,QiWanYang2004} (and references therein), $\ell_p$-norm regression for $p > 2$~\cite{BubeckCohenLeeLi2018}, higher-degree uniformly convex models~\cite{DoikovNesterov2022}, and extremum-seeking control~\cite{GrushkovskayaEisa2025CDC,GrushkovskayaEisa2026}, $J$ is \emph{non-quadratic, flat-bottomed} of even degree $m \ge 4$:
\begin{equation}\label{eq:flat_growth}
  \alpha_1 \|\x - \x^*\|^m \le J(\x) - J(\x^*) \le \alpha_2 \|\x - \x^*\|^m, \qquad 0 < \alpha_1 \le \alpha_2,
\end{equation}
so $\nabla J(\x^*) = \zero$ and $\nabla^2 J(\x^*) = \zero$. Near $\x^*$, $J$ satisfies a {\L}ojasiewicz inequality $\|\nabla J(\x)\| \ge c_{\mathrm{KL}}(J(\x)-J(\x^*))^{\theta}$ with $c_{\mathrm{KL}} > 0$ and $\theta = 1 - 1/m \in (1/2, 1)$~\cite{BolteDaniilidisLeyMazet2010}, slowing first-order gradient and available zeroth-order methods to polynomial rates $\mathcal{O}(k^{-1/(m-2)})$~\cite{AttouchBolte2009,BolteDaniilidisLeyMazet2010,GrushkovskayaEisa2025CDC,GrushkovskayaEisa2026,GrushkovskayaZuyevEbenbauer2018} while ill-conditioning Newton-type methods~\cite{GrushkovskayaEisa2026,NesterovPolyak2006,NocedalWright2006}. By contrast, differentiating $m - 1$ times restores a locally linear restoring field: in 1D, $J(x) - J(x^*) = c(x-x^*)^m + o(|x-x^*|^m)$ ($c > 0$) gives $J^{(m-1)}(x) = m!\,c(x-x^*) + o(|x-x^*|)$, so $\dot{x} = -J^{(m-1)}(x)$ converges exponentially~\cite{GrushkovskayaEisa2025CDC,GrushkovskayaEisa2026}. For $n \ge 2$ and $m \ge 4$, our analysis additionally requires the restoring-curvature condition \cref{eq:assump_coercivity} (automatic locally when $n = 1$, $m = 2$, or $P_m$ is convex, and strictly weaker than convexity). Our aim then is to approximate this $(m-1)$th-order dynamics directly in discrete time using only scalar evaluations $J(\x)$, avoiding analytical derivative tensors and inner polynomial subproblems~\cite{CartisHauserLiuWelzelZhu2026,DoikovNesterov2022,Nesterov2021,WelzelLiuHauserCartis2025}.

\subsection{Related work}\label{subsec:related}
Three research areas relate closely to this work (\cref{tab:comparison_paradigms}):
\begin{enumerate}
  \item \emph{Higher-order tensor regularization.} Building on cubic regularization~\cite{NesterovPolyak2006}, $p$th-order regularized tensor methods~\cite{CartisHauserLiuWelzelZhu2026,DoikovNesterov2022,Nesterov2021,WelzelLiuHauserCartis2025} reach local superlinear convergence on degree-$q$ uniformly convex objectives when $p > q - 1$, using analytical derivative tensors up to order $p$, $\mathcal{O}(n^p)$ model memory, and an inner polynomial subproblem per step. Even inexact, finite-difference, or sketched higher-order tensor variants still assemble an $\mathcal{O}(n^p)$ tensor model (or $\mathcal{O}(n^p)$ derivative samples) and solve an inner regularized polynomial subproblem at every outer step. By contrast, our method requires only black-box scalar evaluations $J(\x)$ with $\mathcal{O}(n)$ dynamic state memory and no inner subproblem.
  \item \emph{Available zeroth-order optimization.} Standard zeroth-order smoothing and quasi-Newton methods~\cite{MarrinanShanbhagYousefian2026} approximate first- or second-order information and therefore stall at the slow polynomial rate $\mathcal{O}(k^{-1/(m-2)})$ for $m \ge 4$. Optimistic hierarchical tree-partitioning algorithms~\cite{Munos2011} achieve exponential decay in objective value on bounded domains only when the local growth order is known, and a slower-than-exponential (sub-exponential) rate when it is unknown. Discrete-time non-commutative map methods~\cite{ChuHuoEbenbauerMa2026,FeilingBelabbasEbenbauer2022,FeilingZellerEbenbauer2018}, introduced in~\cite{FeilingZellerEbenbauer2018} for $m = 2$ via periodic switching between explicit Euler or Heun steps with a moving-average filter and extended to multivariable matrices~\cite{FeilingBelabbasEbenbauer2022} and momentum~\cite{ChuHuoEbenbauerMa2026}, approximate only the first derivative ($m = 2$). Extending them directly to $m \ge 4$ hits two fundamental obstructions: (i)~explicit integrators are not time-symmetric~\cite{HairerLubichWanner2006}, so using a single common step size (or improperly scaled step sizes) in the nested commutators amplifies the forward-backward integration error and can bias or destabilize the update when $J(\x^*) \neq 0$; and (ii)~probing only along coordinate axes misses mixed partial derivatives in $\R^n$ ($n \ge 2$) for $m \ge 4$ and can diverge on coupled objectives. By contrast, our nested non-commutative Heun algorithm overcomes both obstructions via separate step sizes and balanced (isotropic) probing directions, achieving Lyapunov-based exponential convergence in $\|\x_k - \x^*\|$ on unconstrained problems for any even $m \ge 2$ and any $J(\x^*) \in \R$, while identifying an unknown growth degree online when needed.
  \item \emph{Continuous-time, model-free Lie-bracket extremum seeking.} Continuous-time Lie-bracket extremum seeking~\cite{DurrStankovicEbenbauerJohansson2013,EisaPokhrel2023,GrushkovskayaZuyevEbenbauer2018,labar2019newton} was recently generalized to higher-order Lie brackets~\cite{PokhrelEisa2026} and sinusoidal dithers isolating the $(m-1)$th bracket~\cite{GrushkovskayaEisa2025CDC,GrushkovskayaEisa2026}. However, direct discretization into a practical discrete-time zeroth-order optimization method is not straightforward, challenging, and may fail because sinusoidal dithers require high frequencies, large $\varepsilon^{-(m-1)/m}$ amplitudes, and strict non-resonance constraints across coordinates.
\end{enumerate}

\begin{table}[htbp]
\centering
\caption{Optimization paradigms on non-quadratic, degenerate objectives ($J(\x) - J(\x^*) \asymp \|\x - \x^*\|^m$, $m > 2$). Proposed paradigm achieves substantial computational and convergence rate advantages.}\label{tab:comparison_paradigms}
\footnotesize
\setlength{\tabcolsep}{4pt}
\begin{tabular}{@{} >{\raggedright\arraybackslash}p{0.24\textwidth}
                >{\raggedright\arraybackslash}p{0.18\textwidth}
                >{\raggedright\arraybackslash}p{0.28\textwidth}
                >{\raggedright\arraybackslash}p{0.24\textwidth} @{}}
\toprule
\textbf{Method Class} & \textbf{Required Info} & \textbf{Rate ($m>2$) in $\|\x_k-\x^*\|$} & \textbf{Memory / Subproblem} \\
\midrule
1st-order / zeroth-order~\cite{BolteDaniilidisLeyMazet2010,DurrStankovicEbenbauerJohansson2013,GrushkovskayaZuyevEbenbauer2018,FeilingZellerEbenbauer2018,MarrinanShanbhagYousefian2026} & $\nabla J$ or $J(\x)$ & Polynomial $\mathcal{O}(k^{-\frac{1}{m-2}})$ & $\mathcal{O}(n)$; no subproblem \\
Newton / 2nd-order~\cite{NesterovPolyak2006,NocedalWright2006} & $\nabla J, \nabla^2 J$ or $J(\x)$ & Loss of quad.\ conv.; potentially ill-conditioned ($\nabla^2 J(\x^*)=\zero$) & $\mathcal{O}(n^2)$ matrix inversion \\
Tensor ($\mathrm{AR}p$, $p\ge m$)~\cite{Nesterov2021,DoikovNesterov2022,WelzelLiuHauserCartis2025,CartisHauserLiuWelzelZhu2026} & $\nabla J,\dots,\nabla^p J$ & Superlinear (order $\frac{p}{m-1}$) & $\mathcal{O}(n^p)$ + inner subproblem \\
\textbf{Our zeroth-order (Nested Heun)} & \textbf{Scalar $J(\x)$ only} & \textbf{Exp./(lin.)} $\mathcal{O}(\rho^k)$ & \textbf{$\mathcal{O}(n)$; no subproblem} \\
\bottomrule
\end{tabular}
\end{table}

\subsection{Contributions and organization}\label{subsec:contributions}
We introduce the first deterministic discrete-time generalized zeroth-order non-commutative map optimization with guaranteed exponential (linear) convergence, which covers the quadratic ($m = 2$) case, but applies to smooth higher-order degenerate objectives of arbitrary even degree $m \ge 2$ in $\R^n$ ($n \ge 1$), using only scalar evaluations $J(\x)$ and $\mathcal{O}(n)$ state memory (\cref{tab:comparison_paradigms}):
\begin{enumerate}
  \item \emph{Nested non-commutative Heun scheme and consistency.} We construct a depth-$(m-1)$ sign-paired nested Heun cycle, prove uniform consistency in 1D (and along any unit direction in $\R^n$) for all even $m \ge 2$ and any $J(\x^*) \in \R$ under two properly scaled step sizes $\beta = o(\alpha^{(m-1)/3})$ (\cref{thm:consistent_realization}), and prove why equal step sizes ($\beta = \alpha$) fail when $J(\x^*) \neq 0$ for $m \ge 4$ (\cref{thm:reversibility_barrier}).
  \item \emph{Multivariable generalization and probing design.} We compose directional cycles over unit probing matrices $\capw \in \R^{n \times K}$ (\cref{alg:single_loop,lem:multidir_cycle}), characterize descent via $\mathbf{A}_m^{\mathrm{sym}}(\capw) \succ \zero$ (\cref{prop:local_linearization}), exhibit a coupled quartic counterexample where coordinate axes diverge (\cref{prop:coord_axes,ex:coupled_counterexample}), and prove that order-$m$ isotropic matrices recover a scaled gradient of the iterated Laplacian with guaranteed descent (\cref{def:isotropic_W}, \cref{thm:isotropic_W}, and \cref{prop:W_constructions}).
  \item \emph{Online flatness-degree estimation for unknown growth degree $m^*$.} We design a directional Chebyshev-node estimator (\cref{lem:chebyshev_extractor}), prove truncation-and-noise error bounds and exact local identification of $m^*$ (\cref{thm:chebyshev_error,thm:degree_recovery}), and establish finite-time locking to $m^*$ and practical exponential convergence for the adaptive zeroth-order algorithm (\cref{alg:adaptive_m,thm:adaptive_convergence}).
\end{enumerate}

\Cref{sec:prelim,sec:algorithm,sec:multivariable,sec:convergence,sec:unknown_m,sec:experiments,sec:conclusions} present preliminaries, the 1D scheme, the $\R^n$ extension, stability/complexity, unknown-$m$ estimation, experiments, and conclusions; expanded proofs and \cref{app:spherical_moments} are included in this extended version, and codes with a walkthrough tutorial/examples appear in~\cite{abdelfattah2026noncommutative}.

\section{Problem formulation and preliminaries}\label{sec:prelim}

\subsection{Notation}\label{subsec:notation}
Throughout, $\posint_0 := \{0, 1, 2, \dots\}$, $\Id(\x) := \x$ is the identity on $\R^n$, $\|\cdot\|$ is the Euclidean norm, $\operatorname{dist}(\zz, \mathcal{K}) := \inf_{\y \in \mathcal{K}} \|\zz - \y\|$ denotes the Euclidean distance from $\zz \in \R^n$ to a nonempty set $\mathcal{K} \subset \R^n$, $\Sphere^{n-1} := \{\vv \in \R^n : \|\vv\| = 1\}$, $\Ball^n := \{\x \in \R^n : \|\x\| \le 1\}$, and $\Sball_{\x^*}^{\delta} := \{\x \in \R^n : \|\x - \x^*\| \le \delta\}$. Boldface symbols denote vectors, vector fields, and matrices in $\R^n$; lightface symbols denote scalars. For open $X \subset \R^n$, $C^r(X)$ denotes $r$-times continuously differentiable scalar functions on $X$. For $J \in C^k(X)$ and $\vv \in \R^n$, define recursively ($k \ge 2$; reducing to $J^{(k)}(x)$ for $x \in \R, v = 1$) and for smooth $\f, \g : X \to \R^n$ define the Lie bracket ($\ad_{\f}^0\g := \g$, $\ad_{\f}^r\g := [\f, \ad_{\f}^{r-1}\g]$):
\begin{gather}
  D_{\vv}^0 J(\x) := J(\x), \; D_{\vv}^1 J(\x) := \nabla J(\x)^\top \vv, \; D_{\vv}^k J(\x) := \nabla\bigl(D_{\vv}^{k-1} J(\x)\bigr)^\top \vv, \label{eq:dir_deriv_def} \\
  [\f, \g](\x) := D\g(\x)\,\f(\x) - D\f(\x)\,\g(\x). \label{eq:lie_bracket_def}
\end{gather}

\subsection{Objective class}\label{subsec:objective_class}

\begin{assumption}\label{assump:flat_objective}
Let $n \ge 1$, let $m \ge 2$ be an even integer, and let $X \subset \R^n$ be an open set containing $\x^* \in X$. Assume that $J \in C^{m+2}(X)$ and that there exist $\delta_0 > 0$ with $\Sball_{\x^*}^{\delta_0} \subset X$ and constants $0 < \alpha_1 \le \alpha_2$ and $\mu_0 > 0$ such that, for all $\x \in \Sball_{\x^*}^{\delta_0}$,
\begin{align}
  \alpha_1 \|\x - \x^*\|^m \le J(\x) - J(\x^*) &\le \alpha_2 \|\x - \x^*\|^m, \label{eq:assump_flat_bounds} \\
  \nabla\bigl(\Delta^{\frac{m}{2}-1} J(\x)\bigr)^\top (\x - \x^*) &\ge \mu_0 \|\x - \x^*\|^2, \label{eq:assump_coercivity}
\end{align}
where $\Delta := \sum_{i=1}^n \partial_{x_i}^2$ with $\Delta^0 J := J$. For $n = 1$, \cref{eq:assump_coercivity} reduces to $(x - x^*)J^{(m-1)}(x) \ge \mu_0 (x - x^*)^2$; for $m = 2$, it reduces to $\nabla J(\x)^\top(\x - \x^*) \ge \mu_0\|\x - \x^*\|^2$.
\end{assumption}

Under \cref{assump:flat_objective}, all partial derivatives of orders $1$ to $m - 1$ vanish at $\x^*$, and the leading homogeneous Taylor polynomial
\begin{equation}\label{eq:leading_jet}
  P_m(\zz) := \frac{1}{m!} D_{\zz}^m J(\x^*), \qquad \zz := \x - \x^*,
\end{equation}
satisfies $\alpha_1 \|\zz\|^m \le P_m(\zz) \le \alpha_2 \|\zz\|^m$ with $J(\x^*+\zz) - J(\x^*) = P_m(\zz) + \mathcal{O}(\|\zz\|^{m+1})$. We do not assume $J(\x^*) = 0$, polynomial structure, or coordinate separability; in particular, locally uniformly convex objectives of degree $m$~\cite{DoikovNesterov2022,WelzelLiuHauserCartis2025} are included.

\begin{remark}\label{rem:assump_automatic}
Because $J \in C^{m+2}(X)$ and $\nabla(\Delta^{\frac{m}{2}-1} J(\x^*)) = \zero$, it follows that $\|\nabla(\Delta^{\frac{m}{2}-1} J(\x))\| \le L_0 \|\x - \x^*\|$ on $\Sball_{\x^*}^{\delta_0}$. Moreover, \cref{eq:assump_coercivity} follows locally from \cref{eq:assump_flat_bounds} if $n = 1$, $m = 2$, or $P_m$ is convex on $\R^n$ (\cref{thm:isotropic_W}(c)); imposing it on $\Sball_{\x^*}^{\delta_0}$ prevents spurious equilibria of the higher-order update field $\nabla(\Delta^{\frac{m}{2}-1} J)$ and is strictly weaker than convexity (e.g., \cref{ex:coupled_counterexample}).
\end{remark}

\subsection{Iterated Lie brackets}\label{subsec:lie_brackets}
Differential geometric control and manifold theory~\cite{agrachev2004control,BulloLewis2005,Sussmann1987} provide standard tools for designing control-affine systems; higher-order iterated Lie brackets were recently generalized to approximate and average such systems, including model-free extremum seeking~\cite{PokhrelEisa2026} (expanded in~\cite{GrushkovskayaEisa2025CDC,GrushkovskayaEisa2026}). As shown for example in first-order Lie-bracket extremum seeking~\cite{DurrStankovicEbenbauerJohansson2013,EisaPokhrel2023,GrushkovskayaZuyevEbenbauer2018} and corresponding discrete-time non-commutative maps~\cite{FeilingBelabbasEbenbauer2022,FeilingZellerEbenbauer2018}, switching between elementary fields generates Lie-bracket descent directions using only scalar evaluations of $J$. Fix $\vv \in \Sphere^{n-1}$ and define on $X \subset \R^n$ (reducing to $E_1(x)=1$, $D_{J,1}(x)=-J(x)$ in 1D):
\begin{equation}\label{eq:canonical_fields}
  \E_{\vv}(\x) := \vv, \qquad \D_{J,\vv}(\x) := -J(\x)\,\vv.
\end{equation}
Both vector fields are parallel to $\vv$, so any flow or discrete update generated by $\pm\E_{\vv}$ and $\pm\D_{J,\vv}$ from $\x$ remains on the line $\{\x + s\vv : s \in \R\}$.

\begin{lemma}\label{lem:iterated_brackets}
Let $n \ge 1$, let $X \subset \R^n$ be open, let $J \in C^r(X)$, and let $\vv \in \Sphere^{n-1}$. For every integer $r \ge 1$ and every $\x \in X$,
\begin{equation}\label{eq:iterated_bracket_formula}
  \ad_{\E_{\vv}}^r \D_{J,\vv}(\x) = -\bigl(D_{\vv}^r J(\x)\bigr)\,\vv.
\end{equation}
Moreover, if $r \ge 1$ is odd, then
\begin{equation}\label{eq:antipodal_bracket_invariance}
  \ad_{-\E_{\vv}}^r (-\D_{J,\vv})(\x) = (-1)^{r+1} \ad_{\E_{\vv}}^r \D_{J,\vv}(\x) = -\bigl(D_{\vv}^r J(\x)\bigr)\,\vv.
\end{equation}
\end{lemma}

\begin{proof}
Since $D\E_{\vv} = \zero$ and $D(\D_{J,\vv})(\x) = -\vv\,\nabla J(\x)^\top$, \cref{eq:lie_bracket_def,eq:dir_deriv_def} give $\ad_{\E_{\vv}}^1 \D_{J,\vv}(\x) = -(D_{\vv}^1 J(\x))\vv$. For $r \ge 2$, assuming $\g_{r-1}(\x) := \ad_{\E_{\vv}}^{r-1}\D_{J,\vv}(\x) = -(D_{\vv}^{r-1} J(\x))\vv$ gives $\ad_{\E_{\vv}}^r \D_{J,\vv}(\x) = D\g_{r-1}(\x)\,\E_{\vv}(\x) = -(D_{\vv}^r J(\x))\vv$, proving \cref{eq:iterated_bracket_formula}. Bilinearity and $(-1)^{r+1} = 1$ for odd $r$ give \cref{eq:antipodal_bracket_invariance}.
\end{proof}

Under \cref{assump:flat_objective}, taking $r = m - 1$ gives $\ad_{\E_{\vv}}^{m-1}\D_{J,\vv}(\x) = -(D_{\vv}^{m-1}J(\x))\vv$, reducing in 1D to $-J^{(m-1)}(x) = -m!\,P_m(1)(x-x^*) + \mathcal{O}(|x-x^*|^2)$.

\subsection{Explicit Euler and Heun maps}\label{subsec:euler_heun}
Let $\Phi_{\g}^\tau$ denote the analytical time-$\tau$ flow of $\dot{\x} = \g(\x)$, so $\Phi_{\E_{\vv}}^\tau(\x) = \x + \tau \vv$. For $\g = \pm \D_{J,\vv}$, we use one explicit Euler or Heun step~\cite{FeilingZellerEbenbauer2018}:
\begin{equation}\label{eq:heun_map}
  \mathcal{E}_{\g}^\tau(\x) := \x + \tau \g(\x), \qquad
  \mathcal{H}_{\g}^\tau(\x) := \x + \tfrac{\tau}{2}\bigl(\g(\x) + \g(\x + \tau \g(\x))\bigr).
\end{equation}
Unlike the continuous flow ($\Phi_{-\g}^\beta \circ \Phi_{\g}^\beta = \Id$), explicit Euler and Heun are not time-symmetric~\cite{HairerLubichWanner2006}; the next lemma gives their forward-backward errors and modified-field expansion.

\begin{lemma}\label{lem:reversibility_defect}
Let $n \ge 1$, let $X \subset \R^n$ be open, let $J \in C^4(X)$, let $\vv \in \Sphere^{n-1}$, and let $\mathcal{K} \subset X$ be compact. As $\beta \to 0^+$, the following expansions hold uniformly for $\x \in \mathcal{K}$:
\begin{enumerate}
  \item[(a)] For the explicit Euler map $\mathcal{E}_{\g}^\tau$ in \cref{eq:heun_map},
  \begin{equation}\label{eq:euler_rev_defect}
    \bigl(\mathcal{E}_{-\D_{J,\vv}}^\beta \circ \mathcal{E}_{\D_{J,\vv}}^\beta\bigr)(\x)
    = \x - \beta^2 J(\x)\bigl(D_{\vv} J(\x)\bigr)\,\vv + \mathcal{O}(\beta^3).
  \end{equation}
  \item[(b)] For the explicit Heun map \cref{eq:heun_map},
  \begin{equation}\label{eq:heun_rev_defect}
  \begin{split}
    \bigl(\mathcal{H}_{-\D_{J,\vv}}^\beta \circ \mathcal{H}_{\D_{J,\vv}}^\beta\bigr)(\x)
    &= \x + \beta^4 \coord_{\vv}(\x) + \mathcal{O}(\beta^5), \\
    \bigl(\mathcal{H}_{\D_{J,\vv}}^\beta \circ \mathcal{H}_{-\D_{J,\vv}}^\beta\bigr)(\x)
    &= \x + \beta^4 \coord_{\vv}(\x) + \mathcal{O}(\beta^5),
 \end{split}
  \end{equation}
  where
  \begin{equation}\label{eq:erev_def}
    \coord_{\vv}(\x) := \frac{1}{4}\,J(\x)\bigl(D_{\vv} J(\x)\bigr)\Bigl(\bigl(D_{\vv} J(\x)\bigr)^2 - J(\x)\,D_{\vv}^2 J(\x)\Bigr)\,\vv.
  \end{equation}
  \item[(c)] For $\widetilde{\D}_{J,\vv}^{\beta}(\x) := \D_{J,\vv}(\x) + \beta^2 \boldsymbol{\psi}_{3,\vv}(\x)$ with
  \begin{equation}\label{eq:modified_field}
    \boldsymbol{\psi}_{3,\vv}(\x) := \left(\frac{1}{6}\,J(\x)\bigl(D_{\vv} J(\x)\bigr)^2 - \frac{1}{12}\,J(\x)^2 D_{\vv}^2 J(\x)\right) \vv,
  \end{equation}
  the explicit Heun maps satisfy
  \begin{equation}\label{eq:heun_modified_flow}
    \mathcal{H}_{\pm \D_{J,\vv}}^\beta(\x) = \Phi_{\pm \widetilde{\D}_{J,\vv}^\beta}^\beta(\x) + \mathcal{O}(\beta^4).
  \end{equation}
\end{enumerate}
\end{lemma}

\begin{proof}
Fix $\x \in \mathcal{K}$ and set $f(s) := -J(\x + s\vv)$, so $f^{(k)}(0) = -D_{\vv}^k J(\x)$ ($0 \le k \le 4$; argument $0$ suppressed below), $\mathcal{E}_{\pm \D_{J,\vv}}^\beta(\x) = \x + \mathcal{E}_{\pm f}^\beta(0)\vv$, and $\mathcal{H}_{\pm \D_{J,\vv}}^\beta(\x) = \x + \mathcal{H}_{\pm f}^\beta(0)\vv$. Choose $r_0 > 0$ such that $\mathcal{K}_1 := \{\zz \in \R^n : \operatorname{dist}(\zz, \mathcal{K}) \le r_0\} \subset X$ is compact and let $M_J := \sup_{\mathcal{K}_1}|J|$; for $\beta M_J \le r_0/2$, all evaluation points lie in $\mathcal{K}_1$, giving uniform remainders via $J \in C^4(X)$.

(a)~By \cref{eq:heun_map}, $\mathcal{E}_{-f}^\beta(\mathcal{E}_f^\beta(0)) = \beta f - \beta f(\beta f) = -\beta^2 f' f + \mathcal{O}(\beta^3)$, proving \cref{eq:euler_rev_defect}.

(b)~Taylor expanding $y := \mathcal{H}_f^\beta(0) = \frac{\beta}{2}(f + f(\beta f))$ around $0$ gives
\begin{equation}\label{eq:heun_forward_exp}
  y = \beta f + \frac{\beta^2}{2} f' f + \frac{\beta^3}{4} f'' f^2 + \frac{\beta^4}{12} f''' f^3 + \mathcal{O}(\beta^5).
\end{equation}
Expanding $f(y)$ around $0$ using \cref{eq:heun_forward_exp} gives
\begin{equation*}
  f(y) = f + \beta f' f + \frac{\beta^2}{2}\bigl((f')^2 f + f'' f^2\bigr) + \beta^3\left(\frac{3}{4} f' f'' f^2 + \frac{1}{6} f''' f^3\right) + \mathcal{O}(\beta^4).
\end{equation*}
Hence $\delta := y - \beta f(y)$ satisfies
\begin{equation*}
  \delta = -\frac{\beta^2}{2} f' f - \beta^3\left(\frac{1}{2}(f')^2 f + \frac{1}{4} f'' f^2\right) + \mathcal{O}(\beta^4),
\end{equation*}
and thus
\begin{equation*}
  f(y - \beta f(y)) = f(\delta) = f - \frac{\beta^2}{2}(f')^2 f - \beta^3\left(\frac{1}{2}(f')^3 f + \frac{1}{4} f' f'' f^2\right) + \mathcal{O}(\beta^4).
\end{equation*}
Substituting $f(y) + f(y - \beta f(y))$ into $\mathcal{H}_{-f}^\beta(y) = y - \frac{\beta}{2}\bigl(f(y) + f(y - \beta f(y))\bigr)$, all terms of orders $\beta$, $\beta^2$, and $\beta^3$ cancel, leaving the $\beta^4$ coefficient
\begin{equation*}
  \frac{1}{12} f''' f^3 - \frac{1}{2}\left(\frac{1}{2} f' f'' f^2 - \frac{1}{2}(f')^3 f + \frac{1}{6} f''' f^3\right) = \frac{1}{4} f f'\bigl((f')^2 - f f''\bigr).
\end{equation*}
Substituting $f = -J$, $f' = -D_{\vv} J$, and $f'' = -D_{\vv}^2 J$ gives \cref{eq:heun_rev_defect}--\cref{eq:erev_def}. Replacing $f$ by $-f$ leaves $\frac{1}{4} f f'((f')^2 - f f'')$ unchanged, proving the second identity in \cref{eq:heun_rev_defect}.

(c)~For any $C^1$ scalar $\psi$ near $0$, backward error analysis~\cite[Chapter~IX]{HairerLubichWanner2006} gives $\Phi_{f + \beta^2 \psi}^\beta(0) = \beta f + \frac{\beta^2}{2} f' f + \beta^3(\frac{1}{6}(f')^2 f + \frac{1}{6} f'' f^2 + \psi(0)) + \mathcal{O}(\beta^4)$. Equating $\mathcal{O}(\beta^3)$ terms with \cref{eq:heun_forward_exp} gives $\psi(0) = \frac{1}{12}f'' f^2 - \frac{1}{6}(f')^2 f$ (odd in $f$, hence valid for $\pm f$), proving \cref{eq:modified_field}--\cref{eq:heun_modified_flow}.
\end{proof}

\begin{remark}\label{rem:c4_vs_cm2}
\Cref{lem:reversibility_defect} uses only $J \in C^4(X)$ (satisfied by \cref{assump:flat_objective} since $C^{m+2}(X) \subset C^4(X)$ for even $m \ge 2$). The extra $m - 2$ derivatives in \cref{assump:flat_objective} are used in \cref{thm:consistent_realization} to differentiate $J$ up to order $m + 2$ and $\boldsymbol{\psi}_{3,\vv}$ up to order $m$.
\end{remark}

\section{One-dimensional algorithm and consistency}\label{sec:algorithm}

We construct the recursive switching sequence of depth $m - 1$ for any even flatness degree $m \ge 2$ in 1D ($x \in \R$), establish its discrete consistency under explicit Heun steps, and prove why separate step sizes $(\alpha, \beta)$ are required if $J(x^*) \neq 0$.

\subsection{Recursive switching sequences}\label{subsec:recursive_words}
Fix an exploration step size $\alpha > 0$ and a separate objective step size $\beta > 0$ with half-step $\tilde{\beta} := \beta/2$. We represent a sequence of $L$ elementary steps in $\R$ by a switching table $P \in \R^{L \times 3}$, where each row $(u_{1,j}, u_{2,j}, \tau_j)$ has one control in $\{-1, +1\}$ and the other $0$, and executes either an exploration stage $x \mapsto x + u_{1,j}\tau_j$ (when $u_{2,j} = 0$, $\tau_j \in \{\alpha/2, \alpha\}$) or an objective Heun stage $\mathcal{H}_{u_{2,j} D_{J,1}}^{\tau_j}$ along $D_{J,1}(x) = -J(x)$ (when $u_{1,j} = 0$, $\tau_j = \tilde{\beta}$). Let $\mathcal{M}_1(P)$ denote the composite map applying rows $1$ through $L$ sequentially, and define the \emph{reversed sign-flipped table} $P^{-1} \in \R^{L \times 3}$ by
\begin{equation}\label{eq:group_inverse_table}
  (P^{-1})_j := \bigl(-u_{1,L+1-j},\; -u_{2,L+1-j},\; \tau_{L+1-j}\bigr), \quad j = 1, \dots, L.
\end{equation}
For continuous-time flows, $\mathcal{M}_1(P^{-1}) = \mathcal{M}_1(P)^{-1}$. We define the centered nested tables $P_1, \dots, P_{m-1}$ recursively ($r = 2, \dots, m - 1$):

\noindent
\begin{minipage}[c]{0.48\textwidth}
\begin{equation}\label{eq:level1_centered}
  P_1(\alpha, \tilde{\beta}) := \begin{bmatrix}
    +1 & 0 & \alpha/2 \\
    0 & +1 & \tilde{\beta} \\
    -1 & 0 & \alpha \\
    0 & -1 & \tilde{\beta} \\
    +1 & 0 & \alpha/2
  \end{bmatrix},
\end{equation}
\end{minipage}\hfill
\begin{minipage}[c]{0.48\textwidth}
\begin{equation}\label{eq:levelr_centered}
  P_r(\alpha, \tilde{\beta}) := \begin{bmatrix}
    +1 & 0 & \alpha/2 \\
    \multicolumn{3}{c}{P_{r-1}} \\
    -1 & 0 & \alpha \\
    \multicolumn{3}{c}{P_{r-1}^{-1}} \\
    +1 & 0 & \alpha/2
  \end{bmatrix},
\end{equation}
\end{minipage}

\begin{figure}[htbp]
  \centering
  \begin{minipage}[c]{0.48\textwidth}
\centering
\resizebox{\linewidth}{!}{%
\begin{tikzpicture}[
    scale=0.80,
    >=Stealth,
    Ecolor/.style={draw=orange!90!red, text=orange!80!black},
    Dcolor/.style={draw=teal!75!green!90!black, text=teal!65!green!85!black},
    Ccolor/.style={draw=blue!75!black, text=blue!75!black},
    Netcolor/.style={draw=red!80!black, text=red!80!black},
    outer_flow/.style={->, >={Stealth[length=7.0pt,width=4.8pt,bend]}, line width=1.6pt},
    inner_flow/.style={->, >={Stealth[length=5.2pt,width=3.8pt,bend]}, line width=1.2pt},
    eff_flow/.style={->, >={Stealth[length=5.5pt,width=4.2pt,bend]}, line width=1.1pt, densely dashed},
    net_flow/.style={->, >={Stealth[length=6.0pt,width=4.5pt]}, line width=1.3pt, densely dashed},
    outer_node/.style={circle, draw=black, fill=white, line width=1.15pt, inner sep=2.2pt},
    inner_node/.style={circle, draw=black!85, fill=white, line width=0.95pt, inner sep=1.7pt},
    lbl/.style={font=\footnotesize},
    ilbl/.style={font=\scriptsize}
]

    \node[outer_node, label={[lbl]below right:$\x_0$}] (X0) at (0.8, -1.4) {};
    \node[outer_node, label={[lbl]below right:$\x_1$}] (X1) at (3.0, 1.4) {};

    \node[inner_node, label={[ilbl]right:$\x_2$}]      (X2) at (5.1, 2.1) {};
    \node[inner_node, label={[ilbl]above:$\x_3$}]      (X3) at (4.2, 4.2) {};
    \node[inner_node, label={[ilbl]above left:$\x_4$}] (X4) at (2.1, 3.5) {};
    \node[outer_node, label={[lbl]right=2pt:$\x_5$}]   (X5) at (1.3, 2.2) {};

    \node[outer_node, label={[lbl]right=2pt:$\x_6$}]   (X6) at (-0.9, -0.5) {};

    \node[inner_node, label={[ilbl]above left:$\x_7$}] (X7) at (-2.8, -0.1) {};
    \node[inner_node, label={[ilbl]left:$\x_8$}]       (X8) at (-3.6, -2.2) {};
    \node[inner_node, label={[ilbl]below:$\x_9$}]      (X9) at (-1.5, -3.0) {};
    \node[outer_node, label={[lbl]left=2pt:$\x_{10}$}] (X10) at (-0.4, -2.2) {};

    \draw[outer_flow, Ecolor] (X0) to[bend right=10]
        node[midway, below right=2pt, lbl] {$\Phi_{\E_{\vv}}^{\alpha}$} (X1);

    \draw[inner_flow, Ecolor] (X1) to[bend right=15]
        node[midway, below right=-1pt, ilbl] {$\Phi_{\E_{\vv}}^{\alpha}$} (X2);
    \draw[inner_flow, Dcolor] (X2) to[bend right=15]
        node[midway, above right=-1pt, ilbl] {$\mathcal{H}_{\D_{J,\vv}}^{\tilde{\beta}}$} (X3);
    \draw[inner_flow, Ecolor] (X3) to[bend right=15]
        node[midway, above left=-1pt, ilbl] {$\Phi_{-\E_{\vv}}^{\alpha}$} (X4);
    \draw[inner_flow, Dcolor] (X4) to[bend right=12]
        node[midway, left=2pt, ilbl] {$\mathcal{H}_{-\D_{J,\vv}}^{\tilde{\beta}}$} (X5);

    \draw[eff_flow, Ccolor] (X1) to[bend left=12]
        node[midway, below left=0pt, lbl] {$\mathcal{C}_{1,\vv}^{\alpha,\tilde{\beta}}$} (X5);

    \draw[outer_flow, Ecolor] (X5) to[bend right=10]
        node[midway, above left=2pt, lbl] {$\Phi_{-\E_{\vv}}^{\alpha}$} (X6);

    \draw[inner_flow, Dcolor] (X6) to[bend right=15]
        node[midway, above=2pt, ilbl] {$\mathcal{H}_{\D_{J,\vv}}^{\tilde{\beta}}$} (X7);
    \draw[inner_flow, Ecolor] (X7) to[bend right=15]
        node[midway, above left=-1pt, ilbl] {$\Phi_{\E_{\vv}}^{\alpha}$} (X8);
    \draw[inner_flow, Dcolor] (X8) to[bend right=15]
        node[midway, below left=-1pt, ilbl] {$\mathcal{H}_{-\D_{J,\vv}}^{\tilde{\beta}}$} (X9);
    \draw[inner_flow, Ecolor] (X9) to[bend right=12]
        node[midway, below right=2pt, ilbl] {$\Phi_{-\E_{\vv}}^{\alpha}$} (X10);

    \draw[eff_flow, Ccolor] (X6) to[bend left=12]
        node[midway, below left=1pt, lbl] {$\widetilde{\mathcal{C}}_{1,\vv}^{-1}$} (X10);

    \draw[net_flow, Netcolor] (X0) -- (X10)
        node[midway, below right=5pt, xshift=4pt, lbl] {$\tilde{\beta}\alpha^2\,\ad_{\E_{\vv}}^2 \D_{J,\vv}(\x_0)$};

\end{tikzpicture}%
}
  \end{minipage}
  \hfill
  \begin{minipage}[c]{0.48\textwidth}
\caption{Geometric mechanism of the two-level nested non-commutative map ($\x_0 \to \x_1 \to \dots \to \x_{10}$) along $\vv \in \Sphere^{n-1}$ with exploration step $\alpha$ and objective half-step $\tilde{\beta} = \beta/2$. Two outer exploration shifts $\Phi_{\pm \E_{\vv}}^{\alpha}$ (Flows~$1$ and~$6$, orange) are interleaved with the $4$-step forward inner commutator $\mathcal{C}_{1,\vv}^{\alpha,\tilde{\beta}}$ (Flows~$2$--$5$) and its $4$-step reversed sign-flipped counterpart $\widetilde{\mathcal{C}}_{1,\vv}^{-1}$ from \cref{eq:group_inverse_table} (Flows~$7$--$10$). By \cref{lem:iterated_brackets}, the net displacement from $\x_0$ to $\x_{10}$ cancels the first-order bracket and isolates the second-order iterated Lie bracket $\tilde{\beta}\alpha^2\,\ad_{\E_{\vv}}^2 \D_{J,\vv}(\x_0) = -\tilde{\beta}\alpha^2\,(D_{\vv}^2 J(\x_0))\vv$; centered shifts at $\pm\alpha/2$ in \cref{eq:level1_centered}--\cref{eq:C1_map} symmetrize the basepoint around $\x_0$.}
\label{fig:ten_flow_commutator}
  \end{minipage}
\end{figure}
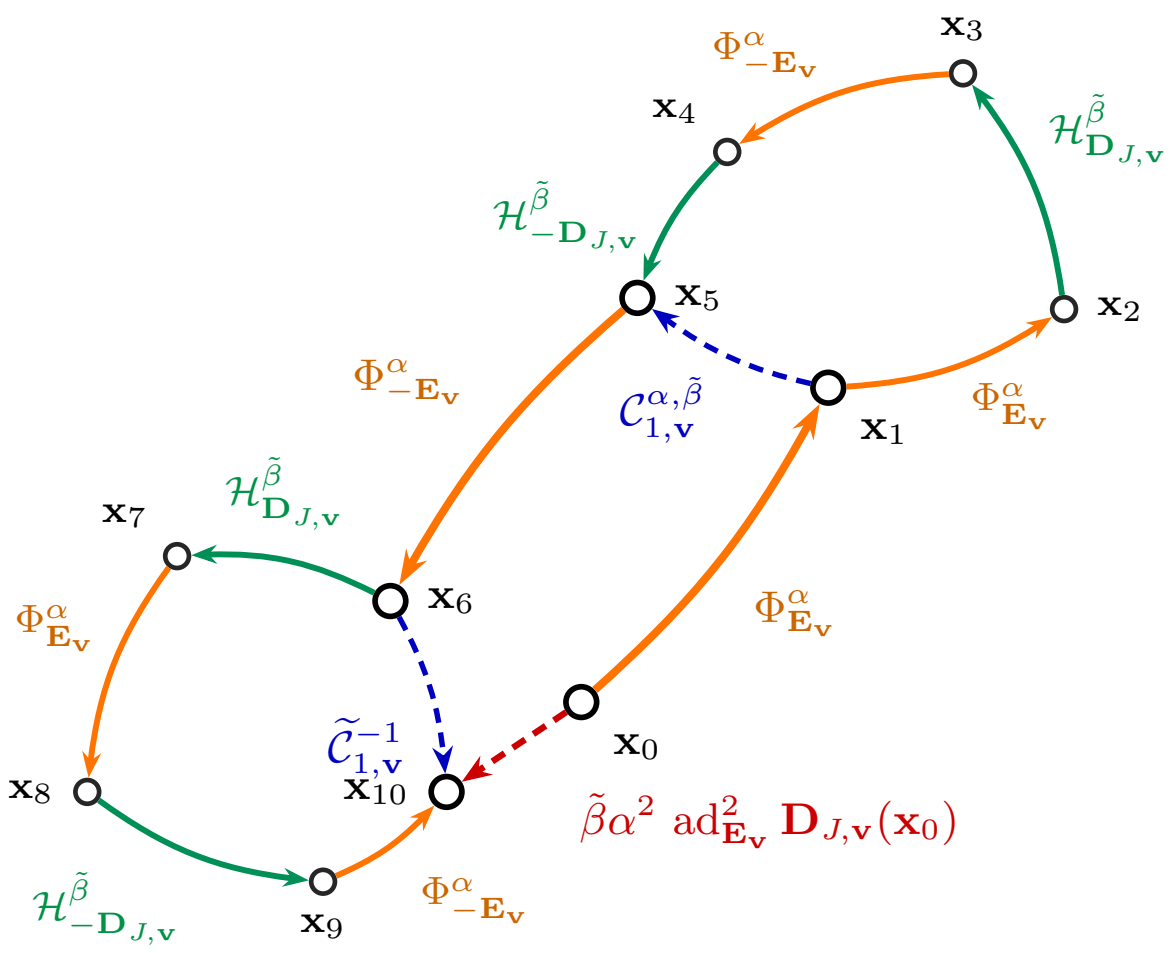

\medskip\noindent
generating the level-$1$ and level-$r$ commutator maps $\mathcal{C}_{r}^{\alpha, \tilde{\beta}} := \mathcal{M}_1(P_r)$ (with $\widetilde{\mathcal{C}}_{r-1}^{-1} := \mathcal{M}_1(P_{r-1}^{-1})$):
\begin{equation}\label{eq:C1_map}
\begin{aligned}
  \mathcal{C}_{1}^{\alpha, \tilde{\beta}} &= \Phi_{E_1}^{\alpha/2} \circ \mathcal{H}_{-D_{J,1}}^{\tilde{\beta}} \circ \Phi_{E_1}^{-\alpha} \circ \mathcal{H}_{D_{J,1}}^{\tilde{\beta}} \circ \Phi_{E_1}^{\alpha/2}, \\
  \mathcal{C}_{r}^{\alpha, \tilde{\beta}} &= \Phi_{E_1}^{\alpha/2} \circ \widetilde{\mathcal{C}}_{r-1}^{-1} \circ \Phi_{E_1}^{-\alpha} \circ \mathcal{C}_{r-1}^{\alpha, \tilde{\beta}} \circ \Phi_{E_1}^{\alpha/2}.
\end{aligned}
\end{equation}
As shown later in \cref{thm:consistent_realization}, this nesting isolates $-J^{(m-1)}(x)$ with unit leading coefficient relative to the effective step size $\heff = \beta \alpha^{m-1}$ (shown for two levels in \cref{fig:ten_flow_commutator}, with code and a step-by-step tutorial from \cref{eq:level1_centered}--\cref{eq:levelr_centered} to \cref{eq:C1_map} in~\cite{abdelfattah2026noncommutative}).

\subsection{Sign-paired cycles}\label{subsec:symmetrization}
A single block $\mathcal{C}_{m-1}^{\alpha, \beta/2}$ retains an $\mathcal{O}(\beta^2 \alpha^{m-1})$ even-order update bias and an $\mathcal{O}(\beta J(x))$ moving-average offset when $J(x^*) \neq 0$. Because $m - 1$ is odd, \cref{eq:antipodal_bracket_invariance} shows that pairing $P_{m-1}(\alpha, \beta/2)$ with its opposite-sign table $-P_{m-1}(\alpha, \beta/2)$ (negating $(u_1, u_2)$ while keeping Column~3 unchanged) preserves the odd-order bracket while canceling both leading even-order errors:
\begin{equation}\label{eq:antipodal_table_map}
  P_{m-1}^{\mathrm{sym}}(\alpha, \beta) := \begin{bmatrix} P_{m-1}(\alpha, \beta/2) \\ -P_{m-1}(\alpha, \beta/2) \end{bmatrix}, \quad
  \mathcal{S}_{m-1}^{\alpha, \beta} := \mathcal{C}_{m-1}^{-\alpha, -\beta/2} \circ \mathcal{C}_{m-1}^{\alpha, \beta/2}.
\end{equation}
Merging adjacent exploration rows $(u_{1,j}, 0, \tau_j)$ into single signed shifts $\sum u_{1,j}\tau_j$ (omitting zero net shifts) preserves $\mathcal{S}_{m-1}^{\alpha, \beta}$ and defines the merged table $\overline{P}_{m-1}^{\mathrm{sym}}(\alpha, \beta) \in \R^{M_{\mathrm{dir}} \times 3}$, where $M_{\mathrm{dir}}$ denotes the resulting number of rows (stages) per direction (given explicitly in \cref{prop:stage_count_symmetry}(a)).

\begin{proposition}\label{prop:stage_count_symmetry}
Let $m \ge 2$ be even, $\alpha > 0$, and $\beta > 0$, and let $L$ denote the row count of a switching table ($L = 2 L_{m-1}$ for $P_{m-1}^{\mathrm{sym}}(\alpha, \beta)$ and $L = M_{\mathrm{dir}}$ for $\overline{P}_{m-1}^{\mathrm{sym}}(\alpha, \beta)$) in $\R$. Then:
\begin{enumerate}
  \item[(a)] Both $P_{m-1}^{\mathrm{sym}}(\alpha, \beta)$ and $\overline{P}_{m-1}^{\mathrm{sym}}(\alpha, \beta)$ contain $2^{m}$ rows with $u_{1,j} = 0$ (objective Heun stages, totaling $2^{m+1}$ evaluations of $J$ per cycle), and $\overline{P}_{m-1}^{\mathrm{sym}}(\alpha, \beta)$ has row count
  \begin{equation}\label{eq:exact_stage_count}
    M_{\mathrm{dir}} = \begin{cases}
      8, & m = 2, \\
      2^{m+1} + 1, & m \ge 4\ \text{even}.
    \end{cases}
  \end{equation}
  \item[(b)] For $s_0 := 0$, $s_j := \sum_{i=1}^j u_{1,i}\tau_i$, $\sigma_0 := 0$, and $\sigma_j := -\sum_{i=1}^j u_{2,i}\tau_i$ ($1 \le j \le L$), both $P_{m-1}^{\mathrm{sym}}(\alpha, \beta)$ and $\overline{P}_{m-1}^{\mathrm{sym}}(\alpha, \beta)$ satisfy $s_L = 0$ and $\sigma_L = 0$.
  \item[(c)] For $P_{m-1}^{\mathrm{sym}}(\alpha, \beta)$ (even $m \ge 2$) and $\overline{P}_{m-1}^{\mathrm{sym}}(\alpha, \beta)$ (even $m \ge 4$),
  \begin{equation}\label{eq:zero_mean_shifts}
    \frac{1}{L} \sum_{j=0}^{L-1} s_j = 0, \qquad
    \frac{1}{L} \sum_{j=0}^{L-1} \sigma_j = 0.
  \end{equation}
\end{enumerate}
\end{proposition}

\begin{proof}
For each $r \in \{1, \dots, m - 1\}$, let $L_r$ be the row count of $P_r$, and let $a_r, b_r$ denote its leading and trailing exploration shifts. By induction on \cref{eq:level1_centered}--\cref{eq:levelr_centered}, $P_1$ has $2 = 2^1$ objective Heun stages and $P_r$ contains $P_{r-1}$ and $P_{r-1}^{-1}$, so $P_r$ has $2 \cdot 2^{r-1} = 2^r$ objective Heun stages; moreover, by \cref{eq:group_inverse_table}, $\sum_{j=1}^{L_r} u_{1,j}\tau_j = \sum_{j=1}^{L_r} u_{2,j}\tau_j = 0$. Hence $P_{m-1}^{\mathrm{sym}}$ and $\overline{P}_{m-1}^{\mathrm{sym}}$ contain $2 \cdot 2^{m-1} = 2^m$ objective Heun stages ($2^{m+1}$ evaluations of $J$) and satisfy $s_L = \sigma_L = 0$, proving~(b). Inductively, $a_1 = b_1 = \frac{\alpha}{2}$, $a_r = \frac{\alpha}{2} + a_{r-1} = \frac{r}{2}\alpha$, and $b_r = \frac{\alpha}{2} - a_{r-1} = \frac{2-r}{2}\alpha$. At each level $r \ge 2$, the interior merged shift between $P_{r-1}$ and $P_{r-1}^{-1}$ is $b_{r-1} - \alpha - b_{r-1} = -\alpha \neq 0$, whereas the boundary shift between $P_{m-1}$ and $-P_{m-1}$ is $b_{m-1} - a_{m-1} = (2 - m)\alpha$, which vanishes iff $m = 2$, giving \cref{eq:exact_stage_count} and~(a). For~(c), in $P_{m-1}^{\mathrm{sym}}$ ($L = 2 L_{m-1}$), \cref{eq:antipodal_table_map} and $s_{L_{m-1}} = \sigma_{L_{m-1}} = 0$ give $(s_{L_{m-1} + j}, \sigma_{L_{m-1} + j}) = (-s_j, -\sigma_j)$ for $0 \le j < L_{m-1}$, so $\sum_{j=0}^{L-1} s_j = \sum_{j=0}^{L_{m-1}-1}(s_j + s_{L_{m-1}+j}) = 0$ and likewise $\sum_{j=0}^{L-1} \sigma_j = 0$. In $\overline{P}_{m-1}^{\mathrm{sym}}$ for even $m \ge 4$ ($L = 2^{m+1} + 1$), $s_0 = \sigma_0 = 0$ and $(s_{2^m + j}, \sigma_{2^m + j}) = (-s_j, -\sigma_j)$ for $1 \le j \le 2^m$, so $\sum_{j=0}^{2^{m+1}} s_j = s_0 + \sum_{j=1}^{2^m}(s_j + s_{2^m+j}) = 0$ and likewise $\sum_{j=0}^{2^{m+1}} \sigma_j = 0$, proving \cref{eq:zero_mean_shifts}.
\end{proof}

For example, $M_{\mathrm{dir}} = 33, 129, 513, 2049$ for $m = 4, 6, 8, 10$.

\subsection{Consistency analysis of step sizes}\label{subsec:reversibility}
We now prove uniform consistency of $\mathcal{S}_{m-1}^{\alpha, \beta}$ on $\R$ under $\beta = o(\alpha^{(m-1)/3})$ via the Fundamental Theorem of Calculus and centered finite differences, and show that equal step sizes fail for $m \ge 4$ when $J(x^*) \neq 0$.

\begin{theorem}\label{thm:consistent_realization}
Let $X \subset \R$ be open, let $m \ge 2$ be even, $J \in C^{m+2}(X)$, and let $\mathcal{K} \subset X$ be compact. Define the effective step size
\begin{equation}\label{eq:heff_def}
  \heff := \beta \alpha^{m-1}.
\end{equation}
Then there exist constants $\bar{\alpha}, \bar{\beta}, C_R > 0$ such that for all $\alpha \in (0, \bar{\alpha}]$, $\beta \in (0, \bar{\beta}]$, and $x \in \mathcal{K}$,
\begin{equation}\label{eq:consistent_expansion}
  \mathcal{S}_{m-1}^{\alpha, \beta}(x) = x - \heff J^{(m-1)}(x) + R(x; \alpha, \beta),
\end{equation}
where the remainder $R(x; \alpha, \beta) \in \R$ satisfies
\begin{equation}\label{eq:consistent_remainder}
  \bigl|R(x; \alpha, \beta)\bigr| \le C_R\,\heff\,\eta(\alpha, \beta), \quad
  \eta(\alpha, \beta) := \alpha^2 + \alpha\beta + \beta^2 + \frac{\beta^3}{\alpha^{m-1}}.
\end{equation}
In particular, $\lim_{(\alpha,\beta) \to (0,0)} \eta(\alpha, \beta) = 0$ uniformly on $\mathcal{K}$ if $\beta = o\bigl(\alpha^{(m-1)/3}\bigr)$.
\end{theorem}

\begin{proof}
Set $\tilde{\beta} := \beta/2$. Fix $\rho_{\mathcal{K}} > 0$ such that $\mathcal{K}_1 := \{y \in \R : \operatorname{dist}(y, \mathcal{K}) \le \rho_{\mathcal{K}}\} \subset X$ is compact, set $M_J := \sup_{\mathcal{K}_1}|J|$, and choose $\bar{\alpha} \in (0, 1]$ and $\bar{\beta} > 0$ satisfying $\frac{m-1}{2}\bar{\alpha} + 2^{m-1}\bar{\beta} M_J \le \rho_{\mathcal{K}}$. Since the centered exploration offsets satisfy $|s_j| \le \frac{m-1}{2}\alpha$ by induction on \cref{eq:level1_centered}--\cref{eq:levelr_centered} and each of the $2^m$ Heun stages ($\tilde{\beta} = \beta/2$) moves the state (and its inner evaluation) by at most $\frac{\beta}{2} M_J$, induction on the stage index shows that every intermediate iterate and Heun evaluation point starting from $x \in \mathcal{K}$ lies in $\mathcal{K}_1$. For $\psi_{3,1}$ from \cref{lem:reversibility_defect}(c) ($v = 1$) and parameters $(\tau_1, \dots, \tau_{m-1}, t, \gamma)$ near $\zero$, set $F_\gamma := D_{J,1} + \gamma \psi_{3,1}$ and define recursively for $r = 2, \dots, m - 1$:
\begin{align*}
  \widehat{\mathcal{C}}_{1}^{\tau_1, t, \gamma}
  &:= \Phi_{E_1}^{\tau_1/2} \circ \Phi_{-F_\gamma}^{t} \circ \Phi_{E_1}^{-\tau_1} \circ \Phi_{F_\gamma}^{t} \circ \Phi_{E_1}^{\tau_1/2}, \\
  \widehat{\mathcal{C}}_{r}^{\tau_1,\dots,\tau_r, t, \gamma}
  &:= \Phi_{E_1}^{\tau_r/2} \circ \bigl(\widehat{\mathcal{C}}_{r-1}^{\tau_1,\dots,\tau_{r-1}, t, \gamma}\bigr)^{-1} \circ \Phi_{E_1}^{-\tau_r} \circ \widehat{\mathcal{C}}_{r-1}^{\tau_1,\dots,\tau_{r-1}, t, \gamma} \circ \Phi_{E_1}^{\tau_r/2}.
\end{align*}
Set $\widehat{\mathcal{C}}_{m-1}^{\alpha, \tilde{\beta}} := \widehat{\mathcal{C}}_{m-1}^{\alpha,\dots,\alpha, \tilde{\beta}, \tilde{\beta}^2}$ and $\widehat{\mathcal{S}}_{m-1}^{\alpha, \beta} := \widehat{\mathcal{C}}_{m-1}^{-\alpha, -\tilde{\beta}} \circ \widehat{\mathcal{C}}_{m-1}^{\alpha, \tilde{\beta}}$ (using $F_{\tilde{\beta}^2} = \widetilde{D}_{J,1}^{\tilde{\beta}}$ and $\Phi_{-F_{\tilde{\beta}^2}}^{\tilde{\beta}} = \Phi_{F_{(-\tilde{\beta})^2}}^{-\tilde{\beta}}$). Let $k := 2^{m}$ (\cref{prop:stage_count_symmetry}(a)), and for $j \in \{0, \dots, k\}$ let $H_j$ use $\mathcal{H}_{\pm D_{J,1}}^{\tilde{\beta}}$ in the first $j$ objective stages and $\Phi_{\pm F_{\tilde{\beta}^2}}^{\tilde{\beta}}$ in the remaining $k - j$ (so $H_0 = \widehat{\mathcal{S}}_{m-1}^{\alpha,\beta}$, $H_k = \mathcal{S}_{m-1}^{\alpha,\beta}$). On $\mathcal{K}_1$, set $L_J := \sup_{\mathcal{K}_1}|J'|$ and $L_F := \sup_{\mathcal{K}_1}|F_{\tilde{\beta}^2}'|$. Shifts are isometries, Heun stages have Lipschitz constant $1 + \tilde{\beta} L_J + \frac{1}{2}\tilde{\beta}^2 L_J^2$, and modified-flow stages have Lipschitz constant $e^{\tilde{\beta} L_F}$ (Gr\"onwall), so each $\mathcal{O}(\tilde{\beta}^4)$ local discrepancy (\cref{lem:reversibility_defect}(c)) propagates with factor at most $(1 + C_L \tilde{\beta})^{2^m} = \mathcal{O}(1)$ for some $C_L > 0$. Summing the stagewise differences and applying the triangle inequality gives
\begin{equation}\label{eq:heun_vs_exact_mod}
  \bigl|\mathcal{S}_{m-1}^{\alpha, \beta}(x) - \widehat{\mathcal{S}}_{m-1}^{\alpha, \beta}(x)\bigr|
  = \Bigl|\sum_{j=1}^{k}\bigl(H_j(x) - H_{j-1}(x)\bigr)\Bigr|
  \le C_1 \beta^4 = C_1\,\heff\,\frac{\beta^3}{\alpha^{m-1}}.
\end{equation}

Let $G(x; \tau_1, \dots, \tau_{m-1}, t, \gamma) := \widehat{\mathcal{C}}_{m-1}^{\tau_1, \dots, \tau_{m-1}, t, \gamma}(x) - x$. Since $(\Phi_{F_\gamma}^{t})^{-1} = \Phi_{-F_\gamma}^{t}$,
\begin{equation*}
  G(x; \tau_1, \dots, \tau_{m-1}, t, \gamma) = 0 \quad \text{for } t = 0 \text{ or } \tau_r = 0\ (1 \le r \le m - 1),
\end{equation*}
and $G(\cdot, \gamma) - G(\cdot, 0) = 0$ for $\gamma = 0$, $t = 0$, or $\tau_r = 0$ ($1 \le r \le m - 1$). Iterating $h(s) = s\int_0^1 h'(\theta s)\,d\theta$ in $\tau_1, \dots, \tau_{m-1}, t$ on $G(\cdot, 0)$ (via $D_{J,1} \in C^{m+2}(X)$) and in $\tau_1, \dots, \tau_{m-1}, t, \gamma$ on $G(\cdot, \gamma) - G(\cdot, 0)$ (via $\psi_{3,1} \in C^{m}(X)$), and setting $\tau_r = \alpha$, $t = \tilde{\beta}$, $\gamma = \tilde{\beta}^2$ ($\tilde{\beta}\alpha^{m-1} = \frac{1}{2}\heff$), gives
\begin{equation}\label{eq:half_block_expansion}
  \widehat{\mathcal{C}}_{m-1}^{\alpha, \tilde{\beta}}(x) - x
  = \frac{\heff}{2}\Bigl(q_1(x; \alpha) + \tilde{\beta}\,q_2(x; \alpha) + \tilde{\beta}^2\,q_3(x; \alpha, \tilde{\beta})\Bigr),
\end{equation}
with $q_1, q_2, q_3$ uniformly bounded on $\mathcal{K}$ and $q_1, q_2 \in C^1$. With $(\mathcal{D}_\alpha g)(x) := g(x + \frac{\alpha}{2}) - g(x - \frac{\alpha}{2}) = \alpha g'(x) + \mathcal{O}(\alpha^3)$, the $\mathcal{O}(\tilde{\beta})$ term satisfies $\tilde{\beta}\alpha^{m-1} q_1(x; \alpha) = -\tilde{\beta}(\mathcal{D}_\alpha^{m-1} J)(x) = -\frac{\heff}{2}(J^{(m-1)}(x) + \mathcal{O}(\alpha^2))$ uniformly on $\mathcal{K}$ (using $J \in C^{m+2}(X)$).

Finally, in $\widehat{\mathcal{S}}_{m-1}^{\alpha, \beta} = \widehat{\mathcal{C}}_{m-1}^{-\alpha, -\tilde{\beta}} \circ \widehat{\mathcal{C}}_{m-1}^{\alpha, \tilde{\beta}}$, odd $m - 1$ gives $(-\tilde{\beta})(-\alpha)^{m-1} = \tilde{\beta}\alpha^{m-1}$, $q_1(x; -\alpha) = q_1(x; \alpha)$, and $-\tilde{\beta} q_2(x; -\alpha) + \tilde{\beta} q_2(x; \alpha) = \mathcal{O}(\alpha\beta)$. Hence $\widehat{\mathcal{S}}_{m-1}^{\alpha, \beta}(x) - x = \heff q_1(x; \alpha) + \mathcal{O}(\heff(\alpha\beta + \beta^2 + \heff))$, which combined with $\heff \le \alpha\beta$ (since $\alpha \le \bar{\alpha} \le 1$) and \cref{eq:heun_vs_exact_mod} proves \cref{eq:consistent_expansion}--\cref{eq:consistent_remainder}.
\end{proof}

The scaling $\beta = o(\alpha^{(m-1)/3})$ is necessary: under equal step sizes ($\beta = \alpha$), the fourth-order Heun forward-backward error accumulates and either biases ($m = 4$) or dominates ($m \ge 6$) the signal.

\begin{theorem}\label{thm:reversibility_barrier}
Let $X \subset \R$ be open, let $m \ge 2$ be even, $J \in C^{m+2}(X)$, and let $e_1(x) := \frac{1}{4}J(x)J'(x)\bigl(J'(x)^2 - J(x)J''(x)\bigr)$ denote the scalar coefficient in \cref{eq:erev_def}. For every $x \in X$:
\begin{enumerate}
  \item[(a)] For $\alpha = 0$ and $\beta \to 0^+$,
  \begin{equation}\label{eq:tauE_zero_defect}
    \mathcal{S}_{m-1}^{0, \beta}(x) - x = 2^{m-5}\,\beta^4\,e_1(x) + \mathcal{O}(\beta^5).
  \end{equation}
  \item[(b)] For $\beta = \alpha \to 0^+$,
  \begin{equation}\label{eq:equal_scale_barrier}
    \frac{\mathcal{S}_{m-1}^{\alpha, \alpha}(x) - x}{\alpha^m}
    = -J^{(m-1)}(x) + 2^{m-5}\alpha^{4-m} e_1(x) + \mathcal{O}\bigl(\alpha^{5-m} + \alpha^2\bigr).
  \end{equation}
  In particular, if $e_1(x) \neq 0$, then $\lim_{\alpha \to 0^+} \alpha^{-4}(\mathcal{S}_{3}^{\alpha, \alpha}(x) - x) = -J^{(3)}(x) + \frac{1}{2} e_1(x)$ for $m = 4$, and $\lim_{\alpha \to 0^+} |\alpha^{-m}(\mathcal{S}_{m-1}^{\alpha, \alpha}(x) - x)| = \infty$ for every even $m \ge 6$.
\end{enumerate}
\end{theorem}

\begin{proof}
(a)~Set $\tilde{\beta} := \beta/2$. At $\alpha = 0$, $\Phi_{E_1}^0 = \Id$, so \cref{eq:C1_map} and \cref{lem:reversibility_defect}(b) give $\mathcal{C}_{1}^{0, \tilde{\beta}}(x) = x + \tilde{\beta}^4 e_1(x) + \mathcal{O}(\tilde{\beta}^5)$ and, by induction on $r \in \{1, \dots, m - 1\}$, $\mathcal{C}_{r}^{0, \tilde{\beta}}(x) = x + 2^{r-1}\tilde{\beta}^4 e_1(x) + \mathcal{O}(\tilde{\beta}^5)$. Since $e_1$ is even in $J$, $\mathcal{S}_{m-1}^{0, \beta}(x) - x = 2 \cdot 2^{m-2}(\beta/2)^4 e_1(x) + \mathcal{O}(\beta^5) = 2^{m-5}\beta^4 e_1(x) + \mathcal{O}(\beta^5)$.
(b)~Fix $r_0 > 0$ such that $\mathcal{K}_1 := [x - r_0, x + r_0] \subset X$ is compact, and define $\Delta(x; \alpha, \beta) := \mathcal{S}_{m-1}^{\alpha,\beta}(x) - \widehat{\mathcal{S}}_{m-1}^{\alpha,\beta}(x)$ with $\widehat{\mathcal{S}}_{m-1}^{\alpha,\beta}$ from the proof of \cref{thm:consistent_realization}, so $\widehat{\mathcal{S}}_{m-1}^{\alpha,\alpha}(x) - x = -\alpha^m J^{(m-1)}(x) + \mathcal{O}(\alpha^{m+2})$ and $\widehat{\mathcal{S}}_{m-1}^{0,\alpha} = \Id$. Since each local discrepancy $\mathcal{H}_{\pm D_{J,1}}^{\alpha/2} - \Phi_{\pm \widetilde{D}_{J,1}^{\alpha/2}}^{\alpha/2}$ is $\mathcal{O}(\alpha^4)$ with $\mathcal{O}(\alpha^4)$ Lipschitz constant on $\mathcal{K}_1$ and exploration shifts perturb intermediate states by $\mathcal{O}(\alpha)$, $|\Delta(x; \alpha, \alpha) - \Delta(x; 0, \alpha)| = \mathcal{O}(\alpha^5)$. By \cref{eq:tauE_zero_defect}, $\Delta(x; 0, \alpha) = \mathcal{S}_{m-1}^{0,\alpha}(x) - x = 2^{m-5}\alpha^4 e_1(x) + \mathcal{O}(\alpha^5)$; adding $\widehat{\mathcal{S}}_{m-1}^{\alpha,\alpha}(x) - x$ and dividing by $\alpha^m$ gives \cref{eq:equal_scale_barrier}.
\end{proof}

\begin{remark}\label{rem:m2_no_issue}
At $m = 2$, the first-order bracket term scales as $\heff = \beta \alpha$. Under equal step sizes ($\beta = \alpha$), the signal is $\mathcal{O}(\alpha^2)$ while explicit Heun's $\mathcal{O}(\alpha^4)$ forward-backward error (\cref{lem:reversibility_defect}(b)) is two orders smaller and vanishes relative to the signal as $\alpha \to 0$. By contrast, explicit Euler incurs an $\mathcal{O}(\alpha^2)$ forward-backward error (\cref{lem:reversibility_defect}(a)), which already matches and biases the $\mathcal{O}(\alpha^2)$ signal at $m = 2$ if $J(x^*) \neq 0$~\cite[Lemma~1]{FeilingZellerEbenbauer2018}. Hence, for explicit Heun, equal step sizes remain admissible at $m = 2$, and the forward-backward obstruction of \cref{thm:reversibility_barrier} begins only at $m = 4$.
\end{remark}

\begin{remark}\label{rem:euler_and_symmetric}
For an explicit $p$th-order Runge--Kutta step $\mathcal{M}_{\g}^\beta$, odd-order schemes retain an $\mathcal{O}(\beta^{p+1})$ forward-backward defect: explicit Euler ($p = 1$) requires $\beta = o(\alpha^{m-1})$ (biasing $m = 2$ as in~\cite[Lemma~1]{FeilingZellerEbenbauer2018}), while three-stage third-order Runge--Kutta ($p = 3$) keeps the same $\mathcal{O}(\beta^4)$ defect as explicit Heun ($p = 2$) at $3$ evaluations/stage instead of $2$. Even-order schemes achieve $\mathcal{O}(\beta^{p+2})$; classical four-stage fourth-order Runge--Kutta ($p = 4$) relaxes the rule to $\beta = o(\alpha^{(m-1)/5})$ but doubles the cost to $2^{m+2}$ evaluations per direction. Explicit Heun therefore achieves fourth-order cancellation at minimal cost. Implicit time-symmetric schemes~\cite{HairerLubichWanner2006} avoid the defect but need a nonlinear solve per stage. A single common $\alpha$ across all $m - 1$ levels also avoids multiscale underflow at high orders ($m = 8, 10$).
\end{remark}

\subsection{One-dimensional algorithm and filter}\label{subsec:single_loop_filter}
Write $\overline{P}_{m-1}^{\mathrm{sym}}(\alpha, \beta)$ with rows $(u_{1,j}, u_{2,j}, \tau_j)$ ($1 \le j \le M_{\mathrm{dir}}$). For each cycle $q \in \posint_0$ and stage $j \in \{1, \dots, M_{\mathrm{dir}}\}$, with $\ell := q M_{\mathrm{dir}} + j - 1$, the 1D non-commutative Heun method updates $x_\ell \in \R$ by
\begin{equation}\label{eq:1d_stage_update}
  x_{\ell+1} = \begin{cases}
    x_\ell + u_{1,j}\tau_j, & u_{2,j} = 0, \\
    \mathcal{H}_{u_{2,j} D_{J,1}}^{\tau_j}(x_\ell), & u_{1,j} = 0,
  \end{cases}
\end{equation}
which is the scalar ($n = 1$) specialization of \cref{alg:single_loop} in \cref{sec:multivariable}. To remove $\mathcal{O}(\alpha + \beta)$ intra-cycle oscillations without feeding back into $\{x_\ell\}$, we average each cycle (generalizing~\cite{FeilingZellerEbenbauer2018}):
\begin{equation}\label{eq:telescoping_filter_1d}
  y_q := \frac{1}{M_{\mathrm{dir}}}\sum_{r=0}^{M_{\mathrm{dir}}-1} x_{(q-1)M_{\mathrm{dir}} + r} \qquad (q \ge 1), \qquad y_0 := x_0,
\end{equation}
computed in $\mathcal{O}(1)$ memory via a resettable scalar accumulator $s \leftarrow s + x_\ell$. Code and a step-by-step tutorial with examples for \cref{eq:1d_stage_update,eq:telescoping_filter_1d} appear in~\cite{abdelfattah2026noncommutative}.

\section{Multivariable generalization}\label{sec:multivariable}

We now generalize the single-direction cycle of \cref{sec:algorithm} to $\R^n$ ($n \ge 2$) over $K \ge 1$ unit probing directions in $\capw \in \R^{n \times K}$ and characterize which matrices guarantee local exponential convergence near $\x^*$.

\subsection{Multivariable update and algorithm}\label{subsec:multidir_drift}
For any fixed $\x \in X \subset \R^n$ and $\vv \in \Sphere^{n-1}$, every exploration shift $\Phi_{\pm\E_{\vv}}^{\tau_j}$ and Heun step $\mathcal{H}_{\pm\D_{J,\vv}}^{\tilde{\beta}}$ generated by $\overline{P}_{m-1}^{\mathrm{sym}}(\alpha, \beta)$ moves along the line $\{\x + s\vv : s \in \R\}$, reducing the directional map $\mathcal{S}_{m-1,\vv}^{\alpha,\beta}(\x)$ to the 1D map of \cref{sec:algorithm} applied at $s = 0$ to $g(s) := J(\x + s\vv)$. By \cref{prop:stage_count_symmetry,thm:consistent_realization,thm:reversibility_barrier} along $\vv$,
\begin{equation*}
  \mathcal{S}_{m-1,\vv}^{\alpha, \beta}(\x) = \x - \heff \bigl(D_{\vv}^{m-1} J(\x)\bigr)\vv + \RR_{\vv}(\x; \alpha, \beta),
  \qquad \|\RR_{\vv}(\x; \alpha, \beta)\| \le C_R \heff \eta(\alpha, \beta).
\end{equation*}
Let $\capw = [\vv_1, \dots, \vv_K] \in \R^{n \times K}$ denote a matrix of $K \ge 1$ unit probing directions ($\vv_d \in \Sphere^{n-1}$), and let $M := K M_{\mathrm{dir}}$ be the total number of stages per full cycle. We define
\begin{align}
  \mathcal{T}_{\capw}^{\alpha, \beta} &:= \mathcal{S}_{m-1, \vv_K}^{\alpha, \beta} \circ \cdots \circ \mathcal{S}_{m-1, \vv_1}^{\alpha, \beta}, \label{eq:full_cycle_map} \\
  \F_m(\x; \capw) &:= \sum_{d=1}^K \bigl(D_{\vv_d}^{m-1} J(\x)\bigr)\,\vv_d, \label{eq:Fm_operator}
\end{align}
reducing to $\F_m(x; 1) = J^{(m-1)}(x)$ in 1D.

\begin{lemma}\label{lem:multidir_cycle}
Let $n \ge 1$, let $X \subset \R^n$ be open, let $m \ge 2$ be even, $J \in C^{m+2}(X)$, $\delta_1 \in (0, \delta_0)$ with $\Sball_{\x^*}^{\delta_0} \subset X$, and $\capw = [\vv_1, \dots, \vv_K] \in \R^{n \times K}$ with $\vv_d \in \Sphere^{n-1}$. Let $M_J := \sup_{\Sball_{\x^*}^{\delta_0}}|J|$, and apply \cref{thm:consistent_realization} along each $\vv_d$ on $\Sball_{\x^*}^{\delta_0}$ with $\alpha \in (0, \min\{\bar{\alpha}, 1\}]$ and $\beta \in (0, \bar{\beta}]$ small enough that $K M_{\mathrm{dir}}((m - 1)\alpha + \frac{\beta}{2}M_J) \le \delta_0 - \delta_1$ (so all stage iterates and inner Heun evaluations starting from $\x \in \Sball_{\x^*}^{\delta_1}$ remain in $\Sball_{\x^*}^{\delta_0}$ by the triangle inequality). Then there exists $\widetilde{C}_R > 0$ such that for every $\x \in \Sball_{\x^*}^{\delta_1}$,
\begin{equation}\label{eq:multidir_expansion}
\begin{split}
  \mathcal{T}_{\capw}^{\alpha, \beta}(\x) &= \x - \heff \F_m(\x; \capw) + \RR(\x; \alpha, \beta), \\
  \bigl\|\RR(\x; \alpha, \beta)\bigr\| &\le \widetilde{C}_R\,\heff\,\eta(\alpha, \beta),
\end{split}
\end{equation}
where $\heff = \beta \alpha^{m-1}$ and $\eta(\alpha, \beta) = \alpha^2 + \alpha\beta + \beta^2 + \beta^3/\alpha^{m-1}$.
\end{lemma}

\begin{proof}
Define $\zz_0 := \x$ and $\zz_d := \mathcal{S}_{m-1, \vv_d}^{\alpha, \beta}(\zz_{d-1})$ for $d = 1, \dots, K$, and set $M_{m-1} := \sup_{\Sball_{\x^*}^{\delta_0}, \vv \in \Sphere^{n-1}} |D_{\vv}^{m-1} J|$. By \cref{thm:consistent_realization} along each $\vv_d$ on $\Sball_{\x^*}^{\delta_0}$, $\|\zz_d - \zz_{d-1}\| \le \heff(M_{m-1} + C_R \eta(\alpha, \beta))$ and $\|\zz_{d-1} - \x\| \le K\heff(M_{m-1} + C_R \eta(\alpha, \beta))$. Letting $L_m > 0$ be a Lipschitz constant of $D_{\vv_d}^{m-1} J$ on $\Sball_{\x^*}^{\delta_0}$ uniform across $d \in \{1, \dots, K\}$,
\begin{align*}
  \bigl\|\mathcal{T}_{\capw}^{\alpha,\beta}(\x) - \x + \heff \F_m(\x; \capw)\bigr\|
  &\le \sum_{d=1}^K \Bigl(\heff L_m \|\zz_{d-1} - \x\| + C_R \heff \eta(\alpha, \beta)\Bigr) \\
  &\le K^2 L_m \heff^2\bigl(M_{m-1} + C_R \eta(\alpha, \beta)\bigr) + K C_R \heff \eta(\alpha, \beta) \\
  &\le \widetilde{C}_R \heff \eta(\alpha, \beta),
\end{align*}
with $\widetilde{C}_R := K C_R + K^2 L_m(M_{m-1} + C_R \bar{\beta}\bar{\alpha}^{m-1})$, using $\heff = \beta \alpha^{m-1} \le \alpha\beta \le \eta(\alpha, \beta)$ (for $\alpha \le 1$, $m \ge 2$) in $\heff^2 M_{m-1} \le M_{m-1}\heff\eta(\alpha, \beta)$ and $\heff \le \bar{\beta}\bar{\alpha}^{m-1}$ in $\heff^2\eta(\alpha, \beta) \le \bar{\beta}\bar{\alpha}^{m-1}\heff\eta(\alpha, \beta)$.
\end{proof}

With $\x_\ell$ ($\ell \in \posint_0$) the state after $\ell$ stages of \cref{alg:single_loop}, extending \cref{eq:telescoping_filter_1d} to $n \ge 2$ over one $M$-stage cycle ($M = K M_{\mathrm{dir}}$) gives:
\begin{equation}\label{eq:telescoping_filter}
  \y_q := \frac{1}{M}\sum_{r=0}^{M-1} \x_{(q-1)M + r} \qquad (q \ge 1), \qquad \y_0 := \xnot,
\end{equation}
computed in $\mathcal{O}(n)$ memory via a resettable accumulator $\mathbf{s} \in \R^n$ (\cref{alg:single_loop}; 1D is $n=K=1$, $\capw=[1]$).

\begin{algorithm}[htbp]
\caption{Discrete-time nested non-commutative Heun optimization in $\R^n$ (even $m \ge 2$)}
\label{alg:single_loop}
\begin{algorithmic}[1]
\STATE \textbf{Input:} $\xnot \in \R^n$, even $m \ge 2$, $\alpha, \beta > 0$, $\capw = [\vv_1, \dots, \vv_K] \in \R^{n \times K}$ ($\|\vv_d\| = 1$), cycles $N_{\mathrm{cyc}}$.
\STATE Construct $\overline{P}_{m-1}^{\mathrm{sym}}(\alpha, \beta) = [(u_{1,j}, u_{2,j}, \tau_j)]_{j=1}^{M_{\mathrm{dir}}}$ via \cref{eq:level1_centered}--\cref{eq:antipodal_table_map}; $M \leftarrow K M_{\mathrm{dir}}$, $\x \leftarrow \xnot$, $\y_0 \leftarrow \xnot$.
\FOR{$q = 0, \dots, N_{\mathrm{cyc}}-1$}
  \STATE $\mathbf{s} \leftarrow \zero$;
  \FOR{$d = 1, \dots, K$,\; $j = 1, \dots, M_{\mathrm{dir}}$}
    \STATE $\mathbf{s} \leftarrow \mathbf{s} + \x$;\; \textbf{if} $u_{2,j} = 0$ \textbf{then} $\x \leftarrow \x + (u_{1,j}\tau_j)\vv_d$ \textbf{else} $c_1 \leftarrow -u_{2,j}J(\x)$, $c_2 \leftarrow -u_{2,j}J(\x+\tau_j c_1\vv_d)$, $\x \leftarrow \x + \frac{\tau_j}{2}(c_1+c_2)\vv_d$.
  \ENDFOR
  \STATE $\y_{q+1} \leftarrow \mathbf{s}/M$.
\ENDFOR
\RETURN $\x$ and $\{\y_q\}_{q=0}^{N_{\mathrm{cyc}}}$.
\end{algorithmic}
\end{algorithm}

\subsection{Choice of probing directions}\label{subsec:probing_design}
We now determine when $\capw$ guarantees that $\F_m(\x; \capw)$ satisfies the strict radial positivity condition $\F_m(\x; \capw)^\top(\x - \x^*) > 0$ (for $\x \neq \x^*$; positivity relative to $\x^*$, rather than pairwise monotonicity) and linear growth $\|\F_m(\x; \capw)\| \le \mu_2 \|\x - \x^*\|$ for some $\mu_2 > 0$ near $\x^*$, used to establish Lyapunov stability and exponential convergence in \cref{sec:convergence}.

\begin{proposition}\label{prop:local_linearization}
Suppose $J \in C^{m+2}(X)$ satisfies \cref{eq:assump_flat_bounds} on $\Sball_{\x^*}^{\delta_0} \subset X$ for an even integer $m \ge 2$, with leading $m$th-order homogeneous Taylor polynomial $P_m(\zz)$ defined in \cref{eq:leading_jet}. Let $\capw = [\vv_1, \dots, \vv_K] \in \R^{n \times K}$ with $\vv_d \in \Sphere^{n-1}$, and define the $n \times n$ matrix
\begin{equation}\label{eq:Am_jacobian}
  \mathbf{A}_m(\capw) := (m-1)! \sum_{d=1}^K \vv_d\,\nabla P_m(\vv_d)^\top,
  \quad
  \mathbf{A}_m^{\mathrm{sym}}(\capw) := \frac{1}{2}\bigl(\mathbf{A}_m(\capw) + \mathbf{A}_m(\capw)^\top\bigr).
\end{equation}
Then the following hold:
\begin{enumerate}
  \item[(a)] For every $\vv \in \R^n$ and every $\zz \in \R^n$, $D_{\vv}^{m-1} P_m(\zz) = (m-1)!\,\nabla P_m(\vv)^\top \zz$.
  \item[(b)] There exists $C_F > 0$ such that $\|\F_m(\x; \capw) - \mathbf{A}_m(\capw)(\x - \x^*)\| \le C_F \|\x - \x^*\|^2$ for all $\x \in \Sball_{\x^*}^{\delta_0}$; in particular, $\mathbf{A}_m(\capw) = D\F_m(\x^*; \capw)$.
  \item[(c)] If $\mathbf{A}_m^{\mathrm{sym}}(\capw) \succ \zero$, then there exist $\tilde{\delta}_0 \in (0, \delta_0]$ and $0 < \mu_1 \le \mu_2$ such that $\F_m(\x; \capw)^\top(\x - \x^*) \ge \mu_1\|\x - \x^*\|^2$ and $\|\F_m(\x; \capw)\| \le \mu_2\|\x - \x^*\|$ on $\Sball_{\x^*}^{\tilde{\delta}_0}$ (which in particular give \cref{eq:strict_monotonicity,eq:linear_sector_coercivity} in \cref{sec:convergence}; when $J(\x) - J(\x^*) = P_m(\x - \x^*)$, these bounds hold on all of $\Sball_{\x^*}^{\delta_0}$ with $\mu_1 = \lambda_{\min}(\mathbf{A}_m^{\mathrm{sym}}(\capw))$ and $\mu_2 = \|\mathbf{A}_m(\capw)\|$).
\end{enumerate}
\end{proposition}

\begin{proof}
(a)~Let $\tilde{P}_m$ be the unique symmetric $m$-linear form satisfying $P_m(\zz) = \tilde{P}_m(\zz, \dots, \zz)$. Then $D_{\vv}^{m-1} P_m(\zz) = m!\,\tilde{P}_m(\vv, \dots, \vv, \zz) = (m-1)!\,\nabla P_m(\vv)^\top \zz$.
(b)~Define $R_m(\zz) := J(\x^* + \zz) - J(\x^*) - P_m(\zz)$ on $\Sball_{\zero}^{\delta_0}$. Since $J \in C^{m+2}(X)$ and $D_{\vv_d}^k R_m(\zero) = 0$ ($0 \le k \le m$), Taylor's theorem gives $|D_{\vv_d}^{m-1} R_m(\zz)| \le c_d \|\zz\|^2$ on $\Sball_{\zero}^{\delta_0}$. Using part~(a) together with \cref{eq:Fm_operator,eq:Am_jacobian}, we have $\F_m(\x; \capw) - \mathbf{A}_m(\capw)\zz = \sum_{d=1}^K \bigl(D_{\vv_d}^{m-1} R_m(\zz)\bigr)\vv_d$. Applying the triangle inequality with $\|\vv_d\| = 1$ gives $\|\F_m(\x; \capw) - \mathbf{A}_m(\capw)\zz\| \le \sum_{d=1}^K |D_{\vv_d}^{m-1} R_m(\zz)| \le C_F \|\zz\|^2$ with $C_F := \sum_{d=1}^K c_d$.
(c)~Set $\lambda_0 := \lambda_{\min}(\mathbf{A}_m^{\mathrm{sym}}(\capw)) > 0$, $\tilde{\delta}_0 := \min\{\delta_0, \lambda_0/(2C_F)\}$ ($\tilde{\delta}_0 := \delta_0$ if $C_F = 0$), and $\zz := \x - \x^*$. By~(b), for all $\x \in \Sball_{\x^*}^{\tilde{\delta}_0}$, $\F_m(\x; \capw)^\top \zz \ge \lambda_0 \|\zz\|^2 - C_F \|\zz\|^3 \ge \frac{\lambda_0}{2}\|\zz\|^2$ and $\|\F_m(\x; \capw)\| \le (\|\mathbf{A}_m(\capw)\| + C_F \tilde{\delta}_0)\|\zz\|$.
\end{proof}

\begin{proposition}\label{prop:coord_axes}
Under the hypotheses of \cref{prop:local_linearization}, take $\capw = \II_n = [\mathbf{e}_1, \dots, \mathbf{e}_n]$.
\begin{enumerate}
  \item[(a)] If $m = 2$, then $\mathbf{A}_2(\II_n) = \nabla^2 J(\x^*) \succeq 2\alpha_1 \II_n \succ \zero$.
  \item[(b)] If $m \ge 4$, then $\mathbf{A}_m(\II_n)$ depends only on monomials $\zz^{\boldsymbol{\alpha}} = z_1^{\alpha_1}\cdots z_n^{\alpha_n}$ in $P_m(\zz)$ with $\max\{\alpha_1, \dots, \alpha_n\} \ge m - 1$. In particular, for $n = 2$, $m = 4$ with $P_4(\zz) = a_{40} z_1^4 + a_{31} z_1^3 z_2 + a_{22} z_1^2 z_2^2 + a_{13} z_1 z_2^3 + a_{04} z_2^4$,
  \begin{equation}\label{eq:A4_2D_axes}
    \mathbf{A}_4(\II_2) =
    \begin{bmatrix}
      24 a_{40} & 6 a_{31} \\
      6 a_{13} & 24 a_{04}
    \end{bmatrix},
  \end{equation}
  independent of $a_{22}$, so $\mathbf{A}_4^{\mathrm{sym}}(\II_2) \succ \zero$ if and only if $a_{40}, a_{04} > 0$ and $64 a_{40} a_{04} > (a_{31} + a_{13})^2$.
\end{enumerate}
\end{proposition}

\begin{proof}
(a)~Since $P_2(\zz) = \frac{1}{2}\zz^\top \nabla^2 J(\x^*)\zz \ge \alpha_1 \|\zz\|^2$ (\cref{eq:assump_flat_bounds}) and $\sum_{d=1}^n \mathbf{e}_d \mathbf{e}_d^\top = \II_n$, \cref{eq:Am_jacobian} gives $\mathbf{A}_2(\II_n) = \nabla^2 J(\x^*) \succeq 2\alpha_1 \II_n$.
(b)~By \cref{eq:Am_jacobian}, $(\mathbf{A}_m(\II_n))_{ij} = (m-1)!\,\partial_{z_j} P_m(\mathbf{e}_i)$, so any monomial $\zz^{\boldsymbol{\alpha}}$ with $\max\{\alpha_1, \dots, \alpha_n\} \le m - 2$ has $\partial_{z_j}(\zz^{\boldsymbol{\alpha}})|_{\zz = \mathbf{e}_i} = 0$ for all $i, j$. Evaluating \cref{eq:Am_jacobian} on $P_4$ at $\mathbf{e}_1, \mathbf{e}_2$ gives \cref{eq:A4_2D_axes}; a $2 \times 2$ symmetric matrix is positive definite if and only if its diagonal entries and determinant are positive (Sylvester's criterion), giving $a_{40}, a_{04} > 0$ and $64 a_{40} a_{04} > (a_{31} + a_{13})^2$.
\end{proof}

\begin{example}\label{ex:coupled_counterexample}
Consider $J_A : \R^2 \to \R$ given by
\begin{equation}\label{eq:JA_counterexample}
  J_A(\x) := \left(x_1^2 - \frac{5}{2}x_1 x_2 + x_2^2\right)^2 + \frac{7}{4}x_1^2 x_2^2
  = x_1^4 - 5 x_1^3 x_2 + 10 x_1^2 x_2^2 - 5 x_1 x_2^3 + x_2^4.
\end{equation}
Then $\x^* = \zero$ is the unique global minimizer, $\alpha_1 \|\x\|^4 \le J_A(\x) \le \alpha_2 \|\x\|^4$ by homogeneity, and $\Delta J_A(\x) = 32 x_1^2 - 60 x_1 x_2 + 32 x_2^2$ gives $\nabla(\Delta J_A(\x))^\top \x \ge 4\|\x\|^2$, so \cref{assump:flat_objective} holds globally ($\mu_0 = 4$). Yet \cref{eq:A4_2D_axes} gives $\mathbf{A}_4(\II_2) = \bigl[\begin{smallmatrix} 24 & -30 \\ -30 & 24 \end{smallmatrix}\bigr]$ with eigenvalues $\{54, -6\}$, so $\F_4(\x; \II_2)^\top \x = -6\|\x\|^2 < 0$ along $x_1 = x_2$ (violating the strict radial positivity condition~\cref{eq:strict_monotonicity} used later in \cref{sec:convergence}) and causing exponential divergence along $x_1 = x_2$.
\end{example}

To eliminate mixed-derivative blind spots in $\R^n$ ($n \ge 2$) for $m \ge 4$, we adopt classical equal-weight spherical $m$-designs~\cite{SeymourZaslavsky1984}, matching the spherical moments of $\Sphere^{n-1}$ up to degree $m$.

\begin{definition}\label{def:isotropic_W}
Let $n \ge 1$ and let $m \ge 2$ be even. A matrix $\capw = [\vv_1, \dots, \vv_K] \in \R^{n \times K}$ ($\vv_d \in \Sphere^{n-1}$) is \emph{order-$m$ isotropic} if
\begin{equation}\label{eq:isotropic_W_def}
  \frac{1}{K}\sum_{d=1}^K q(\vv_d) = \mathbb{E}_{\vv \sim \mathrm{Unif}(\Sphere^{n-1})}\bigl[q(\vv)\bigr]
\end{equation}
for every homogeneous polynomial $q : \R^n \to \R$ of degree $m$ (an equal-weight spherical $m$-design up to opposite-sign (antipodal) pairs $\{\vv, -\vv\}$ on $\Sphere^{n-1}$).
\end{definition}
Explicit examples for $m = 2, 4, 6$ and general existence are given in \cref{prop:W_constructions} below (with an $8$-dimensional example in \cref{subsec:exp_tensor}). For any $n \ge 1$, even $m = 2q \ge 2$, and $J \in C^m(X)$, the uniform spherical average of directional derivatives over $\Sphere^{n-1}$ satisfies~\cite{BelyaevKhesinTabachnikov2012}
\begin{equation}\label{eq:sphere_moment_tensor}
  \begin{aligned}
    \mathbb{E}_{\vv \sim \mathrm{Unif}(\Sphere^{n-1})}\bigl[(D_{\vv}^{m-1} J(\x))\,\vv\bigr] &= c_{n,m}\,\nabla\bigl(\Delta^{\frac{m}{2}-1} J(\x)\bigr), \\
    \mathbb{E}_{\vv \sim \mathrm{Unif}(\Sphere^{n-1})}\bigl[D_{\vv}^{2q} J(\x)\bigr] &= c_{n,2q}\,\Delta^q J(\x),
  \end{aligned}
\end{equation}
with $c_{n,m} := (m-1)!! / [n(n+2)\cdots(n+m-2)]$ and $c_{n,0} := 1$ (self-contained derivation via Gaussian polar decomposition and Isserlis' theorem in \cref{app:spherical_moments}).

\begin{theorem}\label{thm:isotropic_W}
Let $n \ge 1$, $m \ge 2$ be even, and $\capw = [\vv_1, \dots, \vv_K] \in \R^{n \times K}$ be order-$m$ isotropic (\cref{def:isotropic_W}). Define $c_{n,m} := (m-1)!! / [n(n+2)\cdots(n+m-2)]$.
\begin{enumerate}
  \item[(a)] If $J \in C^m(X)$, then for every $\x \in X$,
  \begin{equation}\label{eq:Fm_polyharmonic}
    \F_m(\x; \capw) = K c_{n,m}\,\nabla\bigl(\Delta^{\frac{m}{2}-1} J(\x)\bigr).
  \end{equation}
  \item[(b)] If $J \in C^m(X)$ satisfies \cref{eq:assump_flat_bounds} on $\Sball_{\x^*}^{\delta_0} \subset X$ with leading homogeneous Taylor polynomial $P_m$, then $\mathbf{A}_m(\capw)$ in \cref{eq:Am_jacobian} is symmetric and satisfies
  \begin{equation}\label{eq:Am_gaussian_hess}
    \mathbf{A}_m(\capw)
    = K c_{n,m}\,\nabla^2\bigl(\Delta^{\frac{m}{2}-1} P_m\bigr)(\zero)
    = \frac{K (m-1)!}{n + m - 2}\,\mathbb{E}_{\vv}\bigl[\nabla^2 P_m(\vv)\bigr].
  \end{equation}
  \item[(c)] Under \cref{assump:flat_objective}, $\F_m(\cdot; \capw)$ satisfies $\F_m(\x; \capw)^\top(\x - \x^*) \ge \mu_1 \|\x - \x^*\|^2$ and $\|\F_m(\x; \capw)\| \le \mu_2 \|\x - \x^*\|$ on $\Sball_{\x^*}^{\delta_0}$ with $\mu_1 = K c_{n,m} \mu_0 > 0$ and $\mu_2 = K c_{n,m} L_0$ (which in particular give \cref{eq:strict_monotonicity,eq:linear_sector_coercivity} in \cref{sec:convergence}). Moreover, if $J \in C^{m+2}(X)$ satisfies \cref{eq:assump_flat_bounds} on $\Sball_{\x^*}^{\delta_0}$ and $P_m$ is convex on $\R^n$ (without assuming \cref{eq:assump_coercivity}), then $\mathbf{A}_m(\capw) \succ \zero$ (with $\lambda_{\min}(\mathbf{A}_4(\capw)) \ge \frac{72 K \alpha_1}{n(n+2)}$ for $m = 4$), so \cref{eq:assump_coercivity} and these same bounds hold on a neighborhood $\Sball_{\x^*}^{\tilde{\delta}_0} \subset \Sball_{\x^*}^{\delta_0}$.
\end{enumerate}
\end{theorem}

\begin{proof}
(a)~For each $\x \in X$ and $i \in \{1, \dots, n\}$, $\vv \mapsto (D_{\vv}^{m-1} J(\x))v_i$ is homogeneous of degree $m$, so \cref{eq:isotropic_W_def} and \cref{eq:sphere_moment_tensor} give $\F_m(\x; \capw) = K\mathbb{E}_{\vv}[(D_{\vv}^{m-1}J(\x))\vv] = K c_{n,m}\nabla(\Delta^{\frac{m}{2}-1}J(\x))$.
(b)~Setting $J = P_m$ (for which $\x^* = \zero$) in \cref{eq:Fm_polyharmonic} gives $\F_m(\zz; \capw) = K c_{n,m}\nabla(\Delta^{\frac{m}{2}-1} P_m)(\zz)$; taking the Jacobian at $\zz = \zero$ and invoking \cref{prop:local_linearization}(b) gives $\mathbf{A}_m(\capw) = D\F_m(\zero; \capw) = K c_{n,m}\nabla^2(\Delta^{\frac{m}{2}-1} P_m)(\zero)$ (symmetric since $\Delta^{\frac{m}{2}-1} P_m$ is smooth). Fix $\mathbf{u} \in \Sphere^{n-1}$ and define $q_{\mathbf{u}}(\zz) := \mathbf{u}^\top \nabla^2 P_m(\zz)\,\mathbf{u}$, which is homogeneous of degree $m - 2$ and satisfies $q_{\mathbf{u}}(\vv) = \frac{1}{(m-2)!}D_{\vv}^{m-2} q_{\mathbf{u}}(\zero)$. By \cref{eq:sphere_moment_tensor} (with $c_{n,0} := 1$) and $c_{n,m}/c_{n,m-2} = (m-1)/(n+m-2)$,
\begin{equation*}
  \mathbb{E}_{\vv}\bigl[q_{\mathbf{u}}(\vv)\bigr]
  = \frac{c_{n,m-2}}{(m-2)!}\,\Delta^{\frac{m}{2}-1} q_{\mathbf{u}}(\zero)
  = \frac{n + m - 2}{K(m - 1)!}\,\mathbf{u}^\top \mathbf{A}_m(\capw)\,\mathbf{u},
\end{equation*}
proving \cref{eq:Am_gaussian_hess}.
(c)~Combining \cref{eq:Fm_polyharmonic,eq:assump_coercivity} and \cref{rem:assump_automatic} gives $\mu_1, \mu_2$. If $P_m$ is convex with $P_m(\zz) \ge \alpha_1\|\zz\|^m$, then $q_{\mathbf{u}}(\vv) \ge 0$ on $\Sphere^{n-1}$ and $q_{\mathbf{u}}(\mathbf{u}) = m(m-1)P_m(\mathbf{u}) \ge m(m-1)\alpha_1 > 0$; continuity on $\Sphere^{n-1}$ implies $\mathbb{E}_{\vv}[q_{\mathbf{u}}(\vv)] > 0$, so $\mathbf{A}_m(\capw) \succ \zero$ by \cref{eq:Am_gaussian_hess}. For $m = 4$, $q_{\mathbf{u}}(\zz) = \zz^\top \mathbf{M}_{\mathbf{u}}\zz$ with $\mathbf{M}_{\mathbf{u}} = \mathbf{M}_{\mathbf{u}}^\top \succeq \zero$, so $\mathbf{u}^\top \mathbf{A}_4(\capw)\,\mathbf{u} = 2 K c_{n,4}\operatorname{tr}(\mathbf{M}_{\mathbf{u}}) \ge 2 K c_{n,4}\mathbf{u}^\top \mathbf{M}_{\mathbf{u}}\mathbf{u} = 2 K c_{n,4}\,q_{\mathbf{u}}(\mathbf{u}) \ge \frac{72 K \alpha_1}{n(n+2)}$.
\end{proof}

On \cref{ex:coupled_counterexample}, order-$4$ isotropic $\capw$ gives $\F_4(\x;\capw) = \frac{K}{4}\bigl[\begin{smallmatrix} 96 & -90 \\ -90 & 96 \end{smallmatrix}\bigr]\x$ (eigs.\ $\frac{K}{4}\{6, 186\} > 0$).

\begin{proposition}\label{prop:W_constructions}
\leavevmode
\begin{enumerate}
  \item[(a)] \emph{Case $m = 2$, any $n \ge 1$:} $\capw \in \R^{n \times K}$ ($\vv_d \in \Sphere^{n-1}$) is order-$2$ isotropic if and only if $\frac{1}{K}\capw\capw^\top = \frac{1}{n}\II_n$ (in particular, $\capw = \II_n$ with $K = n$).
  \item[(b)] \emph{Planar case $n = 2$, any even $m \ge 2$:} For any $K \ge \frac{m}{2} + 1$, the matrix $\capw_{2,K}$ with columns $\vv_d := (\cos\theta_d, \sin\theta_d)^\top$ equally spaced by $\pi/K$ on the half-circle ($\theta_d := (d-1)\pi/K$, $d = 1, \dots, K$) is order-$m$ isotropic. In particular, $K = 4$ gives (up to column reordering and opposite signs) $\capw_{\mathrm{sph}} = \bigl[\begin{smallmatrix} 1 & 0 & 1/\sqrt{2} & 1/\sqrt{2} \\ 0 & 1 & 1/\sqrt{2} & -1/\sqrt{2} \end{smallmatrix}\bigr]$ for $m = 4, 6$.
  \item[(c)] \emph{Higher dimensions $n \ge 3$ and general existence:} For $m = 4$ and $n = 3$, $\capw_3 := [\II_3,\, \mathbf{D}_3,\, \mathbf{D}_3] \in \R^{3 \times 15}$, and for $n = 4$, $\capw_4 := \mathbf{D}_4 \in \R^{4 \times 12}$, where $\mathbf{D}_n$ has columns $\frac{1}{\sqrt{2}}(\pm \mathbf{e}_i \pm \mathbf{e}_j)$ ($1 \le i < j \le n$, one per opposite-sign pair), are order-$4$ isotropic. In general, finite order-$m$ isotropic matrices exist for all $n \ge 1$ and even $m \ge 2$ via classical spherical $m$-designs~\cite{SeymourZaslavsky1984}.
\end{enumerate}
\end{proposition}

\begin{proof}
(a)~Equating $\frac{1}{K}\sum_{d=1}^K \vv_d^\top \mathbf{Q}\vv_d = \operatorname{tr}(\mathbf{Q}\frac{1}{K}\capw\capw^\top)$ with $\mathbb{E}_{\vv}[\vv^\top \mathbf{Q}\vv] = \frac{1}{n}\operatorname{tr}(\mathbf{Q})$ for all symmetric $\mathbf{Q}$ gives $\frac{1}{K}\capw\capw^\top = \frac{1}{n}\II_n$.

(b)~The $2K$ vertices of the regular $2K$-sided polygon $\{\pm\vv_d\} \subset \Sphere^1$ form a spherical $(2K-1)$-design, matching degree-$m$ moments for $m \le 2K - 2$; for $\capw_{\mathrm{sph}}$ ($K = 4, m = 4$), direct arithmetic gives $\frac{1}{4}\sum_{d=1}^4 v_{d,i}^4 = \frac{3}{8}$, $\frac{1}{4}\sum_{d=1}^4 v_{d,1}^2 v_{d,2}^2 = \frac{1}{8}$, and $\frac{1}{4}\sum_{d=1}^4 v_{d,1}^3 v_{d,2} = 0$.

(c)~By coordinate-permutation symmetry, support size at most $2$ per column, and pairwise cancellation of $v_{d,i}^3 v_{d,j}$ between $\frac{1}{\sqrt{2}}(\mathbf{e}_i + \mathbf{e}_j)$ and $\frac{1}{\sqrt{2}}(\mathbf{e}_i - \mathbf{e}_j)$, all odd-exponent degree-$4$ moments vanish and only the two nonzero even degree-$4$ moment types $\frac{1}{K}\sum v_{d,i}^4$ and $\frac{1}{K}\sum v_{d,i}^2 v_{d,j}^2$ ($i \neq j$) must match $\mathbb{E}[v_i^4] = \frac{3}{n(n+2)}$ and $\mathbb{E}[v_i^2 v_j^2] = \frac{1}{n(n+2)}$ from \cref{eq:sphere_moment_pairing} in \cref{app:spherical_moments}. For $n = 3$, $\frac{1}{15}\sum_{d=1}^{15} v_{d,i}^4 = \frac{1 + 2\cdot 4 \cdot (1/4)}{15} = \frac{3}{15} = \frac{3}{3\cdot 5}$ and $\frac{1}{15}\sum_{d=1}^{15} v_{d,i}^2 v_{d,j}^2 = \frac{2 \cdot 2 \cdot (1/4)}{15} = \frac{1}{15} = \frac{1}{3\cdot 5}$. For $n = 4$, $\frac{1}{12}\sum_{d=1}^{12} v_{d,i}^4 = \frac{6\cdot(1/4)}{12} = \frac{1}{8} = \frac{3}{4\cdot 6}$ and $\frac{1}{12}\sum_{d=1}^{12} v_{d,i}^2 v_{d,j}^2 = \frac{2\cdot(1/4)}{12} = \frac{1}{24} = \frac{1}{4\cdot 6}$. Existence for general $n \ge 2$ and even $m \ge 2$ follows from~\cite[Corollary~1]{SeymourZaslavsky1984}.
\end{proof}

\section{Lyapunov stability and complexity}\label{sec:convergence}

To analyze \cref{alg:single_loop} across cycles in $\R^n$ ($n \ge 1$), unlike~\cite{FeilingZellerEbenbauer2018} (which uses $J(\x) - J(\x^*)$), we use the quadratic Lyapunov function $V(\x) := \frac{1}{2}\|\x - \x^*\|^2$ to recover the $m = 2$ practical stability conclusions of~\cite[Theorem~2 and Appendix~C]{FeilingZellerEbenbauer2018} for arbitrary even $m \ge 2$ without $1/m$-th roots in the bounds. Throughout, $\heff := \beta \alpha^{m-1}$ and $\eta(\alpha, \beta) = \alpha^2 + \alpha\beta + \beta^2 + \beta^3/\alpha^{m-1}$.

\subsection{Practical asymptotic stability}\label{subsec:pas}
Under \cref{assump:flat_objective}, the strict radial positivity condition \cref{eq:strict_monotonicity} holds on $\Sball_{\x^*}^{\delta_0}$ for $n = 1$ ($\capw = [1]$) and for any $n \ge 2$ with order-$m$ isotropic $\capw$ (\cref{thm:isotropic_W}(c)), and, for any matrix $\capw$ satisfying $\mathbf{A}_m^{\mathrm{sym}}(\capw) \succ \zero$, on a sufficiently small ball $\Sball_{\x^*}^{\tilde{\delta}_0} \subset \Sball_{\x^*}^{\delta_0}$ (\cref{prop:local_linearization}(c)).

\begin{theorem}\label{thm:lyapunov_pas}
Let $n \ge 1$, let $X \subset \R^n$ be open, let $m \ge 2$ be even, $J \in C^{m+2}(X)$, and $\capw = [\vv_1, \dots, \vv_K] \in \R^{n \times K}$ with $\vv_d \in \Sphere^{n-1}$. Suppose there exists $\delta_0 > 0$ with $\Sball_{\x^*}^{\delta_0} \subset X$ such that, for all $\x \in \Sball_{\x^*}^{\delta_0} \setminus \{\x^*\}$,
\begin{equation}\label{eq:strict_monotonicity}
  \F_m(\x; \capw)^\top (\x - \x^*) > 0.
\end{equation}
Then for any $0 < \delta_2 < \delta_1 < \delta_0$, there exist $\alpha^*, \eta^*, h^* > 0$ such that for all step sizes $(\alpha, \beta)$ satisfying $\alpha, \beta \in (0, \alpha^*]$, $\eta(\alpha, \beta) \le \eta^*$, and $\heff \le h^*$, and every $\xnot \in \Sball_{\x^*}^{\delta_1}$, the iterates $\{\x_\ell\}_{\ell \ge 0} \subset \R^n$ of \cref{alg:single_loop} satisfy:
\begin{enumerate}
  \item[(a)] $\x_\ell \in \Sball_{\x^*}^{\delta_0}$ for all $\ell \in \posint_0$;
  \item[(b)] there exists $\bar{\ell} \in \posint_0$ such that $\x_\ell \in \Sball_{\x^*}^{\delta_2}$ for all $\ell \ge \bar{\ell}$.
\end{enumerate}
\end{theorem}

\begin{proof}
Fix $0 < \delta_3 < \delta_2' < \delta_2 < \delta_1 < \delta_0$ (for instance, $\delta_3 = \frac{1}{3}\delta_2$ and $\delta_2' = \frac{2}{3}\delta_2$). Following~\cite[Appendix~C]{FeilingZellerEbenbauer2018}, we prove one-cycle decrease of $V$ outside $\Sball_{\x^*}^{\delta_3}$, forward invariance of $\Sball_{\x^*}^{\delta_1}$ and $\Sball_{\x^*}^{\delta_0}$, and finite-time entry into $\Sball_{\x^*}^{\delta_2}$.

\emph{Step 1 (One-cycle Lyapunov decrease).} Let $\bar{\alpha}, \bar{\beta}, \widetilde{C}_R > 0$ be the constants from \cref{lem:multidir_cycle}, set $M_F := \sup_{\x \in \Sball_{\x^*}^{\delta_0}} \|\F_m(\x; \capw)\|$, $M_J := \sup_{\x \in \Sball_{\x^*}^{\delta_0}} |J(\x)|$, and $c_{\mathrm{ex}} := M\max\{m - 1, M_J\} > 0$. By \cref{alg:single_loop}, if $\x_\ell \in \Sball_{\x^*}^{\delta_0}$, then $\|\x_{\ell+1} - \x_\ell\| \le (m - 1)\alpha$ when $u_{2,j} = 0$, while $\|\x_\ell + \tau_j c_1 \vv_d - \x_\ell\| \le \frac{\beta}{2}M_J$ and $\|\x_{\ell+1} - \x_\ell\| \le \frac{\beta}{2}M_J$ when $u_{1,j} = 0$. Choosing $\alpha^* \le \min\{\bar{\alpha}, \bar{\beta}, 1\}$ so that $c_{\mathrm{ex}}(\alpha + \beta) \le \delta_0 - \delta_1$, induction over $0 \le r < M$ from $\x_{qM} \in \Sball_{\x^*}^{\delta_1}$ gives
\begin{equation}\label{eq:interstage_bound}
  \|\x_{qM + r} - \x_{qM}\| \le \sum_{j=0}^{r-1}\|\x_{qM+j+1} - \x_{qM+j}\| \le r\Bigl((m - 1)\alpha + \frac{\beta}{2}M_J\Bigr) \le c_{\mathrm{ex}}(\alpha + \beta),
\end{equation}
implying $\x_{qM+r} \in \Sball_{\x^*}^{\delta_0}$ (with inner Heun evaluations also in $\Sball_{\x^*}^{\delta_0}$). Writing $\eta := \eta(\alpha, \beta)$ and $\RR_q := \RR(\x_{qM}; \alpha, \beta)$ in \cref{lem:multidir_cycle}, we have $(\x_{qM} - \x^*)^\top \RR_q \le \delta_0 \widetilde{C}_R \heff \eta$ and $\frac{1}{2}\|-\heff \F_m(\x_{qM}; \capw) + \RR_q\|^2 \le \heff^2 M_F^2 + \widetilde{C}_R^2 \heff^2 \eta^2$; expanding $V(\x) = \frac{1}{2}\|\x - \x^*\|^2$ gives
\begin{align}
  V(\x_{(q+1)M}) - V(\x_{qM})
  &= -\heff \F_m(\x_{qM}; \capw)^\top (\x_{qM} - \x^*) + (\x_{qM} - \x^*)^\top \RR_q \nonumber \\
  &\quad + \frac{1}{2}\bigl\|-\heff \F_m(\x_{qM}; \capw) + \RR_q\bigr\|^2 \nonumber \\
  &\le -\heff \F_m(\x_{qM}; \capw)^\top (\x_{qM} - \x^*) \nonumber \\
  &\quad + \heff\Bigl(\delta_0 \widetilde{C}_R \eta + \heff\bigl(M_F^2 + \widetilde{C}_R^2 \eta^2\bigr)\Bigr). \label{eq:pas_one_cycle}
\end{align}
On $\mathcal{A} := \Sball_{\x^*}^{\delta_0} \setminus \operatorname{int}(\Sball_{\x^*}^{\delta_3})$, continuity and \cref{eq:strict_monotonicity} give $m_0 := \min_{\x \in \mathcal{A}} \F_m(\x; \capw)^\top (\x - \x^*) > 0$. Choosing $\eta^*, h^* > 0$ so that $\delta_0 \widetilde{C}_R \eta^* + h^*(M_F^2 + \widetilde{C}_R^2 (\eta^*)^2) \le \frac{1}{2} m_0$, we obtain, for every $\x_{qM} \in \Sball_{\x^*}^{\delta_1} \setminus \operatorname{int}(\Sball_{\x^*}^{\delta_3})$,
\begin{equation}\label{eq:pas_strict_dec}
  V(\x_{(q+1)M}) - V(\x_{qM}) \le -\frac{1}{2} m_0 \heff < 0.
\end{equation}

\emph{Step 2 (Forward invariance).} Shrink $\alpha^*, h^* > 0$ so that $2 c_{\mathrm{ex}} \alpha^* < \min\{\delta_0 - \delta_1,\, \delta_2 - \delta_2'\}$ and $h^*(M_F + \widetilde{C}_R \eta^*) < \delta_2' - \delta_3$. By induction on $q \ge 0$, if $\x_{qM} \in \Sball_{\x^*}^{\delta_1}$, then \cref{eq:interstage_bound} keeps $\x_{qM + r} \in \Sball_{\x^*}^{\delta_0}$ for $0 \le r < M$. If $\x_{qM} \notin \operatorname{int}(\Sball_{\x^*}^{\delta_3})$, \cref{eq:pas_strict_dec} gives $V(\x_{(q+1)M}) < V(\x_{qM}) \le \frac{1}{2}\delta_1^2$. Otherwise $\x_{qM} \in \Sball_{\x^*}^{\delta_3}$, and
\begin{equation}\label{eq:delta3_step}
  \|\x_{(q+1)M} - \x^*\|
  \le \|\x_{qM} - \x^*\| + \heff\bigl(M_F + \widetilde{C}_R \eta^*\bigr)
  < \delta_3 + (\delta_2' - \delta_3) = \delta_2' < \delta_1,
\end{equation}
so $\x_{(q+1)M} \in \Sball_{\x^*}^{\delta_2'} \subset \Sball_{\x^*}^{\delta_1}$. This proves~(a).

\emph{Step 3 (Finite-time entry).} While $\x_{qM} \notin \operatorname{int}(\Sball_{\x^*}^{\delta_3})$, \cref{eq:pas_strict_dec} gives $V(\x_{qM}) \le V(\xnot) - \frac{q}{2} m_0 \heff$, so $\x_{q^* M} \in \Sball_{\x^*}^{\delta_3} \subset \Sball_{\x^*}^{\delta_2'}$ for some $q^* \le \lceil (\delta_1^2 - \delta_3^2)/(m_0 \heff) \rceil$. Applying \cref{eq:pas_strict_dec} and \cref{eq:delta3_step} inductively keeps $\x_{qM} \in \Sball_{\x^*}^{\delta_2'}$ for all $q \ge q^*$, and \cref{eq:interstage_bound} gives $\|\x_{qM + r} - \x^*\| < \delta_2' + (\delta_2 - \delta_2') = \delta_2$ for all $\ell \ge \bar{\ell} := q^* M$, proving~(b).
\end{proof}

\subsection{Practical exponential stability}\label{subsec:pes}
Near a degree-$m$ flat minimum, $\F_m(\x; \capw)$ satisfies the linear sector bounds
\begin{equation}\label{eq:linear_sector_coercivity}
  \F_m(\x; \capw)^\top (\x - \x^*) \ge \mu_1 \|\x - \x^*\|^2, \qquad \|\F_m(\x; \capw)\| \le \mu_2 \|\x - \x^*\|
\end{equation}
for all $\x \in \Sball_{\x^*}^{\delta_0}$ with $0 < \mu_1 \le \mu_2$ (guaranteed by \cref{thm:isotropic_W}(c) or \cref{prop:local_linearization}(c)).

\begin{theorem}\label{thm:lyapunov_pes}
Let $n \ge 1$, let $X \subset \R^n$ be open, let $m \ge 2$ be even, $J \in C^{m+2}(X)$, and $\capw = [\vv_1, \dots, \vv_K] \in \R^{n \times K}$ with $\vv_d \in \Sphere^{n-1}$. Suppose \cref{eq:linear_sector_coercivity} holds on $\Sball_{\x^*}^{\delta_0} \subset X$ with $0 < \mu_1 \le \mu_2$. Fix $\delta_1 \in (0, \delta_0)$ and $\gamma \in (0, \mu_1]$. Then there exist $\alpha^*, \eta^*, h^*, C_1, C_y > 0$ such that for all step sizes $(\alpha, \beta)$ satisfying $\alpha, \beta \in (0, \alpha^*]$, $\eta(\alpha, \beta) \le \eta^*$, and $\heff \le h^*$, and every $\xnot \in \Sball_{\x^*}^{\delta_1}$:
\begin{enumerate}
  \item[(a)] For every cycle $q \in \posint_0$,
  \begin{equation}\label{eq:lyap_contraction}
    V(\x_{(q+1)M}) \le (1 - \gamma \heff)\,V(\x_{qM}) + C_1\,\heff\,\eta(\alpha, \beta)^2.
  \end{equation}
  \item[(b)] With $\rho := (1 - \gamma \heff)^{1/2} \in (0, 1)$, for all $q \in \posint_0$ and $0 \le r < M$,
  \begin{equation}\label{eq:raw_exp_bound}
    \|\x_{qM + r} - \x^*\| \le \rho^q \|\xnot - \x^*\| + \sqrt{\frac{2 C_1}{\gamma}}\,\eta(\alpha, \beta) + c_{\mathrm{ex}}(\alpha + \beta).
  \end{equation}
  \item[(c)] For even $m \ge 4$ under $\overline{P}_{m-1}^{\mathrm{sym}}(\alpha, \beta)$ (or even $m \ge 2$ under $P_{m-1}^{\mathrm{sym}}(\alpha, \beta)$), the filtered sequence $\{\y_q\}_{q \ge 0}$ in \cref{eq:telescoping_filter} satisfies, for all $q \ge 1$,
  \begin{equation}\label{eq:filtered_exp_bound}
    \|\y_q - \x^*\| \le \rho^{q-1} \|\xnot - \x^*\| + C_y\,\eta(\alpha, \beta).
  \end{equation}
\end{enumerate}
\end{theorem}

\begin{proof}
Let $\bar{\alpha}, \bar{\beta}, \widetilde{C}_R > 0$ be from \cref{lem:multidir_cycle}; write $\eta := \eta(\alpha, \beta)$ and choose $\alpha^* \le \min\{\bar{\alpha}, \bar{\beta}, 1\}$ with $2 c_{\mathrm{ex}} \alpha^* \le \delta_0 - \delta_1$, $h^* \le \min\{\mu_1/(4\mu_2^2),\, 1/(2\gamma)\}$, $C_1 := (\frac{1}{\mu_1} + h^*)\widetilde{C}_R^2$, and $\eta^* > 0$ with $\frac{2 C_1}{\gamma}(\eta^*)^2 \le \delta_1^2$. For $\x_{qM} \in \Sball_{\x^*}^{\delta_1}$, setting $\RR_q := \RR(\x_{qM}; \alpha, \beta)$ and applying \cref{eq:interstage_bound,lem:multidir_cycle}, \cref{eq:linear_sector_coercivity}, and Young's inequality $(\x_{qM} - \x^*)^\top \RR_q \le \frac{\mu_1}{4}\heff \|\x_{qM} - \x^*\|^2 + (\mu_1 \heff)^{-1}\|\RR_q\|^2$ gives
\begin{align*}
  V(\x_{(q+1)M}) - V(\x_{qM})
  &\le -\heff\Bigl(\frac{3\mu_1}{2} - 2\heff \mu_2^2\Bigr) V(\x_{qM}) + C_1 \heff \eta^2 \\
  &\le -\gamma\heff V(\x_{qM}) + C_1 \heff \eta^2,
\end{align*}
proving \cref{eq:lyap_contraction}. Moreover, if $V(\x_{qM}) \le \frac{1}{2}\delta_1^2$, then $V(\x_{(q+1)M}) \le (1-\gamma\heff)\frac{\delta_1^2}{2} + \gamma\heff(\frac{C_1}{\gamma}\eta^2) \le \frac{1}{2}\delta_1^2$, so $\x_{(q+1)M} \in \Sball_{\x^*}^{\delta_1}$ by induction. Iterating \cref{eq:lyap_contraction} gives $V(\x_{qM}) \le \rho^{2q} V(\xnot) + (C_1/\gamma)\eta^2$; taking square roots and adding \cref{eq:interstage_bound} establishes \cref{eq:raw_exp_bound}.

For~(c), $\y_q = \frac{1}{M}\sum_{r=0}^{M-1} \x_{(q-1)M + r}$. Decompose the $M = K M_{\mathrm{dir}}$ stages into $K$ directional blocks starting at $\zz_{d-1} := \x_{(q-1)M + (d-1)M_{\mathrm{dir}}}$ ($1 \le d \le K$, $q \ge 1$).

\emph{(i) Block average within one direction.} Inside block $d$, substage $0 \le j < M_{\mathrm{dir}}$ satisfies
\begin{equation*}
  \x_{(q-1)M + (d-1)M_{\mathrm{dir}} + j} = \zz_{d-1} + s_j \vv_d + \sigma_j J(\zz_{d-1}) \vv_d + \boldsymbol{\zeta}_{d,j},
\end{equation*}
where $s_j, \sigma_j$ are from \cref{prop:stage_count_symmetry} and $\|\boldsymbol{\zeta}_{d,j}\| \le c_2 \beta(\alpha + \beta)$ bounds the variation $J(\x) - J(\zz_{d-1}) = \mathcal{O}(\alpha + \beta)$ over $\mathcal{O}(\beta)$ Heun steps. Averaging over $j = 0, \dots, M_{\mathrm{dir}} - 1$ cancels both the $s_j$ and $\sigma_j$ sums by \cref{prop:stage_count_symmetry}(c), leaving
\begin{equation*}
  \left\|\frac{1}{M_{\mathrm{dir}}}\sum_{j=0}^{M_{\mathrm{dir}}-1} \x_{(q-1)M + (d-1)M_{\mathrm{dir}} + j} - \zz_{d-1}\right\|
  \le c_2 \beta(\alpha + \beta).
\end{equation*}

\emph{(ii) Cycle average across directions.} By \cref{thm:consistent_realization}, each directional block shifts the state by at most $\mathcal{O}(\heff)$, so $\|\zz_{d-1} - \x_{(q-1)M}\| \le c_3 \heff$ for all $d = 1, \dots, K$. Averaging over $d = 1, \dots, K$ and using $\max\{\beta(\alpha + \beta), \heff\} \le \eta$ gives $\|\y_q - \x_{(q-1)M}\| \le (c_2 + c_3)\eta$. Combining this with the cycle-boundary bound $\|\x_{(q-1)M} - \x^*\| \le \rho^{q-1}\|\xnot - \x^*\| + \sqrt{2C_1/\gamma}\,\eta$ from~(a) proves \cref{eq:filtered_exp_bound} with $C_y := \sqrt{2C_1/\gamma} + c_2 + c_3$.
\end{proof}

\subsection{Asymptotic convergence and function-evaluation complexity}\label{subsec:diminishing}
Holding step sizes fixed within each cycle and decreasing them across cycles eliminates the residual error neighborhood~\cite{FeilingBelabbasEbenbauer2022,GrushkovskayaEbenbauer2024}.

\begin{corollary}\label{cor:exact_asymptotic}
Under the hypotheses of \cref{thm:lyapunov_pes} on $\R^n$ ($n \ge 1$), fix $\delta_1 \in (0, \delta_0)$ and $\xnot \in \Sball_{\x^*}^{\delta_1}$. Let $\{(\alpha_q, \beta_q)\}_{q \ge 0}$ be cycle-wise step sizes with $h_{\mathrm{eff},q} := \beta_q \alpha_q^{m-1}$ satisfying the bounds of \cref{thm:lyapunov_pes} for all $q \ge 0$ and
\begin{equation}\label{eq:diminishing_rules}
  \lim_{q \to \infty} \alpha_q = 0, \quad
  \lim_{q \to \infty} \frac{\beta_q}{\alpha_q^{(m-1)/3}} = 0, \quad
  \sum_{q=0}^{\infty} h_{\mathrm{eff},q} = \infty.
\end{equation}
Then $\lim_{\ell \to \infty} \|\x_\ell - \x^*\| = 0$ and $\lim_{q \to \infty} \|\y_q - \x^*\| = 0$. In particular, \cref{eq:diminishing_rules} holds for every even $m \ge 2$ under $\alpha_q = \alpha_0 (q + q_0)^{-1/(2(m-1))}$ and $\beta_q = \beta_0 (q + q_0)^{-1/4}$ for any $\alpha_0, \beta_0 > 0$ and sufficiently large $q_0 > 0$.
\end{corollary}

\begin{proof}
By \cref{thm:lyapunov_pes}(a), $V(\x_{(q+1)M}) \le (1 - \gamma h_{\mathrm{eff},q})V(\x_{qM}) + C_1 h_{\mathrm{eff},q}\eta_q^2$ with $\eta_q := \eta(\alpha_q, \beta_q) \to 0$. Fix $\varepsilon > 0$, choose $Q \in \posint_0$ such that $(C_1/\gamma)\eta_q^2 \le \varepsilon/2$ for all $q \ge Q$, and define $U_q := \max\{V(\x_{qM}) - \varepsilon/2,\, 0\}$. Then
\begin{equation*}
  0 \le U_{q+1} \le (1 - \gamma h_{\mathrm{eff},q}) U_q \le \exp\!\Bigl(-\gamma \sum_{j=Q}^q h_{\mathrm{eff},j}\Bigr) U_Q \to 0 \qquad (q \to \infty).
\end{equation*}
Since $\varepsilon > 0$ is arbitrary, $\x_{qM} \to \x^*$; by \cref{eq:interstage_bound}, $\max_{0 \le r < M} \|\x_{qM+r} - \x_{qM}\| \le c_{\mathrm{ex}}(\alpha_q + \beta_q) \to 0$, so $\x_\ell \to \x^*$ and $\y_q \to \x^*$. For the stated schedule, $\beta_q/\alpha_q^{(m-1)/3} \propto (q+q_0)^{-1/12} \to 0$ and $h_{\mathrm{eff},q} \propto (q+q_0)^{-3/4}$ is non-summable.
\end{proof}

\label{subsec:complexity}
\emph{Function-evaluation complexity.} Each cycle of \cref{alg:single_loop} uses $K \cdot 2^{m+1}$ evaluations of $J$ (\cref{prop:stage_count_symmetry}(a)) and $\mathcal{O}(n)$ dynamic state memory (updating $\x$ and the resettable cycle accumulator $\mathbf{s}$ in place requires no history buffer, and structured stencils can be generated on the fly). For fixed $(\alpha, \beta)$, reaching accuracy $\epsilon$ above the $\mathcal{O}(\eta(\alpha,\beta))$ residual takes $\mathcal{O}(\heff^{-1}\log(1/\epsilon))$ cycles; choosing $\alpha \asymp \epsilon^{1/2}$ and $\beta \asymp \epsilon^{(m+1)/6}$ so that $\eta(\alpha, \beta) = \mathcal{O}(\epsilon)$ ($m \ge 4$) gives $\mathcal{O}(\epsilon^{-(2m-1)/3}\log(1/\epsilon))$ cycles. Unlike $p$th-order tensor methods~\cite{DoikovNesterov2022,WelzelLiuHauserCartis2025,CartisHauserLiuWelzelZhu2026} (requiring analytical tensors, $\mathcal{O}(n^p)$ model storage, and an inner polynomial subproblem at every step), \cref{alg:single_loop} uses only scalar evaluations and vector additions; because of the $K \cdot 2^{m+1}$ scaling and small $\heff = \beta \alpha^{m-1}$, deterministic cycles target moderate $(n, m)$.

\section{Growth-degree estimation and adaptive selection}\label{sec:unknown_m}

When $m^*$ in \cref{assump:flat_objective} is unknown, we estimate it online using evaluations at Chebyshev nodes along unit directions and couple it with \cref{alg:single_loop} for finite-time degree locking.

\subsection{Chebyshev-node degree estimator}\label{subsec:chebyshev_extractor}

Fix $m_{\max} = 2Q$ ($Q \ge 1$) and node count $N_{\mathrm{c}} \ge 2Q + 1$, with first-kind Chebyshev zeros~\cite{MasonHandscomb2003,Trefethen2013}:
\begin{equation}\label{eq:cheb_nodes}
  u_j = \cos\!\left(\frac{2j - 1}{2N_{\mathrm{c}}}\pi\right), \qquad j = 1, \dots, N_{\mathrm{c}},
\end{equation}
and $\mathbf{u} = (u_1, \dots, u_{N_{\mathrm{c}}})^\top$. Let $T_k(u) = \cos(k\arccos u)$ and $\mathbf{\Phi} \in \R^{N_{\mathrm{c}} \times (2Q+1)}$ with $\Phi_{j,k} = T_k(u_j)$ ($0 \le k \le 2Q$). Define the upper-triangular integer matrix $\mathbf{U}_{\mathrm{even}} \in \R^{Q \times Q}$ and extractor vectors $\boldsymbol{\ell}_{2q} \in \R^{N_{\mathrm{c}}}$ ($1 \le q \le Q$) by
\begin{equation}\label{eq:U_even}
  (\mathbf{U}_{\mathrm{even}})_{q,k} =
  \begin{cases}
    (-1)^{k-q}\, k\, \dfrac{(k+q-1)!}{(k-q)!(2q)!}\, 2^{2q}, & 1 \le q \le k \le Q, \\
    0, & 1 \le k < q \le Q,
  \end{cases}
\end{equation}
\begin{equation}\label{eq:cheb_extractor_vec}
  \ell_{2q, j} = \frac{2}{N_{\mathrm{c}}} \sum_{k=q}^{Q} (\mathbf{U}_{\mathrm{even}})_{q,k}\, T_{2k}(u_j), \qquad j = 1, \dots, N_{\mathrm{c}}.
\end{equation}
Given $\x \in \R^n$, probing radius $r > 0$, and unit identification directions $\capw_{\mathrm{id}} = [\vv_1, \dots, \vv_{K_{\mathrm{id}}}] \in \R^{n \times K_{\mathrm{id}}}$, we evaluate one batch of $K_{\mathrm{id}} N_{\mathrm{c}}$ noisy samples
\begin{equation}\label{eq:cheb_samples}
  y_{d,j} = J(\x + r u_j \vv_d) + \eta_{d,j}, \qquad j = 1, \dots, N_{\mathrm{c}}, \quad d = 1, \dots, K_{\mathrm{id}},
\end{equation}
and form the directional and averaged degree-$2q$ Taylor-coefficient estimators ($\mathbf{y}_d = (y_{d,1}, \dots, y_{d,N_{\mathrm{c}}})^\top$):
\begin{equation}\label{eq:c_hat_def}
  \hat{c}_{2q}(\x; \vv_d) = \frac{1}{r^{2q}}\, \boldsymbol{\ell}_{2q}^\top \mathbf{y}_d,
  \qquad
  \hat{\bar{c}}_{2q}(\x) = \frac{1}{K_{\mathrm{id}}} \sum_{d=1}^{K_{\mathrm{id}}} \hat{c}_{2q}(\x; \vv_d),
  \qquad q = 1, \dots, Q.
\end{equation}
Discrete Chebyshev orthogonality and power-to-Chebyshev inversion are classical~\cite{MasonHandscomb2003,Trefethen2013}; \cref{lem:chebyshev_extractor} assembles them into a single-batch odd-power-canceling extractor $\boldsymbol{\ell}_{2q}$ with explicit $\ell_1$ and $\ell_2$ noise-amplification bounds.

\begin{lemma}\label{lem:chebyshev_extractor}
Let $N_{\mathrm{c}} \ge 2Q + 1$, let $\{u_j\}_{j=1}^{N_{\mathrm{c}}}$ be given by \eqref{eq:cheb_nodes}, and let $\boldsymbol{\ell}_{2q}$ be defined by \eqref{eq:U_even}--\eqref{eq:cheb_extractor_vec} for $1 \le q \le Q$. Then:
\begin{enumerate}
  \item[(a)] $\frac{1}{N_{\mathrm{c}}}\mathbf{\Phi}^\top \mathbf{\Phi} = \operatorname{diag}\!\left(1, \frac{1}{2}, \dots, \frac{1}{2}\right) \in \R^{(2Q+1)\times(2Q+1)}$.
  \item[(b)] With $\mathbf{u}^{\circ p} = (u_1^p, \dots, u_{N_{\mathrm{c}}}^p)^\top$ and $\mathbf{1} = (1, \dots, 1)^\top \in \R^{N_{\mathrm{c}}}$, for all $q \in \{1, \dots, Q\}$:
  \begin{equation}\label{eq:monomial_exact}
    \boldsymbol{\ell}_{2q}^\top \mathbf{1} = 0, \;
    \boldsymbol{\ell}_{2q}^\top \mathbf{u}^{\circ (2s+1)} = 0 \;\forall s \ge 0, \;
    \boldsymbol{\ell}_{2q}^\top \mathbf{u}^{\circ (2p)} = \delta_{q,p} \;\forall p \in \{1, \dots, Q\}.
  \end{equation}
  \item[(c)] For every $q \in \{1, \dots, Q\}$,
  \begin{equation}\label{eq:extractor_norms}
    \begin{aligned}
      \|\boldsymbol{\ell}_{2q}\|_2 &= \sqrt{\frac{2}{N_{\mathrm{c}}} \sum_{k=q}^{Q} \bigl((\mathbf{U}_{\mathrm{even}})_{q,k}\bigr)^2}, \\
      \|\boldsymbol{\ell}_{2q}\|_1 &\le \sqrt{N_{\mathrm{c}}}\, \|\boldsymbol{\ell}_{2q}\|_2 \le 2 \sum_{k=q}^{Q} \bigl|(\mathbf{U}_{\mathrm{even}})_{q,k}\bigr|.
    \end{aligned}
  \end{equation}
\end{enumerate}
\end{lemma}

\begin{proof}
(a)~Since $k + k' \le 4Q < 2N_{\mathrm{c}}$, discrete Chebyshev orthogonality~\cite[Theorem~4.5]{MasonHandscomb2003} gives $\sum_{j=1}^{N_{\mathrm{c}}} T_k(u_j) T_{k'}(u_j) = N_{\mathrm{c}}\delta_{k,k'}$ ($k = 0$) and $\frac{N_{\mathrm{c}}}{2}\delta_{k,k'}$ ($k \ge 1$).

(b)~By $u_{N_{\mathrm{c}}+1-j} = -u_j$ and $T_{2k}(-u) = T_{2k}(u)$, $\ell_{2q, N_{\mathrm{c}}+1-j} = \ell_{2q,j}$, whereas $u^{2s+1}$ is odd, so $\boldsymbol{\ell}_{2q}^\top \mathbf{u}^{\circ(2s+1)} = 0$ for all $s \ge 0$; since $T_0(u) = 1$ is orthogonal to $T_{2k}$ for $k \ge q \ge 1$ by~(a), $\boldsymbol{\ell}_{2q}^\top \mathbf{1} = 0$. For $1 \le p \le Q$, expanding $u^{2p}$ in the Chebyshev basis~\cite{MasonHandscomb2003} gives
\begin{equation*}
  u^{2p} = 2^{1-2p}\!\left[\frac{1}{2}\binom{2p}{p} T_0(u) + \sum_{k=1}^{p} \binom{2p}{p-k} T_{2k}(u)\right].
\end{equation*}
Applying~(a) to $\boldsymbol{\ell}_{2q}^\top \mathbf{u}^{\circ(2p)}$ gives $\boldsymbol{\ell}_{2q}^\top \mathbf{u}^{\circ(2p)} = 2^{1-2p} \sum_{k=q}^{p} (\mathbf{U}_{\mathrm{even}})_{q,k} \binom{2p}{p-k}$ for $q \le p$ and $0$ for $q > p$. By the standard power-to-Chebyshev inversion identity~\cite{MasonHandscomb2003,Trefethen2013}, the coefficient of $u^{2q}$ in $T_{2k}(u)$ is $(\mathbf{U}_{\mathrm{even}})_{q,k}$; hence the upper-triangular matrix with $(k,p)$-entry $2^{1-2p}\binom{2p}{p-k}$ is the inverse of $\mathbf{U}_{\mathrm{even}}$, proving $\boldsymbol{\ell}_{2q}^\top \mathbf{u}^{\circ(2p)} = \delta_{q,p}$.

(c)~Applying~(a) to \eqref{eq:cheb_extractor_vec} gives $\|\boldsymbol{\ell}_{2q}\|_2^2 = \frac{2}{N_{\mathrm{c}}}\sum_{k=q}^Q ((\mathbf{U}_{\mathrm{even}})_{q,k})^2$; Cauchy--Schwarz and $|T_{2k}(u_j)| \le 1$ establish \eqref{eq:extractor_norms}.
\end{proof}

\subsection{Error bounds and degree identification}\label{subsec:chebyshev_bounds}

Set $c_{2q}(\x; \vv) := \frac{1}{(2q)!} D_{\vv}^{2q} J(\x)$ and average over $\capw_{\mathrm{id}}$ via $\bar{c}_{2q}(\x; \capw_{\mathrm{id}}) := \frac{1}{K_{\mathrm{id}}}\sum_{d=1}^{K_{\mathrm{id}}} c_{2q}(\x; \vv_d)$.

\begin{theorem}\label{thm:chebyshev_error}
Suppose $X \subset \R^n$ is open, $J \in C^{2Q+2}(X)$, $r > 0$, and $N_{\mathrm{c}} \ge 2Q + 1$. Assume that on a convex compact set $\mathcal{K} \subset X$ containing $\x + r u_j \vv_d$ for all $j, d$, $\sup_{\zz \in \mathcal{K}, \vv \in \Sphere^{n-1}} |D_{\vv}^{2Q+2} J(\zz)| \le M_{2Q+2}$, and $|\eta_{d,j}| \le \bar{\eta}$ in \eqref{eq:cheb_samples}. Then for every $q \in \{1, \dots, Q\}$:
\begin{enumerate}
  \item[(a)]
  \begin{equation}\label{eq:cheb_err_bound}
    \bigl|\hat{\bar{c}}_{2q}(\x) - \bar{c}_{2q}(\x;\capw_{\mathrm{id}})\bigr|
    \le \delta_{2q}(r)
    := \|\boldsymbol{\ell}_{2q}\|_1 \Bigl(\frac{M_{2Q+2}}{(2Q+2)!}\, r^{2Q+2-2q} + \frac{\bar{\eta}}{r^{2q}}\Bigr).
  \end{equation}
  In particular, minimizing $\delta_{2q}(r)$ over $r > 0$ ($\bar{\eta} > 0$) gives $r \asymp \bar{\eta}^{\frac{1}{2Q+2}}$ and $\delta_{2q}(r) = \mathcal{O}(\bar{\eta}^{\frac{2Q+2-2q}{2Q+2}})$.
  \item[(b)] If $\capw_{\mathrm{id}}$ is order-$2q$ isotropic (\cref{def:isotropic_W}), then
  \begin{equation}\label{eq:polyharmonic_trace}
    \bar{c}_{2q}(\x; \capw_{\mathrm{id}}) = \frac{c_{n,2q}}{(2q)!}\, \Delta^q J(\x), \qquad
    c_{n,2q} = \frac{(2q-1)!!}{n(n+2)\cdots(n+2q-2)}.
  \end{equation}
\end{enumerate}
\end{theorem}

\begin{proof}
(a)~Fix $d \in \{1, \dots, K_{\mathrm{id}}\}$. For each $j \in \{1, \dots, N_{\mathrm{c}}\}$, expanding $J(\x + r u_j \vv_d)$ about $\x$ with order-$(2Q+2)$ Lagrange remainder $|R_{d,j}| \le \frac{M_{2Q+2}}{(2Q+2)!}r^{2Q+2}$ (using $|u_j| \le 1$) and applying $r^{-2q}\boldsymbol{\ell}_{2q}^\top$ via \eqref{eq:monomial_exact} gives
\begin{equation*}
  \bigl|\hat{c}_{2q}(\x; \vv_d) - c_{2q}(\x; \vv_d)\bigr|
  = \left|\frac{1}{r^{2q}}\sum_{j=1}^{N_{\mathrm{c}}}\ell_{2q,j}(R_{d,j} + \eta_{d,j})\right|
  \le \delta_{2q}(r).
\end{equation*}
Averaging over $d = 1, \dots, K_{\mathrm{id}}$ proves \eqref{eq:cheb_err_bound}; solving $\delta_{2q}'(r) = 0$ gives the stated optimal scaling.
(b)~Since $\vv \mapsto D_{\vv}^{2q} J(\x)$ is homogeneous of degree $2q$, \cref{def:isotropic_W} and \cref{eq:sphere_moment_tensor} give $\bar{c}_{2q}(\x; \capw_{\mathrm{id}}) = \frac{1}{(2q)!}\mathbb{E}_{\vv}[D_{\vv}^{2q} J(\x)] = \frac{c_{n,2q}}{(2q)!}\Delta^q J(\x)$.
\end{proof}

For positive thresholds $\{\tau_{2q}\}_{q=1}^Q$, define the one-sided threshold rule:
\begin{equation}\label{eq:sieve_def}
  \mathcal{S}(\x) = \{2q \in \{2,\dots,2Q\} : \hat{\bar{c}}_{2q}(\x) > \tau_{2q}\}, \;\;
  \hat{m}(\x) =
  \begin{cases}
    \min \mathcal{S}(\x), & \mathcal{S}(\x) \neq \emptyset, \\
    2Q, & \mathcal{S}(\x) = \emptyset.
  \end{cases}
\end{equation}

\begin{theorem}\label{thm:degree_recovery}
Suppose $J \in C^{2Q+2}(X)$ satisfies \cref{assump:flat_objective} with unknown even degree $m^* = 2q^* \in \{2, \dots, 2Q\}$ on $\Sball_{\x^*}^{\delta_0} \subset X$ and lower bound $\alpha_1 > 0$ on $P_{m^*}$. Let $\capw_{\mathrm{id}} \in \R^{n \times K_{\mathrm{id}}}$ have unit columns, and let $r > 0$ ($\Sball_{\x^*}^{\delta_0 + r} \subset X$) and $\bar{\eta} \ge 0$ satisfy
\begin{equation}\label{eq:threshold_gap}
  \delta_{2q}(r) < \tau_{2q} \quad (1 \le q < q^*)
  \qquad \text{and} \qquad
  \tau_{m^*} + \delta_{m^*}(r) < \alpha_1,
\end{equation}
with $\delta_{2q}(r)$ from \eqref{eq:cheb_err_bound} on $\mathcal{K} := \Sball_{\x^*}^{\delta_0 + r}$. Then:
\begin{enumerate}
  \item[(a)] There exists $\delta_1' \in (0, \delta_0)$ such that $\hat{\bar{c}}_{m^*}(\x) > \tau_{m^*}$ and hence $\hat{m}(\x) \le m^*$ for all $\x \in \Sball_{\x^*}^{\delta_1'}$.
  \item[(b)] There exists $\delta_{\mathrm{id}} \in (0, \delta_1']$ such that
  \begin{equation}\label{eq:exact_recovery}
    \hat{m}(\x) = m^* \qquad \forall\, \x \in \Sball_{\x^*}^{\delta_{\mathrm{id}}}.
  \end{equation}
\end{enumerate}
\end{theorem}

\begin{proof}
By \cref{assump:flat_objective}, $\bar{c}_{2q}(\x^*; \capw_{\mathrm{id}}) = 0$ ($1 \le q < q^*$) and $\bar{c}_{m^*}(\x^*; \capw_{\mathrm{id}}) = \frac{1}{K_{\mathrm{id}}}\sum_{d=1}^{K_{\mathrm{id}}} P_{m^*}(\vv_d) \ge \alpha_1$. By continuity and \eqref{eq:threshold_gap}, there exist $0 < \delta_{\mathrm{id}} \le \delta_1' < \delta_0$ such that $\bar{c}_{m^*}(\x; \capw_{\mathrm{id}}) > \tau_{m^*} + \delta_{m^*}(r)$ on $\Sball_{\x^*}^{\delta_1'}$ and $|\bar{c}_{2q}(\x; \capw_{\mathrm{id}})| < \tau_{2q} - \delta_{2q}(r)$ ($1 \le q < q^*$) on $\Sball_{\x^*}^{\delta_{\mathrm{id}}}$. By \cref{thm:chebyshev_error}(a),
\begin{align*}
  \hat{\bar{c}}_{m^*}(\x) &\ge \bar{c}_{m^*}(\x; \capw_{\mathrm{id}}) - \delta_{m^*}(r) > \tau_{m^*} \quad (\x \in \Sball_{\x^*}^{\delta_1'}), \\
  \hat{\bar{c}}_{2q}(\x) &\le |\bar{c}_{2q}(\x; \capw_{\mathrm{id}})| + \delta_{2q}(r) < \tau_{2q} \quad (1 \le q < q^*,\; \x \in \Sball_{\x^*}^{\delta_{\mathrm{id}}}),
\end{align*}
giving $m^* \in \mathcal{S}(\x)$ on $\Sball_{\x^*}^{\delta_1'}$ ($\hat{m}(\x) \le m^*$) and $\min\mathcal{S}(\x) = m^*$ on $\Sball_{\x^*}^{\delta_{\mathrm{id}}}$.
\end{proof}

\begin{remark}\label{rem:sieve_safety}
Two design choices in \eqref{eq:sieve_def} are essential for stability. First, taking $\min \mathcal{S}(\x)$ rather than $\max \mathcal{S}(\x)$ prevents higher-order non-flat terms from triggering an overestimate of $m^*$. For example, on $J(x) = 1 - \cos(x)$ ($m^* = 2$), the Taylor expansion at $x^* = 0$ contains nonzero terms of all even orders $2q \ge 2$ with alternating signs; taking $\max \mathcal{S}(x)$ or $\max\{2q : |\hat{\bar{c}}_{2q}(x)| > \tau_{2q}\}$ could select a high order $2q \ge 4$ even at $x^* = 0$, whereas $\min \mathcal{S}(x)$ selects $m^* = 2$. Second, using the one-sided positivity test $\hat{\bar{c}}_{2q}(\x) > \tau_{2q}$ rather than $|\hat{\bar{c}}_{2q}(\x)| > \tau_{2q}$ ignores concave directions where $\bar{c}_{2q}(\x; \capw_{\mathrm{id}}) < 0$, and for $J(x) = x^2 + x^4$ ($m^* = 2$), the quadratic term dominates near $x^* = 0$ so $\min \mathcal{S}(x) = 2$ even though $c_4(0) = 1 > 0$. Notice also from \cref{thm:consistent_realization} that if $\hat{m}(\x) < m^*$ temporarily far from $\x^*$ because a lower-order term is locally nonzero, the order-$\hat{m}$ non-commutative Heun cycle still tracks the active $\hat{m}$th derivative without the $\mathcal{O}(\alpha^{4-m^*})$ instability that overestimating $m^*$ could introduce when $\beta$ is scaled for $m^*$. While \cref{thm:degree_recovery} states the theoretical sufficient condition $\tau_{m^*} + \delta_{m^*}(r) < \alpha_1$, in practice $\tau_{2q}$ is chosen as a small positive floor above numerical and sampling noise.
\end{remark}

\subsection{Adaptive non-commutative Heun algorithm}\label{subsec:adaptive_algorithm}

Coupling \eqref{eq:sieve_def} with \cref{alg:single_loop} (probing every $P \ge 1$ cycles with order-$m$ isotropic $\capw_m$ and $\beta_m = c_\beta \alpha_m^{(m+1)/3}$) gives \cref{alg:adaptive_m} (code and tutorial in~\cite{abdelfattah2026noncommutative}).

\begin{algorithm}[htbp]
\caption{Degree-adaptive nested non-commutative Heun optimization}
\label{alg:adaptive_m}
\begin{algorithmic}[1]
\REQUIRE $\x_0 \in \R^n$, $m_{\max} = 2Q$, $N_{\mathrm{c}} \ge 2Q+1$, $r > 0$, $P \ge 1$, $\capw_{\mathrm{id}}$, $\{\tau_{2q}\}$, $\{\capw_{2q}, \alpha_{2q}, \beta_{2q}\}_{q=1}^Q$, $K_{\mathrm{cyc}}$.
\STATE Precompute $\{u_j\}_{j=1}^{N_{\mathrm{c}}}$ via \eqref{eq:cheb_nodes} and $\{\boldsymbol{\ell}_{2q}\}_{q=1}^Q$ via \eqref{eq:U_even}--\eqref{eq:cheb_extractor_vec}.
\FOR{$k = 0, \dots, K_{\mathrm{cyc}}-1$}
  \STATE \textbf{if} $k \bmod P = 0$ \textbf{then} sample $y_{d,j} = J(\x_k + r u_j \vv_d) + \eta_{d,j}$, compute $\hat{\bar{c}}_{2q}(\x_k)$ via \eqref{eq:c_hat_def}, set $\hat{m}_k = \hat{m}(\x_k)$ via \eqref{eq:sieve_def}; \textbf{else} $\hat{m}_k \leftarrow \hat{m}_{k-1}$.
  \STATE Advance $\x_{k+1}$ from $\x_k$ via one cycle of \cref{alg:single_loop} with $m = \hat{m}_k$, $\capw_{\hat{m}_k}$, $(\alpha_{\hat{m}_k}, \beta_{\hat{m}_k})$.
\ENDFOR
\RETURN $\x_{K_{\mathrm{cyc}}}$.
\end{algorithmic}
\end{algorithm}

\begin{theorem}\label{thm:adaptive_convergence}
Suppose $J \in C^{2Q+2}(X)$ satisfies \cref{assump:flat_objective} with unknown even degree $m^* \in \{2, \dots, 2Q\}$ on $\Sball_{\x^*}^{\delta_0} \subset X$, and let the hypotheses of \cref{thm:degree_recovery} hold on $\Sball_{\x^*}^{\delta_{\mathrm{id}}}$ ($\delta_{\mathrm{id}} \in (0, \delta_0)$). Suppose further that for order $m^*$, $\beta_{m^*} = c_\beta \alpha_{m^*}^{(m^*+1)/3}$ with $\alpha_{m^*} > 0$ small enough that \cref{thm:lyapunov_pes} holds on $\Sball_{\x^*}^{\delta_{\mathrm{id}}}$ (in the role of $\delta_1 < \delta_0$) with $\rho_{m^*} = (1 - \gamma_{m^*} h_{\mathrm{eff},m^*})^{1/2} \in (0, 1)$ and $R_{m^*}(\alpha_{m^*}, \beta_{m^*}) := \sqrt{\frac{2 C_{1,m^*}}{\gamma_{m^*}}}\,\eta_{m^*}(\alpha_{m^*}, \beta_{m^*}) < \delta_{\mathrm{id}}$. Then for every $\x_0 \in \Sball_{\x^*}^{\delta_{\mathrm{id}}}$, \cref{alg:adaptive_m} satisfies:
\begin{enumerate}
  \item[(a)] $\hat{m}_k = m^*$ for all $k \ge 0$;
  \item[(b)] for all $k \ge 0$,
  \begin{equation}\label{eq:adaptive_pes}
    \|\x_k - \x^*\| \le \rho_{m^*}^{k} \|\x_{0} - \x^*\| + R_{m^*}(\alpha_{m^*}, \beta_{m^*}).
  \end{equation}
\end{enumerate}
\end{theorem}

\begin{proof}
At $k = 0$, \cref{thm:degree_recovery}(b) gives $\hat{m}_0 = m^*$. Since $\Sball_{\x^*}^{\delta_{\mathrm{id}}}$ is forward invariant under one order-$m^*$ cycle by \cref{thm:lyapunov_pes}(a) (using $R_{m^*} < \delta_{\mathrm{id}}$), induction gives $\x_k \in \Sball_{\x^*}^{\delta_{\mathrm{id}}}$ and $\hat{m}_k = m^*$ for all $k \ge 0$, proving~(a). Iterating \cref{eq:lyap_contraction} proves~(b).
\end{proof}
If initialized outside $\Sball_{\x^*}^{\delta_{\mathrm{id}}}$, entering $\Sball_{\x^*}^{\delta_{\mathrm{id}}}$ at any probing cycle $k_{\mathrm{lock}} \equiv 0 \pmod P$ (e.g., after an $m = 2$ warm-start via \cref{thm:lyapunov_pas}) gives the same locking and bound for $k \ge k_{\mathrm{lock}}$.

\section{Numerical experiments and comparisons with the literature}\label{sec:experiments}

We evaluate \cref{alg:single_loop,alg:adaptive_m} in MATLAB (code and tutorial in~\cite{abdelfattah2026noncommutative}) across five benchmark groups using $\overline{P}_{m-1}^{\mathrm{sym}}(\alpha, \beta)$, comparing the raw iterate $\x_\ell$, moving-average iterate $\y_q$ from \cref{eq:telescoping_filter} (the returned/effective optimizer output), and analytical reference $\x_{k+1}^{\mathrm{ref}} = \x_k^{\mathrm{ref}} - \heff \F_m(\x_k^{\mathrm{ref}}; \capw)$ (\cref{tab:benchmarks}).

\begin{table}[htbp]
\footnotesize
\setlength{\tabcolsep}{4pt}
\caption{Summary of numerical benchmarks for \cref{alg:single_loop}.}\label{tab:benchmarks}
\begin{center}
  \begin{tabular}{@{}lcccccc@{}}
    \toprule
    Benchmark & $m$ & $M$ & $(\alpha, \beta)$ & Cycles & $\|\y - \x^*\|$ & $|J(\y) - J^*|$ \\
    \midrule
    1D $4(\cosh(x-0.5)-1)^2$ ($x \in \R$) & $4$ & $33$ & $(0.10, 0.50)$ & $1200$ & $2.27 \times 10^{-7}$ & $2.65 \times 10^{-27}$ \\
    1D $4(\cosh(x-0.5)-1)^2$ ($m=2$, $x \in \R$) & $2$ & $8$ & $(0.10, 0.50)$ & $1200$ & $3.88 \times 10^{-2}$ & $2.26 \times 10^{-6}$ \\
    1D $8(\cosh(x-0.5)-1)^3$ ($x \in \R$) & $6$ & $129$ & $(0.065, 0.75)$ & $12000$ & $2.02 \times 10^{-4}$ & $6.88 \times 10^{-23}$ \\
    1D $(x-0.5)^8$ ($x \in \R$) & $8$ & $513$ & $(0.15, 0.06)$ & $1800$ & $2.94 \times 10^{-4}$ & $5.59 \times 10^{-29}$ \\
    1D $(x-0.5)^{10}$ (Kahan, $x \in \R$) & $10$ & $2049$ & $(0.18, 0.005)$ & $1400$ & $3.24 \times 10^{-3}$ & $1.29 \times 10^{-25}$ \\
    \midrule
    1D $J^*=5$ offset (sep.\ $\beta$, $x \in \R$) & $4$ & $33$ & $(0.14, 0.015)$ & $10000$ & $2.01 \times 10^{-5}$ & $< 10^{-15}$ \\
    1D $J^*=5$ offset (sep.\ $\beta$, $x \in \R$) & $6$ & $129$ & $(0.16, 0.006)$ & $15000$ & $5.60 \times 10^{-4}$ & $< 10^{-15}$ \\
    \midrule
    2D coupled quartic (axes, $\x \in \R^2$) & $4$ & $66$ & $(0.12, 0.15)$ & $4000$ & $1.07 \times 10^{-4}$ & $1.16 \times 10^{-17}$ \\
    2D coupled quartic (4-dir., $\x \in \R^2$) & $4$ & $132$ & $(0.12, 0.15)$ & $2500$ & $5.19 \times 10^{-5}$ & $1.09 \times 10^{-18}$ \\
    2D $J_A$ example (axes, $\x \in \R^2$) & $4$ & $66$ & $(0.17, 0.06)$ & $250$ & $\approx 1.10$ (escapes) & diverges \\
    2D $J_A$ example (4-dir., $\x \in \R^2$) & $4$ & $132$ & $(0.17, 0.06)$ & $4000$ & $\approx 6.0 \times 10^{-4}$ & $\approx 1.3 \times 10^{-13}$ \\
    \bottomrule
  \end{tabular}
\end{center}
\end{table}

\subsection{One-dimensional benchmarks}\label{subsec:exp_1d}
\begin{figure}[htbp]
  \centering
  \subfloat[Full trajectory ($1200$ cycles).]{%
    \label{fig:m4_conv_full}%
    \includegraphics[width=0.47\textwidth]{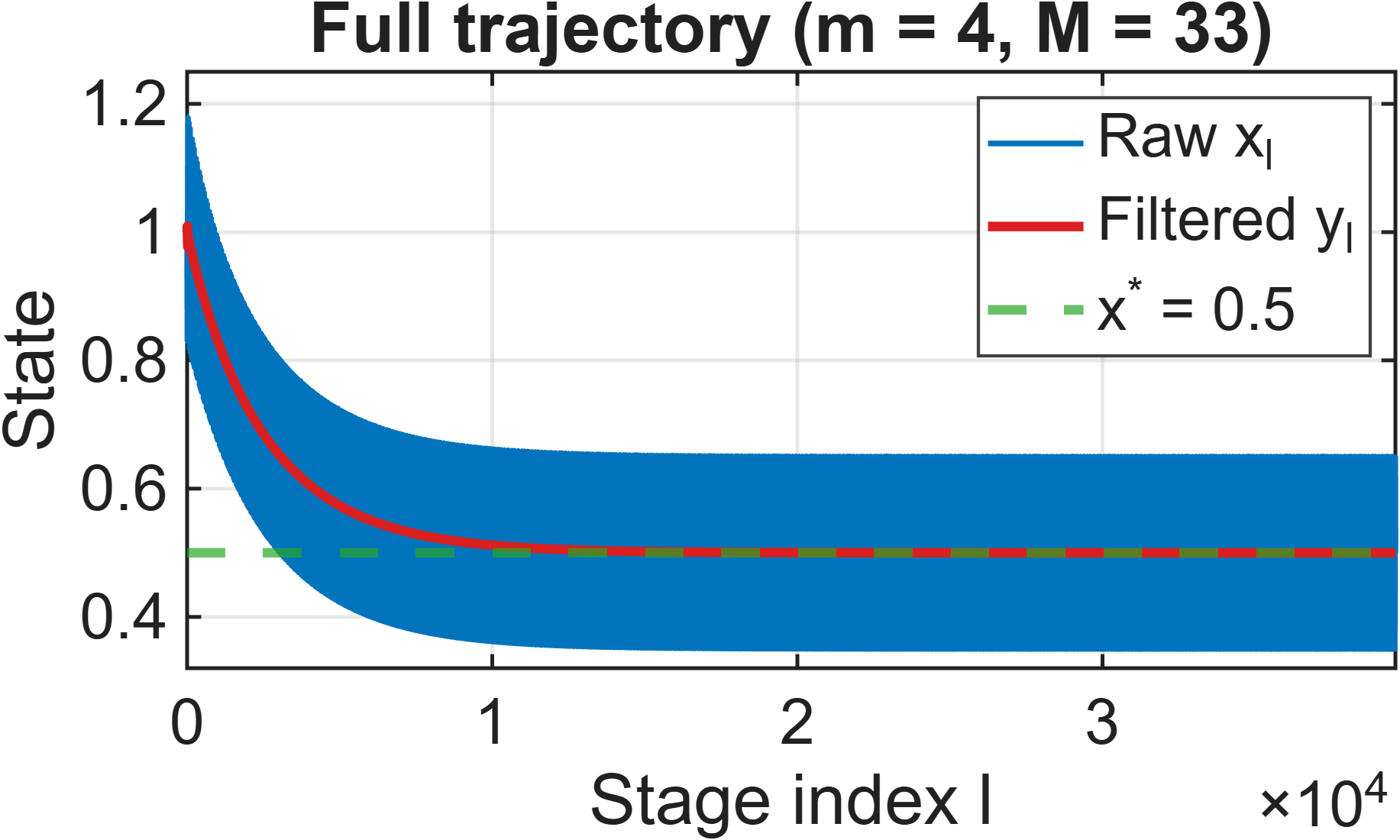}%
  }\hfill
  \subfloat[First $4$ cycles ($132$ stages).]{%
    \label{fig:m4_conv_zigzag}%
    \includegraphics[width=0.47\textwidth]{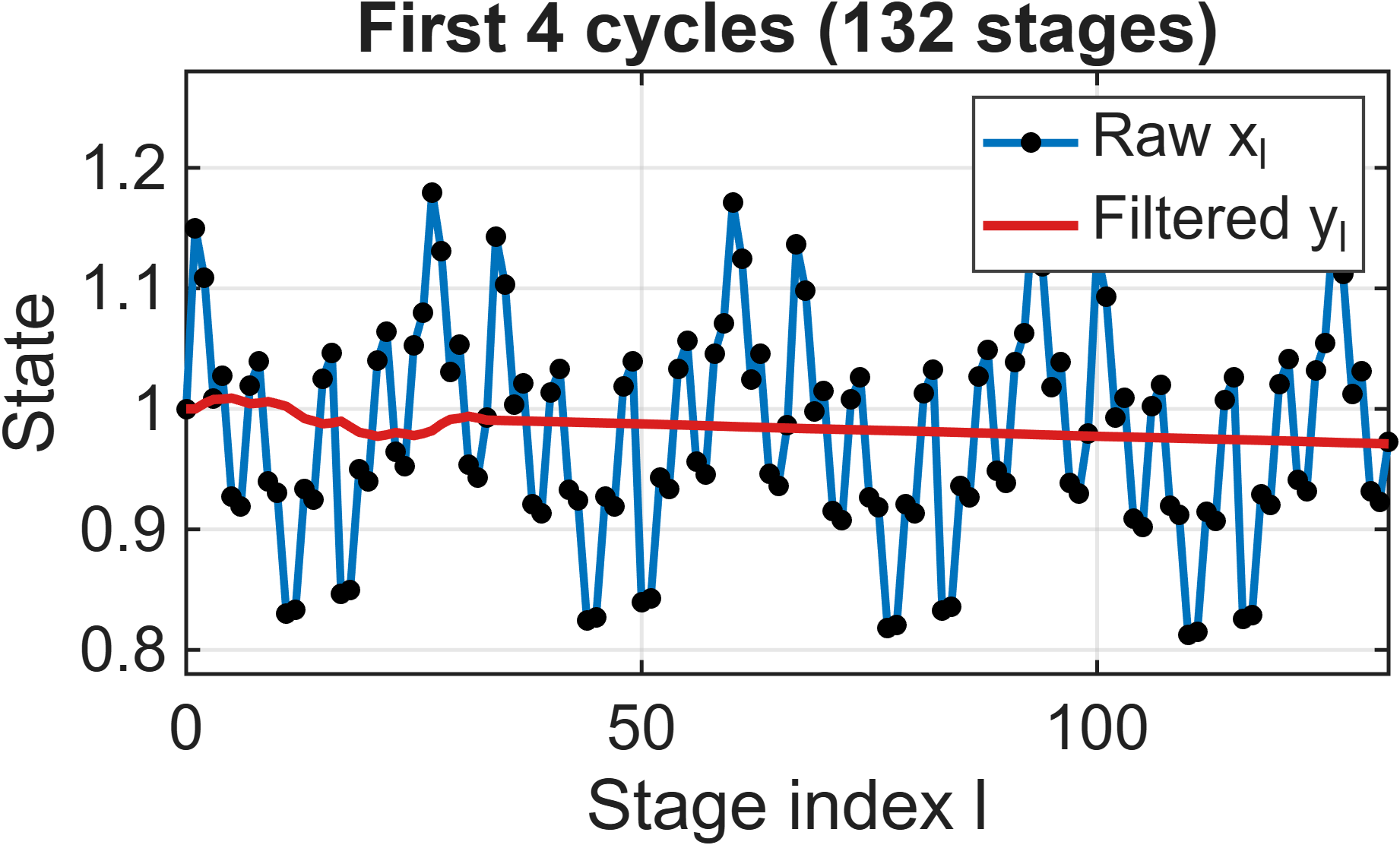}%
  }
  \caption{Raw non-commutative Heun trajectory $x_\ell$ (blue) and returned moving-average optimizer trajectory (red) on $J_4(x) = 4(\cosh(x - 0.5) - 1)^2$ ($m = 4$, $M = 33$, $\alpha = 0.10$, $\beta = 0.50$).}
  \label{fig:m4_convergence_zigzag}
\end{figure}

\begin{figure}[htbp]
  \centering
  \includegraphics[width=0.82\textwidth]{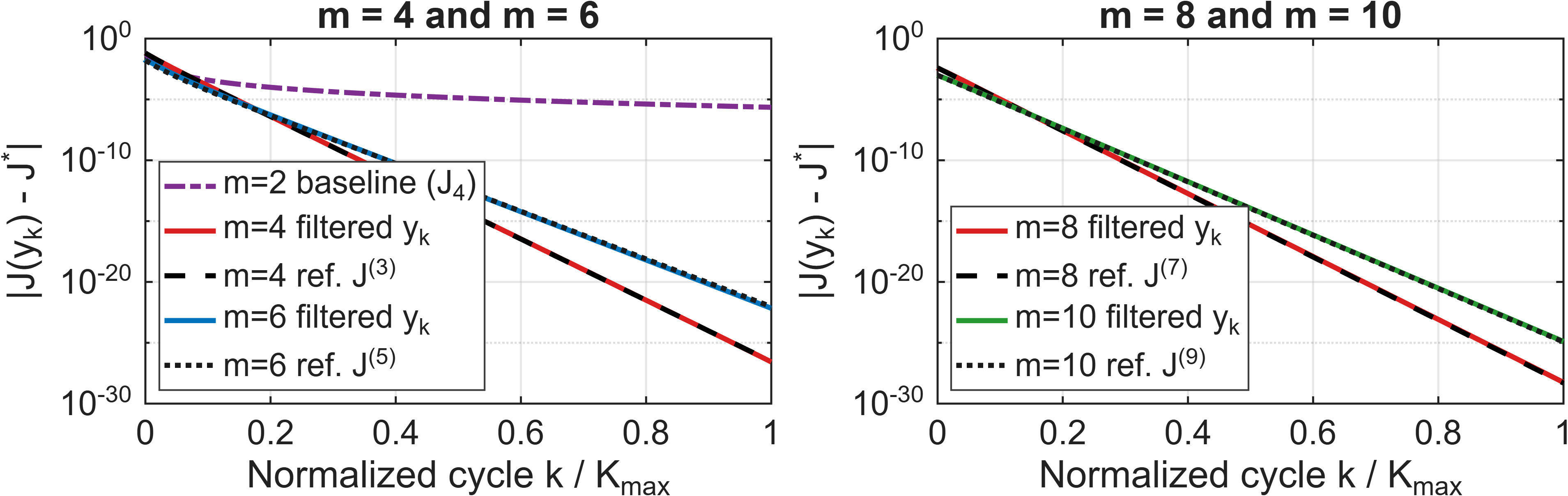}
  \caption{Objective-error decay $|J(y_k) - J^*|$ of the returned moving-average iterate $y_k$ (solid lines) vs.\ the analytical $J^{(m-1)}$ reference (dashed lines) for $m = 4, 6$ (left) and extremely flat cases of $m = 8, 10$ (right), with the $m = 2$ baseline on $J_4$. Exponential (linear) convergence is verified for all tested extremely flat-bottomed objectives.}
  \label{fig:scalar_benchmarks}
\end{figure}

We test four 1D problems ($x_0 = 1$, $x^* = 0.5$): $J_4(x) = 4(\cosh(x-0.5)-1)^2$, tested with $m = 4$ vs.\ $2$; $J_6(x) = 8(\cosh(x-0.5)-1)^3$, with $m = 6$; $J_8(x) = (x-0.5)^8$, with $m = 8$; and $J_{10}(x) = (x-0.5)^{10}$, with $m = 10$ using Kahan summation. \Cref{fig:m4_convergence_zigzag} shows how the moving-average filter (the returned/effective optimizer trajectory) removes the intra-cycle probing oscillations of $x_\ell$ on $J_4$. Across all four orders (\cref{fig:scalar_benchmarks}), the moving-average output $y_k$ (solid curves, matching the tighter bound in \cref{thm:lyapunov_pes}(c)) tracks the analytical $J^{(m-1)}$ recursion with exponential decay to $10^{-23}$--$10^{-29}$ (staying within a $0.132$ $\log_{10}$ gap on $J_6$), whereas the $m = 2$ baseline stalls at $2.26 \times 10^{-6}$ on $J_4$.

\subsection{Comparison with tensor methods}\label{subsec:exp_tensor}
\begin{figure}[htbp]
  \centering
  \includegraphics[width=0.52\textwidth]{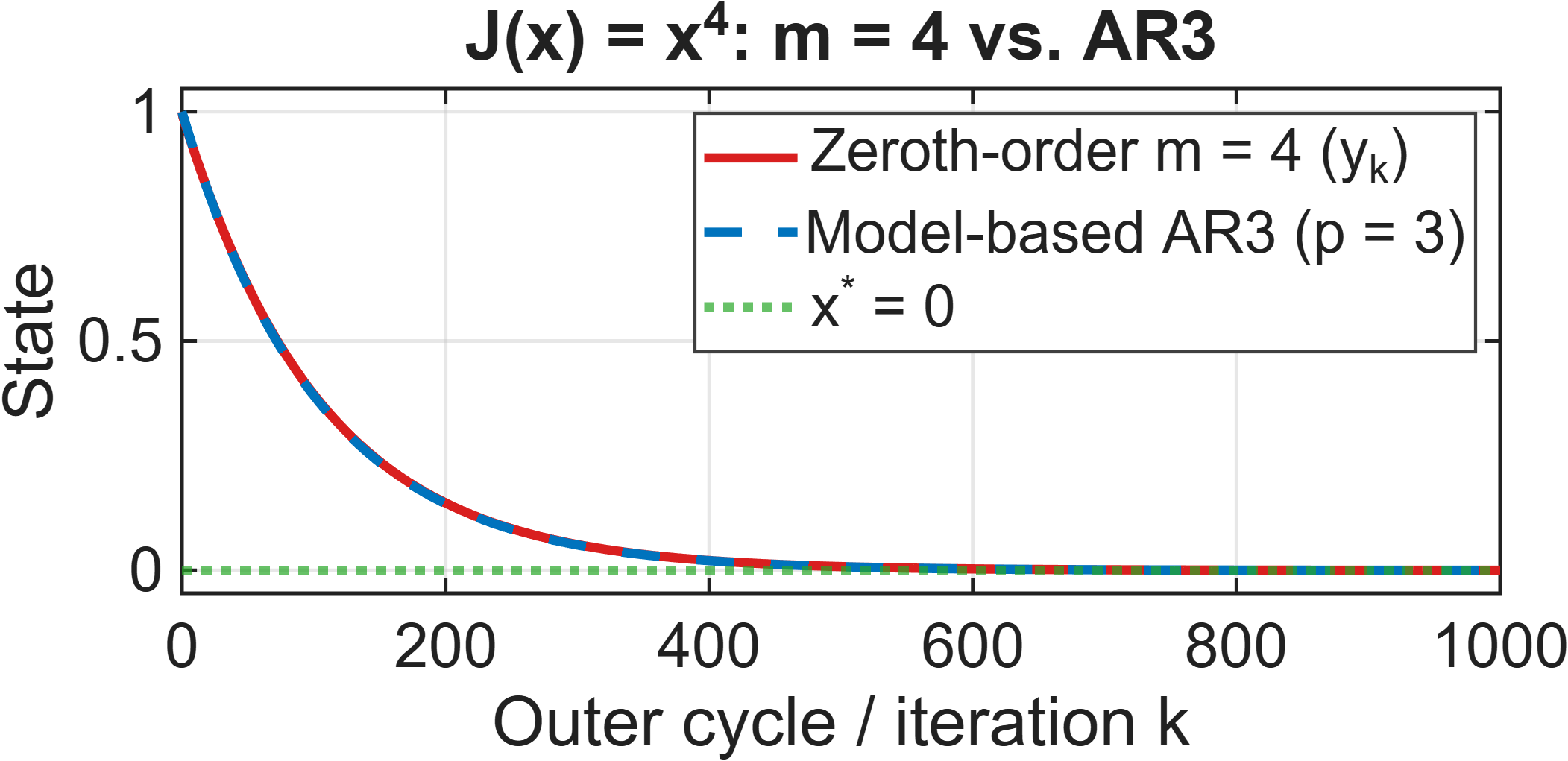}
  \caption{Scalar comparison on $J(x) = x^4$ between our simple, zeroth-order \cref{alg:single_loop} ($m = 4$, $\alpha = 0.20$, $\beta = 0.05$) and model-based $\mathrm{AR}3$ requiring tensor computations and orders of magnitude higher complexity, under matched contraction $\lambda = 24\heff = 0.0096$. Results are almost identical.}
  \label{fig:tensor_comparison}
\end{figure}

First, on $J(x) = x^4$ ($x_0 = 1$, $x^* = 0$), $\mathrm{AR}3$ ($p = 3$)~\cite{Nesterov2021,DoikovNesterov2022} uses $J', J'', J^{(3)}$ and $L_3 = 24$ to solve $\frac{H}{6}s^3 + 12x_k s^2 + 12x_k^2 s + 4x_k^3 = 0$ ($H \ge 72$), giving $s = -\lambda x_k$, $\lambda = (1 + ((H-24)/24)^{1/3})^{-1}$. \Cref{alg:single_loop} ($m = 4$, $\alpha = 0.20$, $\beta = 0.05$, $\heff = 4 \times 10^{-4}$) uses only $J(x)$ and matches $\lambda = 24\heff = 0.0096$ (\cref{fig:tensor_comparison}).

\begin{figure}[htbp]
  \centering
  \includegraphics[width=0.78\textwidth]{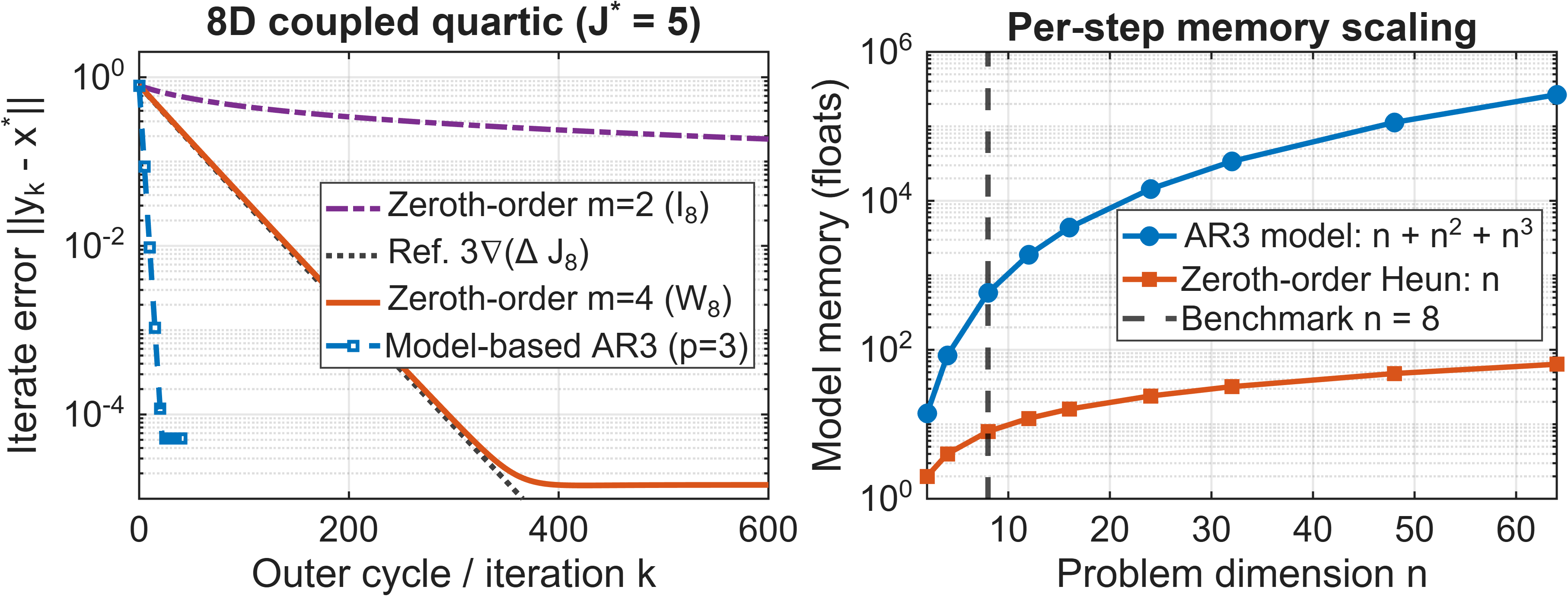}
  \caption{Eight-dimensional coupled quartic $J_8(\x)$ ($J_8(\x^*) = 5$). Left: iterate error of zeroth-order $m = 4$ ($\capw_8$), its $3\nabla(\Delta J_8)$ reference, zeroth-order $m = 2$ ($\II_8$), and model-based $\mathrm{AR}3$. Right: model storage ($n + n^2 + n^3$ vs.\ $n$ floats) for $n \in [2, 64]$.}
  \label{fig:highdim_tensor}
\end{figure}

Second, on the coupled uniformly convex quartic in $\R^8$ ($J_8(\x^*) = 5$, $\x^* = \zero$):
\begin{equation*}
  J_8(\x) := \frac{1}{4}\|\x\|^4 + \frac{1}{2}(\x^\top \mathbf{Q}\x)^2 + \frac{1}{4}\sum_{i=1}^8 (x_i - x_{i+1})^4 + 5 \qquad (x_9 := x_1),
\end{equation*}
with $Q_{ii} = 1$, $Q_{i,i\pm 1} = 0.25$, we run \cref{alg:single_loop} ($m = 4$, $\alpha = 0.18$, $\beta = 0.02$) using $\capw_8 := [\II_8,\, \II_8,\, \mathbf{H}_8] \in \R^{8 \times 80}$, where $\mathbf{H}_8 \in \{\pm 1/\sqrt{8}\}^{8 \times 64}$ is the dual-distance-$5$ binary code orthogonal to $(1,1,1,1,1,0,0,0)$ and $(0,0,0,1,1,1,1,1)$ (moment errors $\le 1.74 \times 10^{-18}$, $\lambda_{\min}(\mathbf{A}_4(\capw_8)) = 217.44$). From $\x_0 = (0.35,\allowbreak -0.25,\allowbreak 0.30,\allowbreak -0.20,\allowbreak 0.25,\allowbreak -0.35,\allowbreak 0.20,\allowbreak -0.30)^\top$, we compare against $m = 2$ with $\capw = \II_8$ ($\alpha = 0.08$, $\beta = 0.05$; the setting of~\cite{FeilingZellerEbenbauer2018,FeilingBelabbasEbenbauer2022}) and model-based (i.e., white-box) $\mathrm{AR}3$~\cite{Nesterov2021,DoikovNesterov2022,CartisHauserLiuWelzelZhu2026} ($H = 150$, avg.\ $3.0$ Newton solves/step). In \cref{tab:highdim_tensor,fig:highdim_tensor}, model-based $\mathrm{AR}3$ takes fewer outer steps ($40$), whereas our $m = 4$ method achieves a $\sim 10^4\times$ accuracy gain over $m = 2$ using only scalar $J_8$ and $8$ floats of dynamic memory (vs.\ $584$ floats at $n = 8$, $266{,}304$ at $n = 64$; $\capw_8$ is generated on the fly).

\begin{table}[htbp]
\footnotesize
\setlength{\tabcolsep}{4pt}
\centering
\caption{Comparison on the $8$-dimensional coupled quartic $J_8(\x)$ ($J_8(\x^*) = 5$; dynamic state/model memory in floats). Results confirm the substantial advantages of the proposed simple, zeroth-order algorithm.}\label{tab:highdim_tensor}
\begin{tabular}{@{}lccc@{}}
  \toprule
  Method & Required Info & Dyn.\ Mem. & Final $\|\x - \x^*\|$ \\
  \midrule
  \textbf{\cref{alg:single_loop} ($m = 4$, $\capw_8$)} & \textbf{Scalar $J_8(\x)$ only} & \textbf{$8$ ($\mathcal{O}(n)$)} & \textbf{$1.46 \times 10^{-5}$} \\
  \cref{alg:single_loop} ($m = 2$, $\II_8$) & Scalar $J_8(\x)$ only & $8$ ($\mathcal{O}(n)$) & $1.85 \times 10^{-1}$ \\
  Model-based $\mathrm{AR}3$ ($p=3$)~\cite{Nesterov2021,DoikovNesterov2022} & $\nabla J_8, \nabla^2 J_8, \nabla^3 J_8, L_3$ & $584$ ($\mathcal{O}(n^3)$) & $5.19 \times 10^{-5}$ \\
  \bottomrule
\end{tabular}
\end{table}

Without these two changes, $m = 2$ Heun fails at $m \ge 4$: $\beta = \alpha$ causes bias/divergence for $J(\x^*) \neq 0$ (\cref{thm:reversibility_barrier}), and $\capw = \II_n$ misses mixed terms (\cref{prop:coord_axes,ex:coupled_counterexample}).

\subsection{Nonzero minimum value}\label{subsec:exp_reversibility}
On $J_4^{\mathrm{off}}(x) = 5 + 4(\cosh(x - 0.5) - 1)^2$ ($m = 4$) and $J_6^{\mathrm{off}}(x) = 5 + (x - 0.5)^6$ ($m = 6$, $x_0 = 1$), equal steps ($\alpha = \beta = 0.05$) stall at $1.94 \times 10^{-1}$ and $4.22 \times 10^{-1}$ (\cref{thm:reversibility_barrier}), while $\beta \propto \alpha^{5/3}, \alpha^{7/3}$ converge (\cref{tab:benchmarks}).

\subsection{Two-dimensional benchmarks}\label{subsec:exp_2d}
\begin{figure}[htbp]
  \centering
  \subfloat[Error $\|\y_q - \x^*\|$ from $\xnot = (0.5, 0.5)^\top$.]{%
    \label{fig:ja_conv}%
    \includegraphics[width=0.45\textwidth]{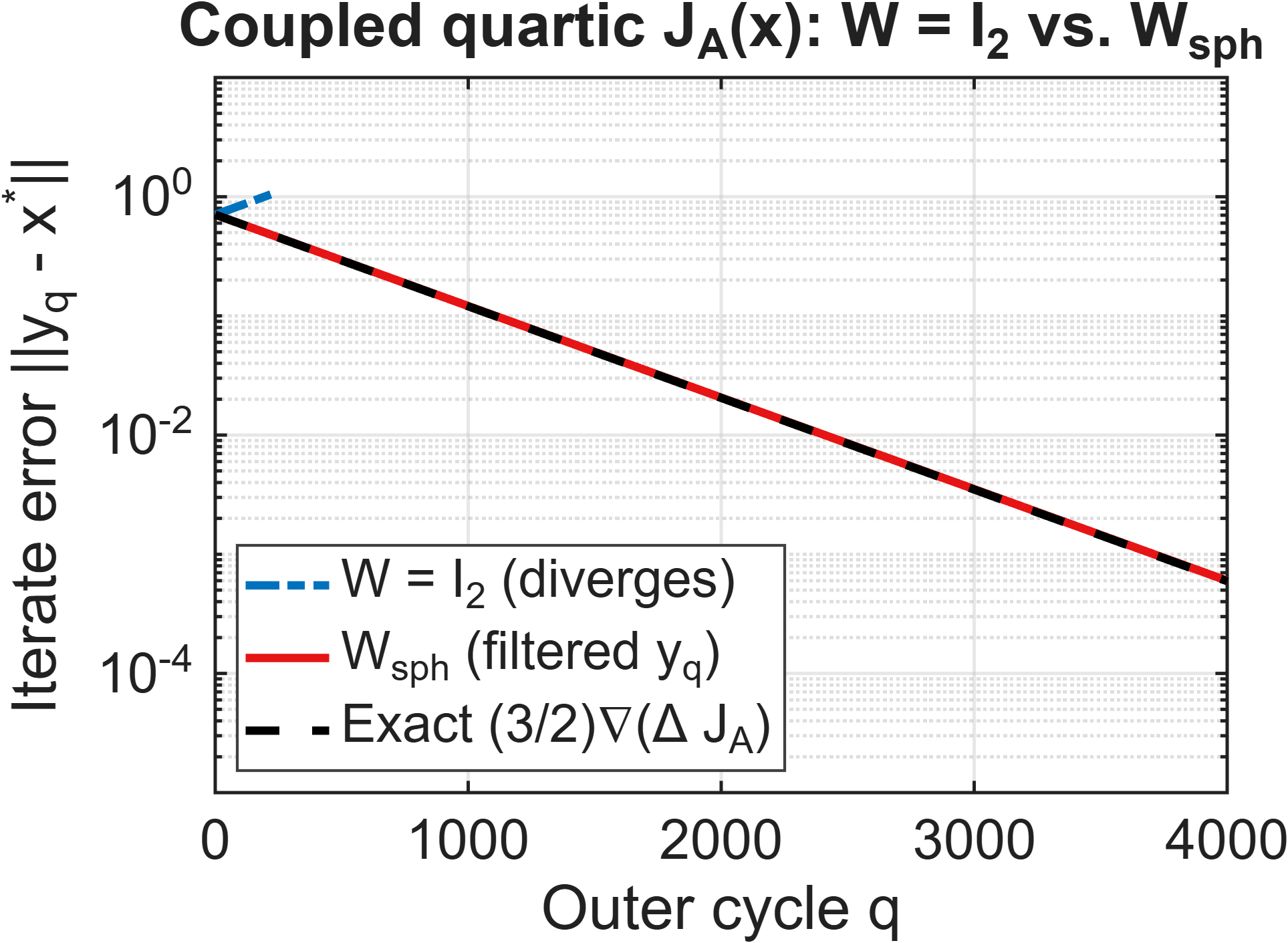}%
  }\hfill
  \subfloat[Trajectories from $\xnot = (0.65, 0.25)^\top$.]{%
    \label{fig:ja_cont}%
    \includegraphics[width=0.48\textwidth]{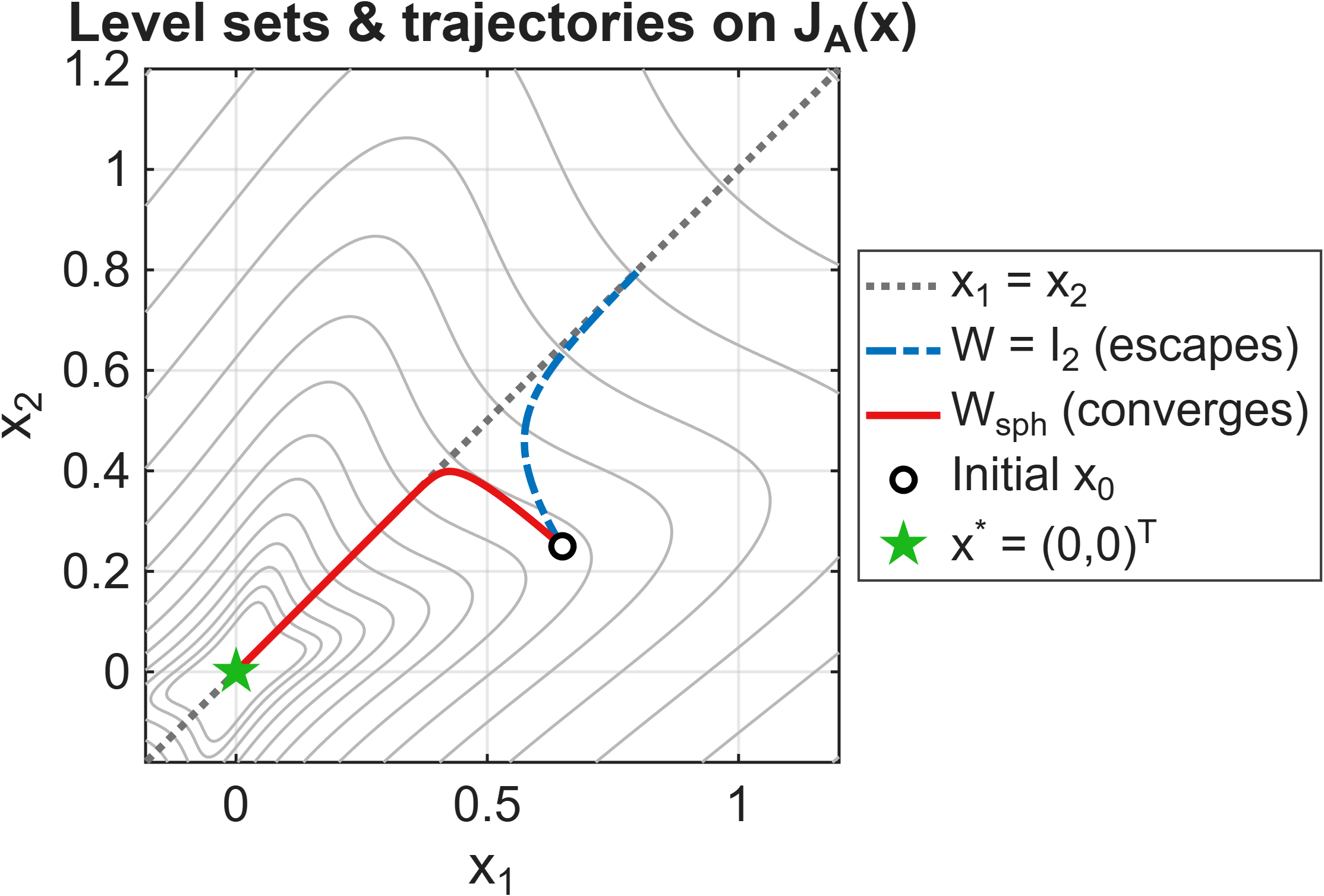}%
  }
  \caption{Coordinate-axis probing ($\capw = \II_2$, $M = 66$) vs.\ order-$4$ isotropic probing ($\capw_{\mathrm{sph}}$, $M = 132$) on $J_A(\x)$ ($m = 4$, $\alpha = 0.17$, $\beta = 0.06$). Results show the necessity and effectiveness of choosing the proposed probing criterion.}
  \label{fig:multivariable_2d}
\end{figure}

We compare $\capw = \II_2$ ($M = 66$) vs.\ $\capw_{\mathrm{sph}}$ ($M = 132$, \cref{prop:W_constructions}(b)) on two 2D quartics. On $J_{\mathrm{GE}}(\x) = (x_1 - 1)^4 + (x_1 - x_2)^4$~\cite{GrushkovskayaEisa2026} ($\xnot = \zero$, $\x^* = (1, 1)^\top$, $\alpha = 0.12$, $\beta = 0.15$), $\mathbf{A}_4(\II_2) = \bigl[\begin{smallmatrix} 48 & -24 \\ -24 & 24 \end{smallmatrix}\bigr] \succ \zero$, so both converge (\cref{tab:benchmarks}). On $J_A(\x)$ in \cref{eq:JA_counterexample} ($\alpha = 0.17$, $\beta = 0.06$), $\mathbf{A}_4(\II_2)$ has eigs.\ $\{54, -6\}$ and escapes along $x_1 = x_2$, whereas $\capw_{\mathrm{sph}}$ matches $\frac{3}{2}\nabla(\Delta J_A)$ (eigs.\ $\{6, 186\}$) and converges (\cref{fig:multivariable_2d}).

\subsection{Unknown growth degree}\label{subsec:exp_unknown_m}
\begin{figure}[htbp]
  \centering
  \subfloat[1D: $J(x) = (x - 1)^{m^*} + 5$ ($m^* \in \{2, 4, 6, 8\}$).]{%
    \label{fig:unknown_m_1d}%
    \includegraphics[width=0.78\textwidth]{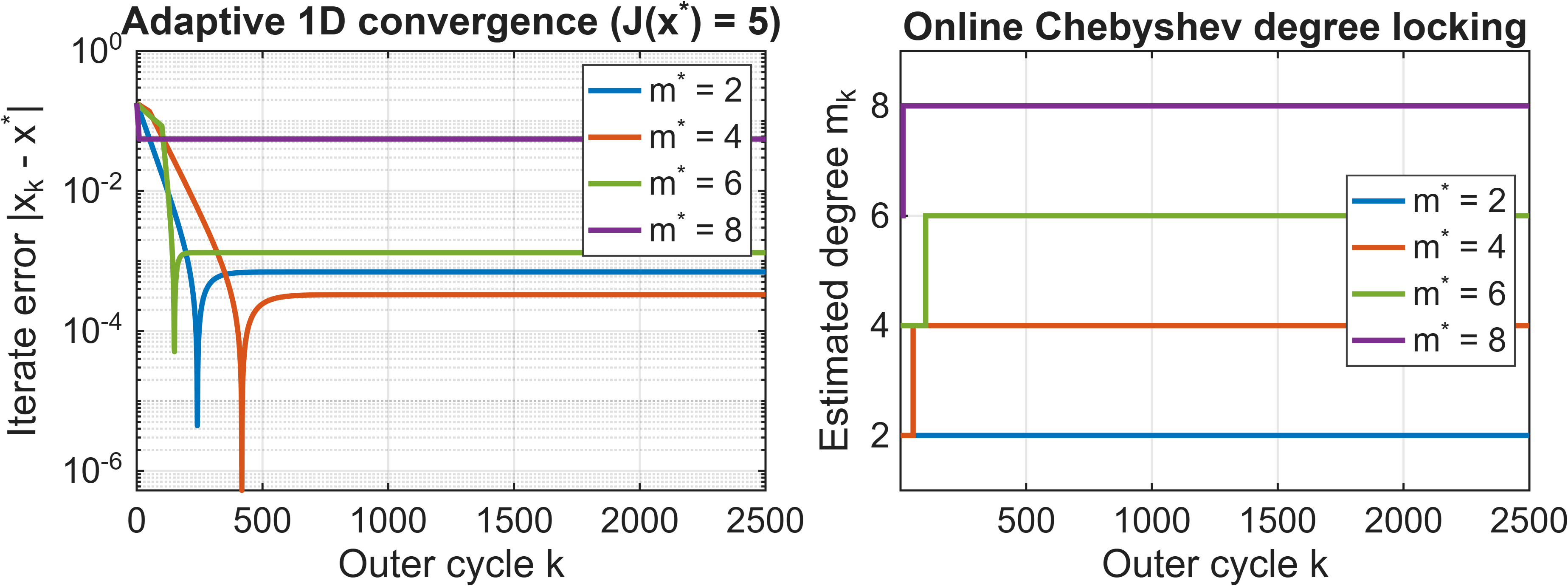}%
  }\\[0.6ex]
  \subfloat[2D: $J_A(\x) + 3$ ($m^* = 4$).]{%
    \label{fig:unknown_m_2d_ja}%
    \includegraphics[width=0.78\textwidth]{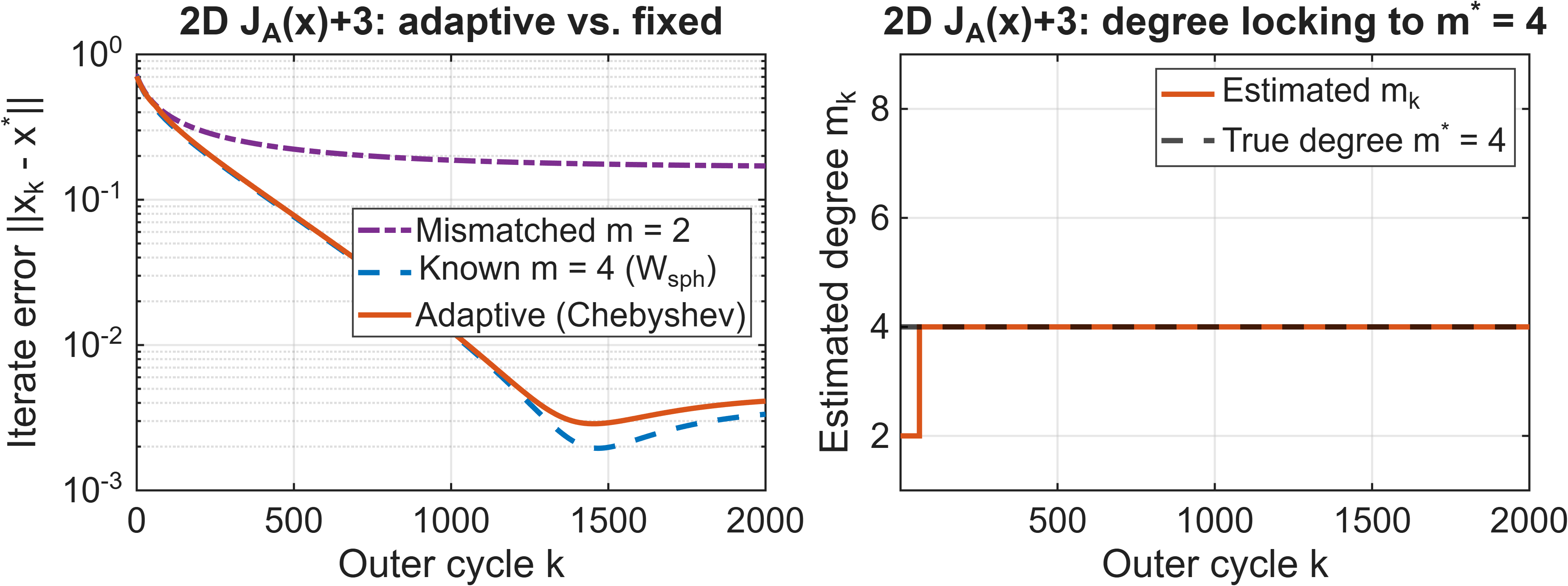}%
  }
  \caption{Adaptive optimization under unknown growth degree $m^*$ via \cref{alg:adaptive_m}. Left sub-axes show iterate error (with known-degree and mismatched $m = 2$ baselines in~(b)); right sub-axes show $\hat{m}_k$ locking onto $m^*$.}
  \label{fig:unknown_m_combined}
\end{figure}

We test \cref{alg:adaptive_m} ($m_{\max} = 8$, $Q = 4$, $N_{\mathrm{c}} = 9$, $\beta_m = 0.8\,\alpha_m^{(m+1)/3}$) without knowing $m^*$ on $J(x) = (x - 1)^{m^*} + 5$ ($m^* \in \{2, 4, 6, 8\}$, $x_0 = 1.18$, $r = 0.15$, $\tau_{2q} = 0.12$, $P = 10$) and $J_A(\x) + 3$ ($m^* = 4$, $\x_0 = (0.5, 0.5)^\top$, $r = 0.25$, $\tau_{2q} = 0.1$, $P = 20$, $\capw_{\mathrm{id}} = \capw_{\mathrm{sph}}$). In \cref{fig:unknown_m_1d,fig:unknown_m_2d_ja}, $\hat{m}_k$ locks onto $m^*$ in finite time, matching the known-degree solver.

\section{Conclusive remarks}\label{sec:conclusions}

This paper establishes a novel, simple paradigm of generalized zeroth-order optimization with exponential (linear) convergence for smooth unconstrained objectives of arbitrary even growth degree $m \ge 2$ in $\R^n$, covering quadratic ($m = 2$) minima, degenerate non-quadratic ($m \ge 4$) minima, and even unknown growth degrees $m^*$ via an online Chebyshev-node estimator. Using sign-paired nested Heun maps, separate step sizes $\beta = o(\alpha^{(m-1)/3})$, and order-$m$ isotropic probing, the proposed method achieves uniform consistency using only scalar evaluations of $J(\x)$ and $\mathcal{O}(n)$ state memory, without derivative tensors or inner subproblems. These theoretical results, along with validating and revealing numerical experiments, make us hope this new simple, model-free, and data-based optimization paradigm finds its way and expands in optimization fields (constrained, nonsmooth, stochastic, uncertainty, machine learning problems) and other emerging problems/applications across sciences, engineering, and operations research.

\appendix\crefalias{section}{appendix}
\section{Spherical average identity}\label{app:spherical_moments}
For completeness, we verify the spherical average identity \cref{eq:sphere_moment_tensor} for any $n \ge 1$ ($\x \in \R^n$) and even $m = 2q \ge 2$ (generalizing~\cite{BelyaevKhesinTabachnikov2012}). Let $\mathbb{E}_{\vv}[\cdot]$ denote the uniform average on $\Sphere^{n-1}$, and let $\capz \sim \mathcal{N}(\zero, \II_n)$ be a standard Gaussian vector in $\R^n$. Because $R := \|\capz\|$ and $\vv := \capz/\|\capz\| \sim \mathrm{Unif}(\Sphere^{n-1})$ are independent, for any indices $i_1, \dots, i_{2q} \in \{1, \dots, n\}$,
\begin{equation*}
  \mathbb{E}\bigl[Z_{i_1}\cdots Z_{i_{2q}}\bigr] = \mathbb{E}\bigl[R^{2q}\bigr]\,\mathbb{E}_{\vv}\bigl[v_{i_1}\cdots v_{i_{2q}}\bigr].
\end{equation*}
Since $R^2 \sim \chi_n^2$ has moments $\mathbb{E}[R^{2q}] = n(n+2)\cdots(n+2q-2)$, while Isserlis' theorem~\cite{Isserlis1918} (compare~\cite[Theorem~1]{Wick1950}) gives $\mathbb{E}[Z_{i_1}\cdots Z_{i_{2q}}] = \sum_{\pi \in \mathcal{P}_2(2q)} \prod_{\{a,b\} \in \pi} \delta_{i_a i_b}$ over all $(2q-1)!!$ pairings $\mathcal{P}_2(2q)$ of $\{1, \dots, 2q\}$, we obtain
\begin{equation}\label{eq:sphere_moment_pairing}
  \mathbb{E}_{\vv}\bigl[v_{i_1}\cdots v_{i_{2q}}\bigr]
  = \frac{1}{n(n+2)\cdots(n+2q-2)} \sum_{\pi \in \mathcal{P}_2(2q)} \prod_{\{a,b\} \in \pi} \delta_{i_a i_b}.
\end{equation}
For $J \in C^{2q}(X)$ and $i \in \{1, \dots, n\}$, we expand
\begin{equation*}
  \bigl(D_{\vv}^{2q-1} J(\x)\bigr)\,v_i
  = \sum_{j_1, \dots, j_{2q-1}=1}^n
    \bigl(\partial_{j_1}\cdots \partial_{j_{2q-1}} J(\x)\bigr)\,
    v_i v_{j_1}\cdots v_{j_{2q-1}}.
\end{equation*}
Taking $\mathbb{E}_{\vv}[\cdot]$ via \cref{eq:sphere_moment_pairing}, each of the $(2q - 1)!!$ pairings contracts $i$ with one derivative index and pairs the remaining $2q - 2$ indices into $q - 1$ Laplacians $\Delta$, giving $\partial_{x_i}(\Delta^{q-1} J(\x))$ each time. Hence, with $c_{n,m} := \frac{(m-1)!!}{n(n+2)\cdots(n+m-2)}$ and $2q = m$,
\begin{equation*}
  \mathbb{E}_{\vv}\Bigl[\bigl(D_{\vv}^{m-1} J(\x)\bigr)\,\vv\Bigr]
  = c_{n,m}\,\nabla\bigl(\Delta^{\frac{m}{2}-1} J(\x)\bigr),
  \qquad
  \mathbb{E}_{\vv}\bigl[D_{\vv}^{2q} J(\x)\bigr]
  = c_{n,2q}\,\Delta^q J(\x),
\end{equation*}
where the scalar identity follows by contracting \cref{eq:sphere_moment_pairing} with $\nabla^{2q} J(\x)$ (or taking the divergence of the vector identity). In particular, $m = 2$ gives $\frac{1}{n}\nabla J(\x)$ and $m = 4$ gives $\frac{3}{n(n+2)}\nabla(\Delta J(\x))$.

\section*{Acknowledgments}
During the preparation of this manuscript, the authors used an artificial intelligence tool to assist with checking and refining mathematical derivations and numerical codes. All derivations, proofs, code, and results are the intellectual product of the authors who independently verified them and assume responsibility for all content.

\bibliographystyle{siamplain}
\bibliography{references}

\end{document}

%% file: Macros.tex
\newcommand{\xnot}{\x_0}

\newcommand{\coord}{\mathbf{e}}
\newcommand{\E}{\mathbf{E}}
\newcommand{\capw}{\mathbf{W}}

\newcommand{\real}{\mathbb R}
\newcommand{\posint}{\mathbb{N}}

\newcommand{\zz}{\mathbf{z}}

\newcommand{\vv}{\mathbf{v}}

\newcommand{\f}{\mathbf{f}}

\newcommand{\F}{\mathbf{F}}

\newcommand{\g}{\mathbf{g}}

\newcommand{\x}{\mathbf{x}}

\newcommand{\y}{\mathbf{y}}

\newcommand{\II}{\mathbf{I}}

\newcommand{\D}{\mathbf{D}}

\newcommand{\RR}{\mathbf{R}}

\newcommand{\capz}{\mathbf{Z}}

\newcommand{\zero}{\mathbf{0}}

%% file: references.bib
@article{FeilingZellerEbenbauer2018,
  author  = {Jan Feiling and Amelie Zeller and Christian Ebenbauer},
  title   = {Derivative-Free Optimization Algorithms Based on Non-Commutative Maps},
  journal = {IEEE Control Systems Letters},
  volume  = {2},
  number  = {4},
  pages   = {743--748},
  month   = oct,
  year    = {2018},
}

@article{FeilingBelabbasEbenbauer2022,
  author  = {Jan Feiling and Mohamed-Ali Belabbas and Christian Ebenbauer},
  title   = {Gradient Approximation and Multivariable Derivative-Free Optimization Based on Noncommutative Maps},
  journal = {IEEE Transactions on Automatic Control},
  volume  = {67},
  number  = {12},
  pages   = {6381--6396},
  month   = dec,
  year    = {2022},
}

@article{ChuHuoEbenbauerMa2026,
  author  = {Minghui Chu and Xin Huo and Christian Ebenbauer and Kemao Ma},
  title   = {An Adaptive Accelerated Derivative-Free Optimization Algorithm Based on Noncommutative Maps},
  journal = {IEEE Transactions on Automatic Control},
  volume  = {71},
  number  = {6},
  pages   = {3559--3574},
  month   = jun,
  year    = {2026},
}

@inproceedings{GrushkovskayaEisa2025CDC,
  author    = {Victoria Grushkovskaya and Sameh A. Eisa},
  title     = {Extremum Seeking with High-Order {Lie} Bracket Approximations: Achieving Exponential Decay Rate},
  booktitle = {2025 IEEE 64th Conference on Decision and Control (CDC)},
  pages     = {2250--2255},
  month     = dec,
  year      = {2025},
  publisher = {IEEE},
}

@misc{GrushkovskayaEisa2026,
  author      = {Victoria Grushkovskaya and Sameh A. Eisa},
  title       = {Extremum Seeking with Exponential Convergence via High-Order {Lie} Bracket Approximations},
  eprint      = {2605.23029},
  eprintclass = {math.OC},
  month       = may,
  year        = {2026},
}

@article{GrushkovskayaZuyevEbenbauer2018,
  author  = {Victoria Grushkovskaya and Alexander Zuyev and Christian Ebenbauer},
  title   = {On a Class of Generating Vector Fields for the Extremum Seeking Problem: {Lie} Bracket Approximation and Stability Properties},
  journal = {Automatica},
  volume  = {94},
  pages   = {151--160},
  year    = {2018},
}

@article{GrushkovskayaEbenbauer2024,
  author  = {Victoria Grushkovskaya and Christian Ebenbauer},
  title   = {Step-Size Rules for {Lie} Bracket-Based Extremum Seeking With Asymptotic Convergence Guarantees},
  journal = {IEEE Control Systems Letters},
  volume  = {8},
  pages   = {1967--1972},
  year    = {2024},
}

@book{HairerLubichWanner2006,
  author    = {Ernst Hairer and Christian Lubich and Gerhard Wanner},
  title     = {Geometric Numerical Integration: Structure-Preserving Algorithms for Ordinary Differential Equations},
  edition   = {2nd},
  series    = {Springer Series in Computational Mathematics},
  volume    = {31},
  publisher = {Springer-Verlag},
  address   = {Berlin, Heidelberg},
  year      = {2006},
}

@article{NesterovPolyak2006,
  author  = {Yurii Nesterov and B. T. Polyak},
  title   = {Cubic Regularization of {Newton} Method and Its Global Performance},
  journal = {Mathematical Programming},
  volume  = {108},
  pages   = {177--205},
  year    = {2006},
}

@article{Nesterov2021,
  author  = {Yurii Nesterov},
  title   = {Implementable Tensor Methods in Unconstrained Convex Optimization},
  journal = {Mathematical Programming},
  volume  = {186},
  number  = {1},
  pages   = {157--183},
  year    = {2021},
}

@article{DoikovNesterov2022,
  author  = {Nikita Doikov and Yurii Nesterov},
  title   = {Local Convergence of Tensor Methods},
  journal = {Mathematical Programming},
  volume  = {193},
  number  = {1},
  pages   = {315--336},
  year    = {2022},
}

@misc{WelzelLiuHauserCartis2025,
  author      = {Karl Welzel and Yang Liu and Raphael A. Hauser and Coralia Cartis},
  title       = {Local Convergence of Adaptively Regularized Tensor Methods},
  eprint      = {2510.25643},
  eprintclass = {math.OC},
  month       = oct,
  year        = {2025},
}

@article{CartisHauserLiuWelzelZhu2026,
  author  = {Coralia Cartis and Raphael Hauser and Yang Liu and Karl Welzel and Wenqi Zhu},
  title   = {Efficient Implementation of Third-Order Tensor Methods with Adaptive Regularization for Unconstrained Optimization},
  journal = {Mathematical Programming Computation},
  year    = {2026},
}

@article{BolteDaniilidisLeyMazet2010,
  author  = {J{\'e}r{\^o}me Bolte and Aris Daniilidis and Olivier Ley and Laurent Mazet},
  title   = {Characterizations of {{\L}}ojasiewicz Inequalities: Subgradient Flows, Talweg, Convexity},
  journal = {Transactions of the American Mathematical Society},
  volume  = {362},
  number  = {6},
  pages   = {3319--3363},
  month   = jun,
  year    = {2010},
}

@article{MarrinanShanbhagYousefian2026,
  author  = {Luke Marrinan and Uday V. Shanbhag and Farzad Yousefian},
  title   = {Zeroth-Order Gradient and Quasi-{Newton} Methods for Nonsmooth Nonconvex Stochastic Optimization},
  journal = {SIAM Journal on Optimization},
  volume  = {36},
  number  = {2},
  pages   = {564--596},
  year    = {2026},
}

@article{EisaPokhrel2023,
  author  = {Sameh A. Eisa and Sameer Pokhrel},
  title   = {Analyzing and Mimicking the Optimized Flight Physics of Soaring Birds: A Differential Geometric Control and Extremum Seeking System Approach with Real Time Implementation},
  journal = {SIAM Journal on Applied Mathematics},
  volume  = {84},
  number  = {3},
  pages   = {S82--S104},
  year    = {2024},
}

@article{DurrStankovicEbenbauerJohansson2013,
  author  = {Hans-Bernd D{\"u}rr and Milo{\v{s}} S. Stankovi{\'c} and Christian Ebenbauer and Karl Henrik Johansson},
  title   = {Lie Bracket Approximation of Extremum Seeking Systems},
  journal = {Automatica},
  volume  = {49},
  number  = {6},
  pages   = {1538--1552},
  year    = {2013},
}

@book{BulloLewis2005,
  author    = {Francesco Bullo and Andrew D. Lewis},
  title     = {Geometric Control of Mechanical Systems: Modeling, Analysis, and Design for Simple Mechanical Control Systems},
  series    = {Texts in Applied Mathematics},
  volume    = {49},
  publisher = {Springer},
  year      = {2005},
}

@article{Sussmann1987,
  author  = {H{\'e}ctor J. Sussmann},
  title   = {A General Theorem on Local Controllability},
  journal = {SIAM Journal on Control and Optimization},
  volume  = {25},
  number  = {1},
  pages   = {158--194},
  year    = {1987},
}

@article{BelyaevKhesinTabachnikov2012,
  author  = {Alexander Belyaev and Boris Khesin and Serge Tabachnikov},
  title   = {Discrete Spherical Means of Directional Derivatives and {Veronese} Maps},
  journal = {Journal of Geometry and Physics},
  volume  = {62},
  number  = {1},
  pages   = {124--136},
  year    = {2012},
}

@article{Wick1950,
  author  = {Gian Carlo Wick},
  title   = {The Evaluation of the Collision Matrix},
  journal = {Physical Review},
  volume  = {80},
  number  = {2},
  pages   = {268--272},
  year    = {1950},
}

@article{Isserlis1918,
  author  = {Leon Isserlis},
  title   = {On a Formula for the Product-Moment Coefficient of Any Order of a Normal Frequency Distribution in Any Number of Variables},
  journal = {Biometrika},
  volume  = {12},
  number  = {1/2},
  pages   = {134--139},
  year    = {1918},
}

@article{PokhrelEisa2026,
  author  = {Sameer Pokhrel and Sameh A. Eisa},
  title   = {Higher-Order {Lie} Bracket Approximation and Averaging of Control-Affine Systems with Application to Extremum Seeking},
  journal = {Automatica},
  volume  = {188},
  pages   = {112950},
  year    = {2026},
}

@article{SeymourZaslavsky1984,
  author  = {P. D. Seymour and Thomas Zaslavsky},
  title   = {Averaging Sets: A Generalization of Mean Values and Spherical Designs},
  journal = {Advances in Mathematics},
  volume  = {52},
  number  = {3},
  pages   = {213--240},
  year    = {1984},
}

@book{MasonHandscomb2003,
  author    = {John C. Mason and David C. Handscomb},
  title     = {Chebyshev Polynomials},
  publisher = {Chapman \& Hall/CRC},
  address   = {Boca Raton, FL},
  year      = {2003},
}

@book{Trefethen2013,
  author    = {Lloyd N. Trefethen},
  title     = {Approximation Theory and Approximation Practice},
  publisher = {SIAM},
  address   = {Philadelphia, PA},
  year      = {2013},
}

@misc{abdelfattah2026noncommutative,
  title   = {A Non-Commutative Map Approach to Zeroth-Order Optimization with Exponential Convergence for Higher-Order Nonquadratic Objectives},
  author  = {Abdelfattah, Hesham and Grushkovskaya, Victoria and Eisa, Sameh A.},
  year    = {2026},
  note    = {Codes, walkthrough tutorial and examples available at \url{https://github.com/MDCL-UC/NonCommutative_ZerothOrderOptimization}}
}

@book{NocedalWright2006,
  author    = {Jorge Nocedal and Stephen J. Wright},
  title     = {Numerical Optimization},
  edition   = {2nd},
  series    = {Springer Series in Operations Research and Financial Engineering},
  publisher = {Springer},
  address   = {New York},
  year      = {2006},
}

@article{AttouchBolte2009,
  author  = {H{\'e}dy Attouch and J{\'e}r{\^o}me Bolte},
  title   = {On the Convergence of the Proximal Algorithm for Nonsmooth Functions Involving Analytic Features},
  journal = {Mathematical Programming},
  volume  = {116},
  number  = {1--2},
  pages   = {5--16},
  year    = {2009},
}

@article{HochreiterSchmidhuber1997,
  author  = {Sepp Hochreiter and J{\"u}rgen Schmidhuber},
  title   = {Flat Minima},
  journal = {Neural Computation},
  volume  = {9},
  number  = {1},
  pages   = {1--42},
  year    = {1997},
}

@inproceedings{KeskarMudigereNocedalSmelyanskiyTang2017,
  author    = {Nitish Shirish Keskar and Dheevatsa Mudigere and Jorge Nocedal and Mikhail Smelyanskiy and Ping Tak Peter Tang},
  title     = {On Large-Batch Training for Deep Learning: Generalization Gap and Sharp Minima},
  booktitle = {International Conference on Learning Representations (ICLR)},
  year      = {2017},
}

@article{CandesLiSoltanolkotabi2015,
  author  = {Emmanuel J. Cand{\`e}s and Xiaodong Li and Mahdi Soltanolkotabi},
  title   = {Phase Retrieval via {Wirtinger} Flow: Theory and Algorithms},
  journal = {IEEE Transactions on Information Theory},
  volume  = {61},
  number  = {4},
  pages   = {1985--2007},
  month   = apr,
  year    = {2015},
}

@inproceedings{BubeckCohenLeeLi2018,
  author    = {S{\'e}bastien Bubeck and Michael B. Cohen and Yin Tat Lee and Yuanzhi Li},
  title     = {An Homotopy Method for $\ell_p$ Regression Provably Beyond Self-Concordance and in Input-Sparsity Time},
  booktitle = {Proceedings of the 50th Annual ACM SIGACT Symposium on Theory of Computing (STOC)},
  pages     = {1130--1137},
  year      = {2018},
}

@inproceedings{Munos2011,
  author    = {R{\'e}mi Munos},
  title     = {Optimistic Optimization of a Deterministic Function without the Knowledge of its Smoothness},
  booktitle = {Advances in Neural Information Processing Systems (NIPS)},
  volume    = {24},
  pages     = {783--791},
  year      = {2011},
}

@book{agrachev2004control,
  author    = {Andrei A. Agrachev and Yuri L. Sachkov},
  title     = {Control Theory from the Geometric Viewpoint},
  series    = {Encyclopaedia of Mathematical Sciences},
  volume    = {87},
  publisher = {Springer},
  address   = {Berlin, Heidelberg},
  year      = {2004},
}

@article{QiWanYang2004,
  author  = {Liqun Qi and Zhong Wan and Yu-Fei Yang},
  title   = {Global Minimization of Normal Quartic Polynomials Based on Global Descent Directions},
  journal = {SIAM Journal on Optimization},
  volume  = {15},
  number  = {1},
  pages   = {275--302},
  year    = {2004},
}

@article{DragomirNesterov2025,
  author  = {Radu-Alexandru Dragomir and Yurii Nesterov},
  title   = {Convex Quartic Problems: Homogenized Gradient Method and Preconditioning},
  journal = {SIAM Journal on Optimization},
  volume  = {35},
  number  = {2},
  pages   = {651--677},
  year    = {2025},
}

@inproceedings{ForetKleinerMobahiNeyshabur2021,
  author    = {Pierre Foret and Ariel Kleiner and Hossein Mobahi and Behnam Neyshabur},
  title     = {Sharpness-Aware Minimization for Efficiently Improving Generalization},
  booktitle = {International Conference on Learning Representations (ICLR)},
  year      = {2021},
}

@article{labar2019newton,
  author  = {Christophe Labar and Emanuele Garone and Michel Kinnaert and Christian Ebenbauer},
  title   = {Newton-Based Extremum Seeking: A Second-Order {Lie} Bracket Approximation Approach},
  journal = {Automatica},
  volume  = {105},
  pages   = {356--367},
  year    = {2019},
}
